\documentclass[12pt,reqno]{amsart}

\usepackage{tikz}
\usetikzlibrary{arrows.meta}
\usepackage[T1]{fontenc}
\usepackage[utf8]{inputenc}
\usepackage{lmodern}
\usepackage{microtype}

\usepackage{amsmath,amsthm,amscd,amsfonts,amssymb,graphicx,mathrsfs}
\usepackage[all]{xy}
\usepackage{slashed}
\usepackage{cite}
\usepackage{xcolor}
\usepackage{listings}

\definecolor{ReferenceBlue}{HTML}{174A7E}
\definecolor{darkgray}{RGB}{64,64,64}

\usepackage[
    unicode=true,
    bookmarksnumbered=true,
    colorlinks=true,
    linkcolor=ReferenceBlue,
    citecolor=ReferenceBlue,
    urlcolor=ReferenceBlue,
    linktoc=all
]{hyperref}

\renewcommand{\Im}{\mathrm{Im}\,}
\renewcommand{\Re}{\mathrm{Re}\,}

\newcommand{\N}{\mathbb{N}}

\newcommand{\R}{\mathbb{R}}

\newcommand{\dd}{\, \mathrm{d}}

\newtheorem{theorem}{Theorem}[section]
\newtheorem{lemma}[theorem]{Lemma}
\newtheorem{proposition}[theorem]{Proposition}
\newtheorem{corollary}[theorem]{Corollary}
\newtheorem{thm}{Theorem}[section]

\newtheorem{cor}[thm]{Corollary}
\newtheorem{lem}{Lemma}[section]
\newtheorem{rem}[thm]{Remark}

\theoremstyle{definition}
\newtheorem{definition}[theorem]{Definition}
\newtheorem{example}[theorem]{Example}

\newtheorem{conjecture}[theorem]{Conjecture}

\def\Im{\operatorname{Im}}
\def\Re{\operatorname{Re}}
\def\supp{\operatorname{supp}}

\theoremstyle{remark}
\newtheorem{remark}[theorem]{Remark}

\numberwithin{equation}{section}

\begin{document}
\setcounter{page}{1}

\color{darkgray}{
\noindent \centering
{\small   }\hfill    {\small }\\
{\small }\hfill  {\small }
}

\centerline{}
\centerline{}




\title[Smoothing estimates for Hyp. PDEs with complex characteristics]{Smoothing estimates for hyperbolic partial differential equations with complex characteristics and Fourier integral operators}

\author[D. Cardona]{Duv\'an Cardona}
\address{
  Duv\'an Cardona:
  \endgraf
   King Fahd University of Petroleum and Minerals 
   \endgraf
    College of Computing and Mathematics
  \endgraf 
   Department of  Mathematics
  \endgraf 
  $\&$ IR Center for Industrial Nuclear Energy, 
  \endgraf
   Dhahran,  Saudi Arabia
  \endgraf
  {\it E-mail address:} {\rm duvanc306@gmail.com, duvan.sanchez@kfupm.edu.sa}   }

\thanks{{$^{1}$ {Website:}
\url{https://sites.google.com/site/duvancardonas/home}}
\newline Duv\'an Cardona-S\'anchez  has been  supported  by the Department of Mathematics at the King Fahd University of Petroleum and Minerals and by the IR Center of Industrial Nuclear Energy (Dhahran, Kingdom of Saudi Arabia). He also was supported in part by the Department of Mathematics of the Pontificia Universidad Javeriana, Bogot\'a-Colombia. 
The author has been benefited by the support of the Research Group: Analysis and PDE in Developing Countries of ICMAM Latin America (International Digital Center of Mathematical Research for Latin America).
\newline $^{*}$\url{Orcid: 0000-0002-8148-2624}}

\begin{abstract} We prove {\it local smoothing estimates} in the sense of Sogge for hyperbolic partial differential
equations with complex characteristics on smooth manifolds of dimension
\(d=2\). The case where $d$ is odd is also discussed. Our results extend to the setting of FIOs with  complex-valued phases previous results known for real canonical relations. In both cases, for real-valued and in complex-valued phases, assumptions of compact support on the symbol are not required in space. Our analysis is motivated by fundamental results in the field  as the two-dimensional
local smoothing estimate of Guth, Wang, and Zhang, together with its
variable-coefficient analogue established by Gao, Liu, Miao, and Xi for  Fourier integral operators.
The analysis is based on the calculus of Fourier integral operators with
complex phases developed by Melin and Sj\"ostrand. In particular, we obtain local smoothing estimates for
parametrices associated with the {\it oblique derivative problem of
Poincar\'e} and  also for hyperbolic partial differential equations having {\it  complex
characteristics}. Our method for $d=2$ follows the approach by  Guth, Wang, and Zhang of obtaining the corresponding $L^4$-estimate for the {\it Cordoba square function operator}. For $d$ odd, the analysis is reduced to previous results obtained by Beltr\'an, Hickman, and Sogge's extension of the {\it decoupling estimate} due to Bourgain and Demeter. A new {\it local-to-global} method on Lebesgue spaces $L^p$ to extend these local boundedness properties to global smoothing estimates is introduced in order to remove assumptions of compactness of the spatial support of the symbol. Several examples and applications are consistently discussed. 
\end{abstract} \maketitle
\allowdisplaybreaks
\tableofcontents


\section{Introduction}
The aim of this paper is to investigate local smoothing properties for hyperbolic partial differential equations with complex characteristics. Then the natural method according to the modern terminology consists of applying the theory of Fourier integral operators with complex phases, see  Melin and Sj\"ostrand \cite{Melin:Sjostrand1976}, in the construction of the corresponding solution operators. We consider two fundamental cases (Theorem \ref{Th:complex:phases} and Corollary \ref{Th:complex:phases:cccc}):
\begin{itemize}
    \item the dimension of the manifold is $d=2,$ and following the method in Guth, Wang and Zhang \cite{GuthWangZhang}, we establish the proof of the corresponding $L^4$-boundedness theorem for the corresponding {\it Cordoba square function operator}, and
    \item we consider the case $d\geq 3$ odd, and then the method is reduced to the analysis of  Beltran Hickman and Sogge \cite{BeltranHickmanSogge} via the validity of a certain  {\it decoupling estimate} similar to the one proved by Bourgain and Demeter \cite{Bourgain:Demeter:2015}. See also Wolff \cite{Wolf2003}.
    \item In arbitrary dimensions, a {\it local-to-global method} is introduced for $L^p$-spaces in order to investigate the boundedness of global Fourier integral operators, in both contexts, with real-valued and with complex-valued phases, without assumptions of compactness of the support of the symbol (or of the phase). In this sense our results provide {\it global in space} local smoothing estimates, see Theorem \ref{Th:complex:phases}, Corollary \ref{Th:complex:phases:cccc} for complex-valued phases and Corollary \ref{LSC:real-valued:phases} for real-valued phases.
\end{itemize}
The substantial part of the paper is however the analysis of the case $d=2.$ Applications of these estimates are considered further, namely, for the  the parametrix of Poincar\'e's problem, see Subsection \ref{Intro:PPP} and  for local smoothing estimates for   hyperbolic PDEs with complex and simple characteristics, see Subsection \ref{A:HPDE:FO}.
\begin{itemize}
    \item    Sections \ref{Poincar:BVP:Section} and \ref{Complex:Characteristics:Section} are dedicated to the application of our results to hyperbolic partial differential equations. 
\end{itemize}
As it was observed by Trèves  \cite[Page 515]{Treves:1980:Vol2}, 
the need in the late 70's for an extension of the theory of Fourier integral operators to nonreal
phase functions was evident. It is rooted in the following observation:
when \(A\) is a self-adjoint first-order (classical) pseudodifferential
operator on a manifold, say on a compact manifold, the operators
\(e^{itA}\), where \(t\) is real, form a group of unitary Fourier integral
operators (with real phase; see \cite[Chapter VIII, Section 8]{Treves:1980:Vol2}). If 
the principal symbol $a(x,\xi)$ of \(A\) is nonnegative, we know by the 
{\it sharp G\aa rding inequality} that \(A\), regarded as an
unbounded linear operator on \(L^2(X)\) is bounded from below, i.e., \(A \geq -cI\) for some $c>0$.
According to abstract functional analysis one can then construct the
continuous semigroup \(e^{-tA}\), where now \(t \geq 0\). It ought to be
possible to represent the operators \(e^{-tA}\) as some kind of Fourier
integral operators. It is easy to see that they are pseudodifferential
operators of type \((\frac{1}{2},\frac{1}{2})\) and, when \(A\) is
elliptic, with symbol in the Kohn-Nirenberg class \((1,0)\). But a careful inspection readily shows that they
should lend themselves to a much more refined analysis than that made
possible by the knowledge that they are of H\"ormander type
\((\frac{1}{2},\frac{1}{2})\).  If for the moment one is blind to this difficulty or, alternatively, if one
consider that $A$ is analytic, in which case the homogeneous terms in its
symbol are analytic functions of $(x, t),$  one can apply the Cauchy-Kovalevska theorem to the eikonal and transport equations, and one finds that
the natural phase functions are indeed nonreal but that their imaginary parts
are nonnegative. Because of this, Fourier integral representations as the proposed in Melin and Sj\"ostrand \cite{Melin:Sjostrand1976} are possible.

Indeed, Melin and Sj\"ostrand \cite{Melin:Sjostrand1976} developed the calculus of Fourier integral operators with complex phases, making a fundamental addition to the calculus of Fourier integral operators established by H\"ormander \cite{Hormander1971Ac} and H\"ormander and Duistermaat  \cite{Duistermaat-Hormander:FIOs-2} for real canonical relations. Nowadays, the theory of Fourier integral operators with complex-phases appear to have been overlooked, even when it has been a fundamental tool  in the analysis of several fundamental problems in analysis of PDEs. In complex geometry, H\"ormander's work on asymptotics for weakly pseudoconvex domains led to further important developments, including the existence of the complete asymptotic expansion of the Bergman kernel at the diagonal, as it was shown in the celebrated work of Fefferman \cite{Fefferman1974}. Meanwhile, Boutet de Monvel and Sj\"ostrand \cite{Boutet:de:Monvel82} described the singularity of the full Bergman kernel by showing that it is a Fourier integral operator with complex phase. Recently, FIOs with complex phases have also arisen in the investigation of asymptotics for the Bergman projection kernel, since its full kernel is a Fourier integral operator with complex phases; see Hsiao and Marinescu \cite{hsiao2025singularities}. 

An important aspect of the theory was shown by Laptev, Safarov, and   Vassiliev \cite{Laptev:Safarov:Vassiliev} who proved the existence of a global complex-valued phase function parametrising the corresponding complex canonical relation, a fact that does not occur for real-canonical relations due to topological restrictions involving the index of Maslov, see Remark \ref{remark:Maslov} and the forgotten paper by Alexander Lees \cite{Lees}.  Indeed, Less has established that a necessary and sufficient condition for having a global parametrisation of a real canonical relation is the vanishing of two topological obstructions; one in the
cohomology $H^1(\Lambda,\mathbb{R})$ and the other in $K$-theory $KO^{1}(\Lambda),$ see also Arnold \cite{Arn1967}. For details on the subject  see Steenrod \cite{Steenrod}.

Another important progress on the subject has been  established recently by Martini and M\"uller \cite{MMNG2023} who proved that the parametrix of the wave equation for H\"ormander sub-Laplacians on M\'etivier type groups (and then, on Heisenberg type groups) can be written in terms of  FIOs with complex phases  as in \cite{Laptev:Safarov:Vassiliev}.

From the point of view of the harmonic analysis, the fundamental result regarding the regularity properties of FIOs with complex phases was obtained in the monograph of Ruzhansky \cite{Ruzhansky1999}, extending the previous groundbreaking result by Seeger-Sogge-Stein \cite{SSS}. The loss of regularity
$$s_p=(d-1)\left|\frac{1}{p}-\frac{1}{2}\right|,$$ for the boundedness and other similar orders related to the {\it smooth factorisation condition}, as the failure of its sharpness, has been established in several works by Ruzhansky, see \cite{Ruzhansky1999} and the references therein. To the light of the weak (1,1) estimate proved in Tao \cite{Tao} for the loss of regularity $-(d-1)/2,$ the corresponding weak (1,1) boundedness result for FIOs on complex phases has been investigated in the paper of the author with Ruzhansky \cite{CR:JLMS:2026} and its sharpness previously investigated in \cite{CardonaRuzhansky:2022}.

Nevertheless the problem of smoothing problems for FIOs with complex phases remains an open problem and in this work we address it. In the active research direction related to the  local smoothing conjecture proposed by Sogge \cite{Sogge1991}, and solved for $d=2$ by Guth, Wang and Zhang \cite{GuthWangZhang} other further developments has been established recently, by  Beltran Hickman and Sogge \cite{BeltranHickmanSogge} and  Gao, Liu, Miao, and Xi \cite{GaoLiuMiaoXi2023} for Fourier integral operators in the case $d$ odd, and $d=2,$ respectively. Our main results are presented in Section \ref{Overview:section:MR}, including Theorem \ref{Th:complex:phases} where we provide local smoothing estimates for FIOs with complex phases and Theorems \ref{Th:Poincare} and \ref{PDE:Complex:Char}. We will discuss the PDE problems motivating our research in the next sub-section. Those includes, the {\it oblique derivative problem}  of {\it Poincar\'e} and hyperbolic PDEs with complex characteristics.

\section{Overview, state-of-the-art and main results}\label{Overview:section:MR}

\begin{figure}[htbp]
    \centering
    \includegraphics[width=0.8\textwidth]{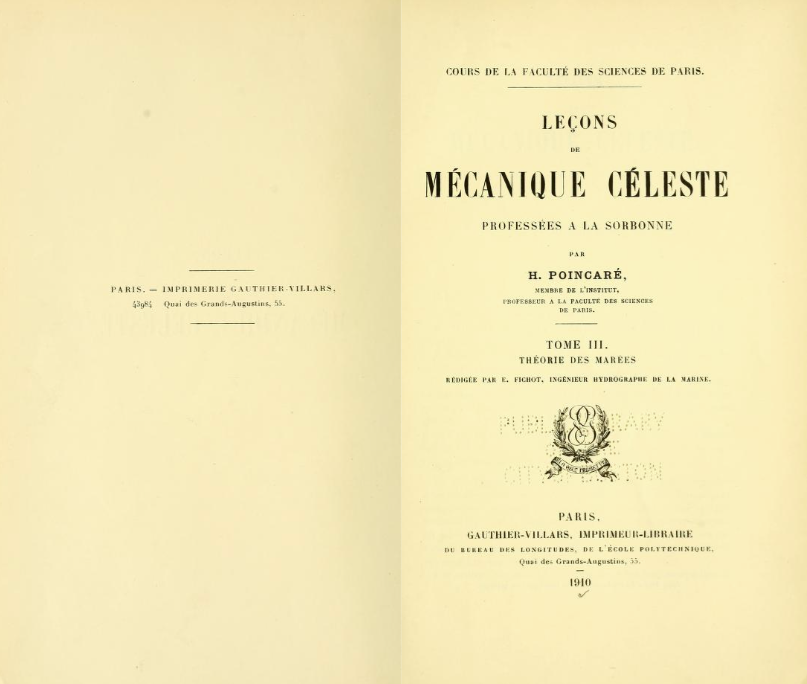}
    \caption{Inner cover of Henri Poincaré's \textit{Leçons de mécanique céleste}, Tome III (1910). Image reproduced from Internet Arxive, \href{https://archive.org/details/leonsdemcani03poin/page/n9/mode/2up}{link}. In the modern terminology a {\it Poincar\'e type problem} will be introduced in Subsection \ref{Intro:PPP}. See also Egorov  and Kondrat'ev \cite{EgorovKondratiev69}.}
    \label{fig:mi-figura}
\end{figure}
By the first time, {\it Henri Poincar\'e} introduced the {\it oblique derivative problem} in his ``{\it Leçons de mécanique céleste}''  Tome III \cite{Poincare10}, when investigating the theory of tides and fluid motions. In the modern terminology, it is a boundary value problem on a manifold $X$ with boundary $\partial X\neq 0.$  When the vector field prescribing the boundary becomes tangencial at some boundary points, one losses the classical and well-known {\it Shapiro–Lopatinskii condition} and the classical theory of boundary value problems cannot be applied to this problem. The fundamental developments of  Bicadze \cite{Bicadze63} and H\"ormander \cite{Hormander66} indicated how the solvability and uniqueness properties in this framework depend on the way in which the normal component of the vector field changes its sign at the boundary. H\"ormander's work was refined by Egorov and Kondrat'ev \cite{EgorovKondratiev69}, but in both cases, a `local procedure' was used to construct the parametrix for the problem on local coordinate systems using pseudo-differential operators. Nevertheless, and strongly related with this paper, Melin and Sj\"ostrand \cite{Melin:Sjostrand1976} developed the calculus of Fourier integral operators with complex phases, making a fundamental addition to the calculus of Fourier integral operators established by H\"ormander \cite{Hormander1971Ac} and H\"ormander and Duistermaat  \cite{Duistermaat-Hormander:FIOs-2} for real canonical relations, motivated for the construction of a global parametrix  for the {\it oblique derivative problem}. 

In this paper, with the goal of providing local smoothing estimates for the (Poincaré) {\it oblique derivative problem}, for hyperbolic partial differential equations (we consider the case of first order as a model case) with complex characteristics in terms of global criteria, we provide local smoothing estimates for the Fourier integral operators describing their solutions, and then, having complex phases and with the wave-front set of the corresponding Lagrangian distribution being contained in a complex canonical relation $C\equiv\mathscr{C}$. For these problems the existence of a global phase function parametrising the whole canonical relation was proved by   Laptev, Safarov, and   Vassiliev \cite{Laptev:Safarov:Vassiliev} and it has been  established recently by Martini and M\"uller \cite{MMNG2023} the existence of a global parametrix for the wave equation for the sub-Laplacian on a general Heisenberg or even, a M\'etivier type group, as a Fourier integral operator with a global complex phase.  
\subsection{Local smoothing conjecture for FIOs with real-valued phases}
Several fundamental smoothing estimates for hyperbolic partial differential equations with real characteristics  have been established in the last years.  
On $\mathbb{R}^2,$ the fundamental result by Guth, Wang and Zhang \cite{GuthWangZhang} have proved the corresponding sharp local smoothing estimate
\begin{equation}
    \Vert u(x,t)\Vert_{L^p(\mathbb{R}^2_x\times [1,2])}\lesssim \Vert u_0\Vert_{L^p_s(\mathbb{R}^2)}+ \Vert u_1\Vert_{L^p_{s-1}(\mathbb{R}^2)},\,p\geq 4,\,s>\frac{1}{2}-\frac{1}{p}.
\end{equation} for the solution of the Euclidean wave equation
$$\partial_t^2 u(x,t)-\Delta_x u(x,t)=0,\,u(x,0)=u_{0},\,u_{t}(x,0)=u_1.$$
The result due to Guth, Wang and Zhang answer in affirmative in dimension $d=2,$ the local smoothing conjecture proposed by Sogge \cite{Sogge1991}.\footnote{It was announced by OpenAI \cite{OpenAI26} an apparent solution of the local smoothing conjecture for the Euclidean wave equation, without human verification of the proof yet.}

As for compact smooth Riemmanian manifolds $(M,g)$, the local smoothing conjecture has a different numerology compared with the one for the wave equation $\mathbb{R}^d,$ and the solution of the wave equation $(\partial_t^2-\Delta_g)u(x,t)=0,$  for the Laplacian $\Delta_g$ associated to the Riemannian metric $g,$ under suitable initial data. The natural method for its analysis consits of expressing its parametrix in terms of Fourier integral operators. Nevertheless, in view of the results in Beltran Hickman and Sogge \cite{BeltranHickmanSogge} and  Gao, Liu, Miao, and Xi \cite{GaoLiuMiaoXi2023}, the local smoothing conjecture on compact manifolds has been proved when the dimension of the manifold $d$ is $d=2$ or $d\geq 3$ and odd. Note that, in view of the local smoothing estimates associated to real-canonical relations proved in both works,  \cite{BeltranHickmanSogge} and  \cite{GaoLiuMiaoXi2023}, one has also the validity of  {\it local smoothing estimates} for general hyperbolic  differential–pseudo-differential operators on $[0,T]\times X,$ of order
$m,$ and of the form:
\begin{align}\label{eq:5.4.10}
P = D_t^{\,m} + \sum_{j=1}^{m} P_j(t,x,D_x) D_t^{\,m-j},
\end{align}
where every
$1\le j\le m$, $P_j(t,x,D_x)$ is a classical pseudo-differential operator of order $j$ on
$X$, depending smoothly on $t$. Note that, the principal symbol $p_j(t,x,\xi)$ of $P_j(t,x,D_x)$ is a
smooth real-valued function on $[0,T]\times (T^*X\setminus\{0\})$, positively
homogeneous of degree $j$ in $\xi$.
The principal symbol $p(t,\tau,x,\xi)$ of $P$ is given by
\begin{equation}\label{eq:5.4.11}
p(t,\tau,x,\xi)
= \tau^{m} + \sum_{j=1}^{m} p_j(t,x,\xi)\,\tau^{m-j}.
\end{equation}
In order to use the results in \cite{BeltranHickmanSogge} and  \cite{GaoLiuMiaoXi2023}, it is required that $P$ has simple characteristics. This means that for any
$(x_0,\xi^0)\in T^*X\setminus\{0\}$ and any $t_0\in[0,T]$, the roots of the
polynomial $p(t_0,\tau,x_0,\xi^0)$ in $\tau$ are distinct, real-valued, smooth on $[0,T]\times (T^*X\setminus\{0\})$, and
positively homogeneous of degree one in $\xi$. In consequence, solutions to the Cauchy problem
\begin{equation}
    Pu(x,t)=0,\, \partial^\ell_t u(x,0)=f_\ell,
\end{equation} 
can be written in terms of the Fourier transform $f\mapsto\widehat{f}(\eta)$ as linear combinations of composition of operators of the form
\begin{equation}\label{FIO:HA}
  Tf(x)
=
\smallint_{\mathbb{R}^d} e^{2\pi i \Phi(x,\eta)}\sigma(x,\eta)\widehat{f}(\eta)\,d\eta,  
\end{equation} with a real-valued phase function parametrising, locally, the corresponding canonical relation $\Lambda.$
The main assumption on the phase $\Phi$ of the operator is the so called {\it cinematic curvature condition}. For time dependent phases it can be introduced as follows. 
\begin{definition}[Cinematic curvature condition: CCC Property]\label{CCC}
     We say that $\phi:=\phi(x,t,\xi)\in C^\infty(\mathbb{R}^d_x\times \mathbb{R}_t\times (\mathbb{R}^d\setminus\{0\}))$ satisfies the {\it cinematic curvature condition} on a compact set $\mathcal K\subset\mathbb{R}^d\times \mathbb{R}_t $ if the following conditions are satisfied:
 \begin{itemize}
     \item(i) the phase $\phi$ is non-degenerate, that is
     \begin{equation}
         \textnormal{rank}(\partial_{x,\eta}^2\phi(x,t,\eta))=d,\quad (x,t)\in \mathcal K,\quad \eta\in \mathbb{R}^d\setminus\{0\}.
     \end{equation}
     \item(ii) Consider the Gauss mapping $G:\mathcal K\times (\mathbb{R}^d\setminus\{0\})\rightarrow \mathbb{S}^d,$ where $$G(x,t,\eta)=\frac{G_0(x,t,\eta)}{|G_0(x,t,\eta)|},$$ and 
     $$G_0(x,t,\eta):=\wedge_{1\leq j\leq d}\partial_{\eta_j}\partial_{x,t}\phi(x,t,\eta).$$ The following rank condition 
     \begin{equation}
         \textnormal{rank}(\partial_{\eta\eta}^2\langle \partial_{x,t}\phi(x,t,\eta),G(z,\eta_0) \rangle|_{\eta=\eta_0})=d-1,
     \end{equation}holds for every $(x,t,\eta_0)\in \mathcal K\times \mathbb{R}^d,$ $\eta_0\neq 0.$
 \end{itemize}
 Moreover, if $\phi$ satisfies the previous conditions with $\mathcal{K}=\mathbb{R}^{d}\times I,$ with $I$ a compact non-empty interval of $\mathbb{R},$ we say that $\phi$ satisfies the (global) cinematic curvature condition. 
 \end{definition}
 \begin{remark}
     If we do not specify the domain $\mathcal{K}$ where the {\it CCC Property} is satisfied for a phase-function, we are assuming that it satisfies the cinematic curvature condition globally.  
 \end{remark}
 Below, we denote by \begin{equation}
    s_p=(d-1)\left(\frac{1}{2}-\frac{1}{p}\right), \,
\end{equation} the loss of regularity for FIOs on $L^p$-spaces on the $x$-variable for $p\geq  \overline{p}_d,$ where
\begin{equation}
   \overline{p}_d:=\frac{2(d+1)}{d-1}, \textnormal{ if } \, d \textnormal{ is odd, and, }    \overline{p}_d:=\frac{2(d+2)}{d},  \textnormal{ if }\, d \textnormal{ is even}.
\end{equation}
For Fourier integral operators the smoothing conjecture can be stated as follows.
\begin{conjecture}[Linear smoothing conjecture for FIOs]\label{LSC} Let $d\geq 2.$ Let $T_a^\phi $ be a Fourier integral operator of order $m\in \mathbb{R},$ and with non-degenerate phase function satisfying the {\it cinematic curvature condition}, see Definition \ref{CCC}. For any $p\geq \overline{p}_d,$ and $\sigma<\frac{1}{p},$ we have that 
\begin{equation}
    \Vert T_a^\phi f \Vert_{L^p(\mathbb{R}^d\times \mathcal{I})}\lesssim \Vert f\Vert_{L^p_{s}(\mathbb{R}^d)},\, s=m+(d-1)\left(\frac{1}{2}-\frac{1}{p_i}\right)-\sigma.
\end{equation} 
\end{conjecture}
Conjecture \ref{LSC} has been verified by Beltran Hickman and Sogge \cite{BeltranHickmanSogge} and  Gao, Liu, Miao, and Xi \cite{GaoLiuMiaoXi2023} in the case $d$ odd, and $d=2,$ respectively, with the latter work built over the fundamental progress obtained by Guth, Wang and Zhang \cite{GuthWangZhang}. 
Before presenting our extension of Conjecture \ref{LSC} for complex-valued phase function, let us be familiar with the aspects of symplectic geometry that motivates the condition on the phase function.
\subsection{Melin-Sj\"ostrand approach to FIOs with complex phases}
Starting with the case of real-valued phase functions, 
for arbitrary $X,Y$ paracompact manifolds, one defines the class of
  Fourier integral operators $T\in I^\mu_{\rho}(X, Y;\Lambda)$ by
  the (microlocal) formula
   \begin{equation}\label{EQ:FIO}
     Tf(x)=\smallint\limits_Y\smallint\limits_{\mathbb{R}^N}
   e^{i\Psi(x,y,\theta)} a(x,y,\theta) f(y)d\theta\;dy,
   \end{equation} 
   where the symbol $a$ is a smooth function locally  in the class $S^\mu_{\rho,1-\rho}(X\times Y\times  (\mathbb{R}^n\setminus 0) ),$ with $1/2\leq \rho\leq 1.$ This means that  $a$ satisfies the symbol inequalities
   $$ |\partial_{x,y}^{\beta}\partial_\theta^\alpha
   a(x,y,\theta)|
    \leq C_{\alpha\beta}(1+|\theta|)^{\mu-\rho|\alpha|+(1-\rho)|\beta|},$$
   for $(x,y)$ in any compact subset $K$ of $X\times Y,$ and $\theta \in \mathbb{R}^N\setminus 0,$ while the real-valued phase function $\Psi$ satisfies 
     the following properties:
\begin{itemize}
    \item[1.] $\Psi(x,y,\lambda\theta)=
      \lambda\Psi(x,y,\theta),$ for all $\lambda>0$;
    \item[2.] $d\Psi\not=0$;
    \item[3.] $\{d_\theta\Psi=0\}$ is smooth 
      (e.g. $d_\theta\Psi=0$ implies
      $d_{(x,y,\theta)}\frac{\partial\Psi}{\partial\theta_j}$ are linearly
      independent).
\end{itemize}
Here $\Lambda \subset T^*(X\times Y)\setminus 0$ is a Lagrangian manifold locally parametrised by the phase function $\Psi,$
 $$ \Lambda=\Lambda_\Psi=\{(x,d_x\Psi,y,d_y\Psi): d_\theta\Psi=0\}.$$
By the equivalence-of-phase-function theorem, see  H\"ormander \cite{Hormander66}, one ca assume that locally the phase function $\Psi(x,y,\theta)$ has the form
\begin{equation}
   \Psi(x,y,\theta)=\Phi(x,\theta)-\langle y,\theta\rangle, 
\end{equation} and an operator having the form \eqref{EQ:FIO} is the finite sum of operators having the more simplified definition \eqref{FIO:HA}, of useful nature for {\it harmonic analysis}.  If we assume that $\Lambda$ is a local canonical graph, that is, locally it is the graph of a symplectomorphism $\chi: V\subset T^*Y\setminus(0)\rightarrow T^*X\setminus (0),$ or in other words that
$$(\textnormal{locally})\,\,C=\{(x,\xi,y,\eta):(x,\xi)=\chi(y,\eta)\},$$ then this local graph condition is equivalent to have the determinant property
\begin{equation}
    \textnormal{det}[\partial_{x,\theta}^2\Phi(x,\theta)]\neq 0,
\end{equation} on the support of the symbol of $T.$ Now, for the setting of complex-valued phase functions, let us denote by $\widetilde{T^*(X\times Y)\setminus 0}$  the  almost analytic continuation  of  $ T^*(X\times Y)\setminus 0.$ Let   
\begin{equation}\label{PNM:CR}
    C\equiv C_{\Phi}=\{(x,d_x\Phi,y, d_y\Phi):d_\theta \Phi=0\}\subset\widetilde{ T^*(X\times Y)\setminus 0} 
\end{equation}
be a {\it smooth positive homogeneous canonical relation.} This means that $C$ is locally parametrised by a complex phase function $\Phi(x,y,\theta),$ satisfying the following properties:
\begin{itemize}
    \item[1.] $\Phi$ is homogeneous of order one in $\theta:$  $\Phi(x,y,t\theta)=t\Phi(x,y,\theta),$ for all $t>0,$
    \item[2.] $\Phi$ has no critical points on its domain, i.e. $d\Phi\neq 0;$
    \item[3.] $\{d_\theta \Phi(x,y,\theta)=0\}$ is smooth (e.g. $d_\theta \Phi=0$ implies that $d\frac{\partial \Phi}{\partial\theta_j}$ are independent over $\mathbb{C}$),
    \item[4.] $\textnormal{Im}(\Phi)\geq 0.$
\end{itemize} When the last condition is satisfied one says that the complex phase function $\Phi$ is of {\it positive type}. 

An almost analytic submanifold $ C\subset\widetilde{ T^*(X\times Y)\setminus 0}$ is a positive Lagrangian manifold if and only if,
$C$ is locally parametrised by a complex-valued phase function $\Phi,$ as in \eqref{PNM:CR}m of positive type. 

The class  $I^\mu_\rho(X,Y;C)$ of Fourier integral operators $T$ is determined modulo $C^{\infty}$ by those integral operators $T$ that locally have an integral  kernel of the form
\begin{align*}    A(x,y)=\smallint\limits_{\mathbb{R}^N}e^{i\Phi(x,y,\theta)}a(x,y,\theta)d\theta,
\end{align*}where $a(x,y,\theta)$ is a symbol of order $\mu+\frac{N-n}{2}.$ 
By the equivalence-of-phase-function theorem, we can always assume that $N=n,$ and that the symbol $a$ satisfies the type $(\rho,1-\rho)$-estimates
\begin{equation}
    |\partial_{x,y}^{\beta}\partial_\theta^\alpha a(x,y,\theta)|\leq C_{\alpha,\beta}(1+|\theta|)^{\mu-\rho|\alpha|+(1-\rho)|\beta|},\,\,\frac{1}{2}\leq \rho\leq 1,
\end{equation}locally uniformly in $(x,y).$
The class $$I^\mu_\rho(X,Y;C):=I^\mu_{\rho,1-\rho}(X,Y;C)$$ is geometrically invariant in the sense that there exists a single complex-valued phase function $\Phi_{LSV}$ parametrising the whole complex canonical relation $C,$ see  Laptev, Safarov, and   Vassiliev \cite{Laptev:Safarov:Vassiliev}. 

By the equivalence-of-phase-functions theorem, see Melin and Sj\"ostrand \cite{Melin:Sjostrand1976}, one can assume that,
\begin{equation}
   \Psi(x,y,\theta)=\Phi(x,\theta)-\langle y,\theta\rangle, 
\end{equation} and than the operator $T$ has the form \eqref{EQ:FIO} (since it is equal to a finite sum of operators of this form, for harmonic analysis aspects). If the function $\Phi$ is non-degenerate, that is, if
\begin{equation}
    \textnormal{det}[\partial_{x,\theta}^2\Phi(x,\theta)]=\textnormal{det}[\partial_{x,\theta}^2(\textnormal{Re}(\Phi(x,\theta))+\textbf{i}\cdot \textnormal{Im}(\Phi(x,\theta))]\neq 0,
\end{equation} on the support of the symbol of $T,$ then, for almost $\tau \in \mathbb{R}$ (more precisely, in the complement of a finite set of $\mathbb{C},$) the condition
\begin{equation}\label{tau:funct}
    \textnormal{det}[\partial_{x,\theta}^2\Phi(x,\theta)]=\textnormal{det}[\partial_{x,\theta}^2(\textnormal{Re}(\Phi(x,\theta))+\tau\textnormal{Im}(\Phi(x,\theta))]\neq 0,
\end{equation} holds,  on the support of the symbol of $T,$ see Lemma 1.8.1 in Ruzhansky \cite[Page 30]{Ruzhansky:CWI-book}. Indeed, the function in \eqref{tau:funct} is polynomially in $\tau,$ and the rank condition $Rk(\Phi):=\textnormal{rank}(\textnormal{det}[\partial_{x,\theta}^2(\textnormal{Re}(\Phi(x,\theta))+\tau\textnormal{Im}(\Phi(x,\theta))])$ is algebraic and open. The following fact later will motivate our assumptions on the phase function:\\

{\it The condition \eqref{tau:funct} holds form some $\tau\in \mathbb{R},$ if and only if, the same condition holds for almost all $\tau \in \mathbb{C}.$}

\subsection{Cinematic curvature condition adapted to Melin-Sj\"ostrand phases}
Particularly, in the practice, for phases of FIOs solving hyperbolic partial differential equations with complex characteristics one has complex-valued phases satisfying \eqref{tau:funct} with $\tau=i.$ In general, we will assume that:
\begin{itemize}
    \item \eqref{tau:funct} holds for some $\tau\in \mathbb{R},$
    \item or equivalenty,  \eqref{tau:funct} holds for some $\tau\in \mathbb{C},$
   \item  or equivalenty,  \eqref{tau:funct} holds for almost all $\tau\in \mathbb{C},$
    \item or equivalenty,  \eqref{tau:funct} holds for all $\tau\in \mathbb{C}\setminus \varkappa$ in the complement of a finite subset $\varkappa$ of the complex plane. 
\end{itemize}
 \begin{definition}\label{DEfi:CCC:C}
     Given a complex canonical relation $C,$ and a complex-valued phase function of positive type $\Phi,$ any associated arbitrary phase function $\Phi_\tau:=\textnormal{Re}(\Phi(x,\theta))+\tau\textnormal{Im}(\Phi(x,\theta)) $ satisfying \eqref{tau:funct}, $\tau\in \mathbb{R},$ will be called a {\it Melin-Sj\"ostrand} phase. We will say that $C$ (or $\Phi$) is admissible for the {\it cinematic curvature condition} if for some $\tau,$    the associated {\it Melin-Sj\"ostrand} phase 
$\Phi_\tau$  satisfies the cinematic curvature condition in Definition \ref{CCC}.
 \end{definition} 
 \begin{remark}
     At this stage one could think naturally that all the theory of Fourier integral operators with complex phases can be reduced to its real counterpart. However, although it would be nice  to have such a nice reduction the situation is dramatically different, since for the aspects of harmonic analysis, the best reduction that one has is the inclusion
     \begin{equation}
         I^m_{\rho,1-\rho}(X,Y,C_{\Phi})\subset  I^m_{\frac{1}{2},\frac{1}{2}}(X,Y,C_{\Phi_\tau}),\footnote{ Indeed, just notice that the kernel of an operator $T\in I^m_{\rho,1-\rho}$ can be written as $$ 
K(x,t,y)=\smallint\limits_{\mathbb{R}^d}e^{ i\phi_\tau(x,t,\eta)}a(x,t,\eta)e^{-(1+i\tau)\textnormal{Im}(\phi_\tau(x,t,\eta))}d\eta,$$ with  $e_\tau:=e^{-(1+i\tau)\textnormal{Im}(\phi_\tau(x,t,\eta))}\in S^{0}_{\frac{1}{2},\frac{1}{2}},$ implying that $ae_\mu\in S^{m}_{\frac{1}{2},\frac{1}{2}}.$}
     \end{equation} for all $\rho>1/2,$ and where we have denoted $C=C_{\Phi},$ the complex canonical relation parametrised by the complex-valued phase function $\Phi,$ and by $C_{\Phi_\tau}$ the real-canonical relation parametrised by $\Phi_\tau$ when $\tau\in \mathbb{R}.$ Even in the pseudo-differential case the regularity order for the classes $(1/2,1/2)$ need to be decreased to get $L^p$-boundedness theorems, see \'Alvarez and Hounie \cite{Hounie}. Also, in applications involving hyperbolic equations with a time variable, one encounters {\it topological obstructions (caustics)} that cannot be solved as long as one restricts attention to real-valued phase functions, see Remark \ref{remark:Maslov}. 
 \end{remark} 
 \begin{remark}
     Even for the class $ I^m:=I^m_{1,0}(X,Y,C_{\Phi}),$ the Seeger-Sogge-Stein theorem \cite{SSS} for $I^m_{\frac{1}{2},\frac{1}{2}}(X,Y,C_{\Phi_\tau})$ provides the $L^p$-regularity order 
 $$m\leq -\left(d-\frac{1}{2}\right)\left|\frac{1}{p}-\frac{1}{2}\right|,$$ which is not sharp if one consider elliptic Fourier integral operators for example. So, the Melin-Sj\"ostrand phase $\Phi_\tau$ is suitable to get some estimates involving the Littlewood-Paley theory, indeed, a refined analysis of theses phases allows one to get 
 the sharp $L^p$-regularity order, see Ruzhansky \cite[Page 30]{Ruzhansky:CWI-book}, 
 $$m\leq -(d-1)\left|\frac{1}{p}-\frac{1}{2}\right|.$$
  Further sharp estimates also include Ruzhansky \cite[Page 30]{Ruzhansky:CWI-book}, 
 \cite{Ruzhansky1999}, and also  \cite{CR:JLMS:2026} and \cite{CardonaRuzhansky:2022}. To our knowledge, the first author in using a sharp analysis for the $L^p$-regularity of Fourier integral operators with complex phases was H\"ormander in \cite{Ho2} who argued that for the proof of the $L^2$-boundedness of operators in the class $I^0_{1,0}(X,Y,C_{\Phi})$ is only required to use that the symbol belongs to $S^0,$ instead of employing the argument $ I^0_{1,0}(X,Y,C_{\Phi})\subset  I^0_{\frac{1}{2},\frac{1}{2}}(X,Y,C_{\Phi_\tau})$ due to Melin and Sj\"ostrand  \cite{Melin:Sjostrand1976} who reduced it to the classical Calder\'on-Vaillancourt theorem \cite{Calderon1,Calderon2}. See also Èskin \cite{Eskin1970}.
 \end{remark}
 
\subsection{Local smoothig conjecture for FIOs with complex-valued phases} When the dimension of the manifold $X$ is 2, we have proved the following boundedness theorem.
\begin{theorem}\label{Th:complex:phases} Let $F=T_a^\phi\in I^m(\mathbb{R}^2,\mathbb{R}^2\times \mathbb{R}^+,\mathscr{C})$ be a Fourier integral operator of order $m\in \mathbb{R}$ associated to a positive complex canonical relation $\mathscr{C}$. Let $\mathcal I\subset\mathbb R$ be a compact interval, and let $\mathscr{C}$ be parametrised globally by a phase function $\phi(x,t,\xi)=x\cdot\xi+\Phi(x,t,\xi).$ Assume that $\Phi$ satisfies, for every multi-index $\alpha$, the phase inequalities
\[
|\partial_\xi^\alpha\nabla_\xi\Phi(x,t,\xi)|
 \leq C_\alpha\langle\xi\rangle^{-|\alpha|},\,|\xi|\neq 0.
\]
Assume also that the symbol $a\in S^m(\mathbb{R}^2\times \mathbb{R}_t\times\mathbb{R}^2)$ has order $m$ (without assumptions of having compact support).

Assume that for some $\tau\in \mathbb{R},$ the associated {\it Melin-Sj\"ostrand} phase 
\begin{equation}
    \phi_\tau:=\textnormal{Re}(\phi)+\tau \textnormal{Im}(\phi),
\end{equation} satisfies (globally) the cinematic curvature condition. Assume that $\phi$ is of strictly positive type, namely, that $\textnormal{Im}(\phi(x,t,\xi))\equiv\textnormal{Im}(\Phi(x,t,\xi)) > 0,$ for all $\xi\neq 0.$ Then, for all $p\geq 4,$ and all $\sigma<\frac{1}{p},$ we have that 
\begin{equation}\label{SP:8MT:Intro}
    \Vert F f\Vert_{L^p(\mathbb{R}^2_x\times \mathcal{I})}\leq C_\sigma \Vert  f\Vert_{L^p_{m+s_p-\sigma}(\mathbb{R}^2_x)}.
\end{equation}    
\end{theorem}
\begin{remark}\label{remark:Maslov}
    The form of the phase function $\phi(x,t,\xi)=x\cdot\xi+\Phi(x,t,\xi)$ is just an auxiliar method, in general one can take $\Phi(x,t,\xi):=\phi(x,t,\xi)-x\cdot\xi$. The existence of a single complex-valued phase function $\phi\equiv \Phi_{LSV}$ parametrising the whole complex canonical relation $\mathscr{C},$ is a fundamental result due to  Laptev, Safarov, and   Vassiliev \cite{Laptev:Safarov:Vassiliev}. Its real counterpart does not hold in general due to the some topological obstructions involving the Maslov cohomology class, see Maslov \cite{Maslov}. Indeed, the Maslov cohomology class $\mu \in H^1(\Lambda; \mathbb{Z})$ (see e.g. \cite[Page 1427]{Laptev:Safarov:Vassiliev}) is a topological obstruction on a Lagrangian submanifold $\mathscr{\Lambda}$ (or a real canonical relation) that prevents patching local phase functions or generating functions into a single global one for Fourier integral operators (FIOs), see Arnold \cite{Arn1967}.
\end{remark}
\begin{remark}
    On compact subsets $\Omega\subset \mathbb{R}^2\times \mathbb{R},$ $\Omega\neq \emptyset$ of non-empty interior, by the homogeneity condition of the phase one has that $\textnormal{Im}(\Phi(x,t,\xi)) \geq C_{\Omega}|\xi|,$ and the operator $\chi_{\Omega}F$ becomes regularising. However, we do not impose conditions of compactness on the support of the symbol and one losses the control of the size of  constants $C_\Omega.$ For this reason we are essentially interested in global regularity in space local smoothing estimates. 
\end{remark}
\begin{remark}
In the case where $\mathscr{C}$ is the local graph of a symplectomorphism, that is, \eqref{tau:funct} holds with $\tau=i,$ one has the local smoothing property \eqref{SP:8MT:Intro} provided that for some $\tau\in \mathbb{R},$ $\phi_\tau$ satisfies the cinematic curvature condition.     
\end{remark}
\begin{remark}
    A variety of phases satisfying the properties in Theorem \ref{Th:complex:phases}, particularly, Melin-Sj\"ostrand type phases satisfying the cinematic curvature condition, will be considered in Section \ref{Poincar:BVP:Section}. Particularly see Example \ref{modelase}, Example \ref{ex:cinematic-curvature-model:2} and the applications presented below for Poincar\'e's problem and for hyperbolic PDEs with complex characteristics. We also refer to Remark \ref{discussion:positivity} for the motivation in considering the condition $\textnormal{Im}[a(t,x,\xi)]> 0, \,(x,t,\xi)\in (T^*X\setminus (0))\times [0,T],$ on a general smooth manifold $X,$ in the setting of FIOs with complex phases and hyperbolic PDE with complex characteristics. 
\end{remark}

It is natural to ask whether or not, the previous result remains valid in higher dimensions $d\geq 2$. Combining our methods with the decoupling estimates for Fourier integral operators as developed by  Beltr\'an, Hickman, and Sogge \cite{BeltranHickmanSogge} one has the following smoothing estimate. Phase-functions as in Theorem \ref{Th:complex:phases} appear in the analysis of Poincar\'e's problem, see Remark \ref{Poincare:phases:fund:exa}.

\begin{corollary}\label{Th:complex:phases:cccc}Let $d=2D+1$ be odd. Let $F\in I^m(\mathbb{R}^d,\mathbb{R}^d\times \mathbb{R}^{+},\mathscr{C})$ be a Fourier integral operator of order $m\in \mathbb{R}$ associated to a positive complex canonical relation $\mathscr{C}$. Let $\mathcal I\subset\mathbb R$ be a compact interval, and let $\mathscr{C}$ be parametrised globally by a phase function $\phi(x,t,\xi)=x\cdot\xi+\Phi(x,t,\xi).$ 
Assume that $\Phi$ satisfies, for every multi-index $\alpha$, the phase inequalities
\[
|\partial_\xi^\alpha\nabla_\xi\Phi(x,t,\xi)|
 \leq C_\alpha\langle\xi\rangle^{-|\alpha|},\,|\xi|\neq 0.
\]
Assume also that the symbol $a\in S^m(\mathbb{R}^d\times \mathbb{R}_t^+\times\mathbb{R}^d)$ is of order $m$ (without assumptions of having compact support).

Let us assume that its symbol has the form $ 
a=a_1(x,t)\otimes a_2(\xi)\in S^m(\R^{d+1}\times\R^d)\cap C^\infty(\R^{d}_{x}\times \R_t^+,C^\infty(\R^d_\xi)).$ Assume that for some $\tau\in \mathbb{R},$ the associated {\it Melin-Sj\"ostrand} phase 
\begin{equation}
    \phi_\tau:=\textnormal{Re}(\phi)+\tau \textnormal{Im}(\phi),
\end{equation} satisfies the cinematic curvature condition. Assume that $\phi$ is of strictly positive, namely, that $\textnormal{Im}(\phi)> 0,$ for all $\xi\neq 0.$ If in addition, $\textnormal{Im}(\phi(t,\xi))$ only depends of the frequency variable, and of $t,$ then, for all $p\geq \overline{p}_d,$ and all $\sigma<\frac{1}{p},$ we have that 
\begin{equation}
    \Vert F f\Vert_{L^p(\mathbb{R}^d_x\times \mathbb{R}_t)}\leq C_\sigma \Vert  f\Vert_{L^p_{m+s_p-\sigma}(\mathbb{R}^d_x)}.
\end{equation}    
\end{corollary}
Amplitudes as in Corollary \ref{Th:complex:phases:cccc} were considered by Beltr\'an, Hickman, and Sogge \cite{BeltranHickmanSogge}. Our approach will reduced the proof of Corollary \ref{Th:complex:phases:cccc} to the analysis in \cite{BeltranHickmanSogge}, see the Appendix in Section \ref{Appendix:DE}.

In what follows  Theorem \ref{Th:complex:phases} implies some local smoothing estimates for some general PDE problems with variable coefficients. We investigate below the Poincar\'e problem and other hyperbolic PDE of first order. The case of hyperbolic PDE of higher order is discussed in Subsection \ref{Final remarks: Higher Order Hyperbolic PDEs}. Complex-valued phase functions as in Corollary \ref{Th:complex:phases:cccc} appear in the case of the Poincar\'e problem where around a point one is freezing coefficients.

\subsection{Application: the parametrix of Poincar\'e's problem on compact manifolds}\label{Intro:PPP}
Let $X$ be a smooth compact manifold of dimension $d$ endowed with a metric $g$ and let $\Delta_{X}\equiv \Delta_g$ be the corresponding negative Laplacian. Sobolev spaces below are considered associated and defined by the functional calculus of $\Delta_{X}$ and the corresponding powers of the Bessel potential are pseudo-differential operators locally belonging to the standard H\"ormander classes  \cite{Safarov:1997}.

Let
$\Gamma\subset X$ be a smooth closed hypersurface. We assume that
$ 
X\setminus\Gamma=X_{+}\cup X_{-},
$ 
where $X_{+}$ and $X_{-}$ are disjoint open sets having $\Gamma$ as their
common boundary. Consider the first-order pseudodifferential operator
$$
P=m(x,D_x)+iQ(x,D_x),
$$
where $m(x,D_x)$ is a real vector field and $Q\in\Psi^1(M)$ has real
principal symbol $q_1(x,\xi)$. We assume that
$$
q_1(x,\xi)\leq 0, \qquad x\in X_{+},
$$
and
$$
q_1(x,\xi)\geq 0, \qquad x\in X_{-}.
$$
Let us write
$$
m(x,D_x)=\sum_{j=1}^{n}m_j(x)D_{x_j},
\qquad D_{x_j}=-i\partial_{x_j},
$$
and consider its principal symbol 
$
m_1(x,\xi)=\sum_{j=1}^{n}m_j(x)\xi_j.
$ 

The principal symbol of $P$ is therefore
\begin{equation}
p_1(x,\xi)=m_1(x,\xi)+iq_1(x,\xi).
\label{eq:principal-symbol}
\end{equation}
We impose the following hypotheses:
\begin{enumerate}
\item $m$ does not vanish on $K=\{x\in X:\exists \xi\neq 0,\,q_1(x,\xi)=0\}$;
\item no maximal integral curve of $m$ is entirely contained in $K$;
\item $m$ is transversal to $\Gamma$ and is directed into $X_{+}$.
\end{enumerate}
Let
$
\gamma:C^\infty(X)\longrightarrow C^\infty(\Gamma)
$
be the restriction operator.  We consider the interior
boundary value problem
\begin{equation}
\begin{cases}
Pu=f, & \text{in }X,\\
\gamma u=g, & \text{on }\Gamma.
\end{cases}
\label{eq:homogeneous-boundary-problem}
\end{equation}The operator $P$  admits a parametrix $E$ in the sense that it satisfies the identities $PE\equiv I,$ and  $EP\equiv I-F_+$ where $F_+$ is a Fourier integral operator with complex phase of positive type and of order zero, see Lemma \ref{Parametrix:E}. The following result provides information about the $L^p$-regularity of the parametrix $E.$

\begin{center}
    \begin{tikzpicture}[
  font=\sffamily,
  axis/.style={
    -{Latex[length=2.5mm]},
    line width=0.8pt,
    black!70
  },
  flow/.style={
    -{Latex[length=2.5mm]},
    line width=1.2pt,
    teal!65!black
  },
  signbox/.style={
    draw=black!18,
    fill=white,
    rounded corners=2pt,
    line width=0.5pt,
    inner xsep=7pt,
    inner ysep=5pt,
    font=\small
  }
]

\fill[blue!7]   (0,0) rectangle (11.2,3.1);
\fill[orange!9] (0,-3.1) rectangle (11.2,0);

\draw[axis] (0,-3.1) -- (0,3.45)
  node[above] {$x_d$};
\draw[axis] (0,0) -- (11.7,0)
  node[below right] {$x'$};

\node[fill=white, inner sep=2pt, font=\small]
  at (8.25,0.22) {$\Gamma=\{x_d=0\}$};

\node[anchor=west, font=\large\bfseries, text=blue!55!black]
  at (0.65,2.35) {$X_+\ (x_d>0)$};
\node[anchor=west, font=\large\bfseries, text=orange!65!black]
  at (0.65,-2.35) {$X_-\ (x_d<0)$};

\node[signbox] at (9.05,1.75)
  {$q_1(x,\xi)=-x_d\rho(\xi)\leq 0$};
\node[signbox] at (9.05,-1.75)
  {$q_1(x,\xi)=-x_d\rho(\xi)\geq 0$};

\foreach \x in {3.8,5.2,6.6} {
  \draw[flow] (\x,-1.35) -- (\x,1.35);
}
\node[
  draw=teal!35!black,
  fill=white,
  rounded corners=2pt,
  inner sep=5pt,
  font=\small
] at (5.2,2.35) {$m=\partial_{x_d}$};

\node[font=\small, align=center] at (5.6,-3.75)
  {Model case on $M\subset\mathbb{R}^2_x,$ $\Gamma=M\cap \{{(x',0)}\}\neq \emptyset,$ $P=D_{x_d}-i x_d\rho(D_x).$\\ $p_1(x,\xi)=\xi_d-i x_d\rho(\xi), \,
    \rho(\xi)\geq 0.$ One could take $\rho(\xi)=|\xi|,$ or $\rho(\xi)=\langle \xi\rangle.$ };
\end{tikzpicture}
\end{center}
\begin{theorem}\label{Th:Poincare} Let $X$ be a compact manifold of $\dim(X)=2.$ Let us assume that $|q_1|>0,$ on $X_{\pm}.$  Let  $p\geq 4,$ and assume that $\sigma<\frac{1}{p}.$
    Under the conditions (1), (2) and (3) for $P$, above,
    the parametrix $E$ of $P$ satisfies
    \begin{equation}
    \Vert \chi(x)Ef\Vert_{L^p(X_{\pm})}\leq C_{\sigma,\chi} \Vert  f\Vert_{L^p_{s_p-\sigma}(X)},
\end{equation} for any $\chi\in C^{\infty}(X_\pm),$ $\chi\equiv 0$ on $\Gamma,$ provided that  $E$ is admissible for the cinematic curvature condition in the sense of Definition \ref{Defi:PBVP}, and $\chi$ is admissible in the sense of Definition \ref{admissible}. In other words, 
$$\chi(x) E(1+R)^{-\frac{s_p-\sigma}{2}}: L^p(X)\rightarrow L^p(X_{\pm}),$$ is bounded, where $R=(1-\Delta_{X})^{\frac{1}{2}}\in \Psi^1_{cl}(X).$
\end{theorem}

\begin{remark} It was proved by Ruzhansky  \cite{Ruzhansky2001}  that $E(1+R)^{-\frac{s_p}{\nu}}: L^p_{comp}(X)\rightarrow L^p_{loc}(X_{\pm})$. Here, in order to get an improvement to the regulaity properties of $E$ provided by the index of Sogge $\sigma<1/p,$ we have considered the assumption of the admissibility condition of the parametrix $E$ holds, see Definition \ref{Defi:PBVP}. For previous results on this subject we refer to  Bicadze \cite{Bicadze63} and H\"ormander \cite{Hormander66}, and also to Egorov and Kondrat'ev \cite{EgorovKondratiev69}.
\end{remark}

\begin{remark}\label{Poincare:phases:fund:exa} Let $\dim(X)=2.$
Phases satisfying the conditons in Theorem \ref{Th:Poincare} are discussed in Example \ref{modelase}. Indeed, one can consider the family of phases $$
\phi_{\tau,x_d^0}(x,t,y,\eta)
=
\langle x-y-t e_d,\eta\rangle
+\tau t x_d^0|\eta|,
$$ with $\tau>0,$ and $x_d^0>0,$ fixed. These functions appear when freezing coefficients in the model case $\Gamma=\{x_d=0\},$ $ X_+=\{x_d>0\},$ and $ X_-=\{x_d<0\}$ and in the analysis of the operator $P=D_{x_d}-i x_d|D_x|.$   Moreover, for $\eta\neq 0,$ and all $t>0,$ one has that $\operatorname{Im}\Phi_{i,x_d^0}>0.$ See also Corollary \ref{Reg:pro:phase:t}. Note that in the general case a sufficient condition in order to have an admissible weight $\chi,$ is the strict positivity conditon $|q_1|>0$ together with the hypothesis that the real bicharacteristics
lie in \(X_+\) or in \(X_-\), see Remark \ref{admissible:chi}.
\end{remark}

\subsection{Application:  First order Hyperbolic PDEs}\label{A:HPDE:FO}

Denote $\partial_t$ the partial derivative with respect to the time variable $t\in [0,T],$ and let $D_t=-i\partial_t.$ Let us consider the Cauchy problem for a first-order classical pseudo-differential operator $A,$
\begin{equation}\label{Cauchy:problem:order:m:II:2}\begin{cases}D_tv-A v=0 ,& (t,x)\in [0,T]\times X,
\\ v(0,x)=f(x) .&   \end{cases}
\end{equation} We assume that its principal symbol $a(t,x,\xi),\,(t,x,\xi)\in [0,T]\times (T^{*}X\setminus \{0\}),$ has non-negative imaginary part, namely, $a$ satisfies 
\begin{equation}\label{positivity:phase:function}
\textnormal{Im}[a(t,x,\xi)]> 0, \,|\xi|\neq 0.    
\end{equation}
The solution operator $U(t)$ of \eqref{Cauchy:problem:order:m:II:2} can be realised as a Fourier integral operator of order zero with a global complex phase function of positive type, see \cite[Page 117]{Ruzhansky:CWI-book} and also Laptev, Safarov and Vassiliev \cite{Laptev:Safarov:Vassiliev} for details. 
\begin{theorem}\label{PDE:Complex:Char}
Let us assume that $U$ is admissible for the cinematic curvature condition in the sense of Definition \ref{CCC:Admissible:1} and let $\dim(X)=2.$  

Let  $p\geq 4,$ and assume that $\sigma<\frac{1}{p}.$
Then the solution $v$ of the Cauchy problem
\eqref{Cauchy:problem:order:m:II:2} satisfies
$  
\chi v(\cdot,\cdot)\in L^p(X\times [0,T]),
$  and $$ 
    \Vert \chi(x,t) v(x,t)\Vert_{L^p(X\times[0,T])}\lesssim_{\sigma}\Vert f\Vert_{L^p_{s_p-\sigma}(X)},$$ 
\end{theorem} for all admissible function $\chi\in C^{\infty}(X\times [0,T])$ in the sense of Definition \ref{admissible:PH:X}.
\begin{remark}
    It was proved by Ruzhansky in  \cite[Page 117]{Ruzhansky:CWI-book} the sharp-time-dependent estimate 
    $$
    \Vert\chi(x) v(x,t)\Vert_{L^p(X\times[0,T])}\lesssim_{\chi,\sigma}\Vert f\Vert_{L^p_{s_p}(X)},$$  for any $\chi\in C^{\infty}_0(X).$ Similarly, as in the local smoothing conjecture proposed by Sogge \cite{Sogge1991} for the wave equation, the model \eqref{Cauchy:problem:order:m:II} exhibits a gain of regularity of $\sigma<1/p$ derivatives when averaging the $L^p$-norm in time. 
\end{remark}
\begin{remark}\label{discussion:positivity}
     The property \eqref{positivity:phase:function}, or the same property on a general manifold $X,$ that is,     \begin{equation}
\textnormal{Im}[a(t,x,\xi)]> 0, \,(x,t,\xi)\in (T^*X\setminus (0))\times [0,T],   
\end{equation}
     is discussed e.g. in Tr\`eves \cite[Page 524, Remark 1.2]{Treves:1980:Vol2}. This condition appear for instance in hypoellipticity criteria for hyperbolic PDEs of arbitrary order and also when $A$ is elliptic. For instance in the analysis of operators of the form \eqref{eq:5.4.10} with complex characteristics, see  Tr\`eves \cite[Page 526]{Treves:1980:Vol2}. A curious point is that if $t>0,$ there are some reductions in computing $U(t)$, for instance if $a=ib,$ with $b>0.$ However still, on local coordinates of the manifold, the operator norm of $U(t)$ depends on $t,$ and what makes here the problem interesting from the point of view of harmonic analysis is that smoothing estimates take the average of these operator norms in time. 
     
     Moreover, if $b(x,t,\theta)>0$ on a dense set of $t\in [0,T],$ we have $\textnormal{Im}(\Phi(x,t,\theta))>0,$ for all $0<t\leq T,$ see (1.43) in Tr\`eves \cite[Page 524]{Treves:1980:Vol2}.
\end{remark}
\subsection{Global in space {\it Local Smoothing Estimates} for FIOs with real-valued phases revisited}

We end this section with applications of our methods to the global boundedness of Fourier integral operators with real-valued phases, namely, without assumptions of compact support on the symbol (and on the phase).

Indeed, we prove the following result:

\begin{corollary}[Linear smoothing estimate for FIOs]\label{LSC:real-valued:phases} Let $d\geq 2.$ Let $T_a^\phi $ be a Fourier integral operator of order $m\in \mathbb{R},$ and with a real-valued non-degenerate phase function satisfying the {\it cinematic curvature condition}.

Let us assume that the phase function has the form $\phi(x,t,\xi)=x\cdot\xi+\Phi(x,t,\xi),$ and assume that $\Phi$ satisfies, for every multi-index $\alpha$, the phase inequalities
\[
|\partial_\xi^\alpha\nabla_\xi\Phi(x,t,\xi)|
 \leq C_\alpha\langle\xi\rangle^{-|\alpha|},\,|\xi|\neq 0.
\]
Assume also that the symbol $a\in S^m(\mathbb{R}^d\times \mathbb{R}_t^+\times\mathbb{R}^d)$ has order $m$ (without assumptions of having compact support).
\begin{itemize}
    \item Let $d=2.$ For any $p\geq 4,$ and $\sigma<\frac{1}{p},$ we have that 
\begin{equation}
    \Vert T_a^\phi f \Vert_{L^p(\mathbb{R}^d\times \mathcal{I})}\lesssim \Vert f\Vert_{L^p_{s}(\mathbb{R}^d)},\, s=m+\frac{1}{2}-\frac{1}{p}-\sigma.
\end{equation} 
\item  Let $d\geq 3,$ odd. Let us assume that its symbol has the form $ 
a=a_1(x,t)\otimes a_2(\xi)\in S^m(\R^{d+1}\times\R^d)\cap C^\infty(\R^{d}_{x}\times \R_t^+,C^\infty(\R^d_\xi)).$ Then, for any $p\geq \overline{p}_d,$ and $\sigma<\frac{1}{p},$ we have that 
\begin{equation}
    \Vert T_a^\phi f \Vert_{L^p(\mathbb{R}^d\times \mathcal{I})}\lesssim \Vert f\Vert_{L^p_{s}(\mathbb{R}^d)},\, s=m+(d-1)\left(\frac{1}{2}-\frac{1}{p}\right)-\sigma.
\end{equation} 
\end{itemize}
\end{corollary}
\begin{remark}
    The global continuity of Fourier integral operators, that is, without
assuming compact support in either the spatial variable or the frequency
variable, provides a more suitable framework for the analysis of PDEs. In this direction,
Guth, Wang and Zhang \cite{GuthWangZhang} developed the proof of local smoothing conjecture of Sogge for $d=2.$ Previous results for global estimates include Peral \cite{Peral1980} and
Miyachi \cite{Miyachi1980} who established $L^p$-estimates for the wave
operator.
On their part, Ruzhansky \cite{Ruzhansky:CWI-book}, in his monographs, together with Ruzhansky and Sugimoto
\cite{Ruzhansky2006,Ruzhansky:Sugimoto}, have proved global $L^2$-boundedness
theorems and weighted Sobolev $L^2$ estimates for a class of Fourier integral
operators, show in a systematic way that dispensing with compact support
assumptions allows one to capture the global behaviour of the operator, which
is indispensable for obtaining optimal space-time smoothing estimates in the
study of dispersive and wave-type PDEs. Other developments include the work of Dos Santos Ferreira and Staubach \cite{Dos:Santos2014}, the works \cite{Staubach2021,Staubach} and references therein just to mention a few.
\end{remark}
\begin{remark}
    In the case of invariant phases $\phi(t,x,\xi)=x\cdot \xi+\Phi(t,\xi)$ in order to get local smoothing estimates one can reduce the order of derivatives to $[n/p]+1,$ in the $x$-variable, see Theorem \ref{Finite:regularity}.
\end{remark}
\begin{remark}
     Examples, as the ones constructed by Bourgain \cite{Bourgain1991,Bourgain1995} can be used as models to identify Fourier integral operators that satisfy the cinematic curvature condition but for which local smoothing fails for all $\sigma < \frac{1}{p},$ whenever $p < \overline{p}_d$.
\end{remark}

\subsection{Strategy of the proof} According to the methods available in the literature (before the strong disruption caused by Open AI, where for instance, an apparent proof of the local smoothing conjecture was released, see \cite{OpenAI26}) one can use two methods, if the symbol $a:=a(t,x,\xi)$ has compact support:
\begin{itemize}
    \item For $d=2,$ one can follow the approach by Guth, Wang and Zhang \cite{GuthWangZhang} and adapted by  Gao, Liu, Miao, and Xi \cite{GaoLiuMiaoXi2023} for Fourier integral operators with real-valued phase functions of proving the corresponding $L^4$-estimate for the corresponding {\it C\'ordoba square function operator}. 
    \item In the case $d$ odd, other further developments has been established recently, by  Beltran Hickman and Sogge \cite{BeltranHickmanSogge} by proving the corresponding decoupling type estimates, in the research direction opened by the proof of the celebrated {\it decoupling conjecture} proved by Bourgain and Demeter \cite{Bourgain:Demeter:2015}.
\end{itemize}
So, the proof of Theorem \ref{Th:complex:phases} when $a:=a(t,x,\xi)$ has compact support and then the case $d=2,$ consists of three parts: 
\begin{itemize}
    \item (i) we establish the following geometric Fourier analysis inequality
\begin{equation}    \left\|\left(\sum_{\theta}|F^\lambda_{\theta} f|^2\right)^{\frac12}\right\|_{L^4(\mathbb{R}^2)}
\lesssim \lambda^{\frac{1}{4}+\varepsilon}\|f\|_{L^4(\mathbb{R}^2)},
\qquad 2\leq p\leq4,
\end{equation} in Proposition \ref{Cordoba:type}. See Section \ref{preliminaries} for the definition of $F^\lambda_{\theta}. $ This geometric inequality heavily rely on the associated {\it Nikodim maximal function}
$$\mathscr{M}g(y):=\sup_{\theta}\smallint_{\mathbb{R}^2}\smallint_{\mathbb{R}}|K^\lambda_\theta (x,t,y)g(x,t)|dxdt,
        $$ and the geometry of complex canonical relations. 
For its analysis we  use the approach in Mockenhaupt, Seeger, and Sogge \cite{Mockenhaupt:Seeger:Sogge1993}.
 \item (ii) One needs to establish the $L^4$-boundedness of the corresponding {\it  Cordoba square function operator}   $$   \Vert F^\lambda f \Vert_{L^4(\mathbb{R}^2_x\times \mathbb{R}_t)}\lesssim \left\|\left(\sum_{\theta}|F^\lambda_{\theta} f|^2\right)^{\frac12}\right\|_{L^4(\mathbb{R}^2)} +\lambda^{-N}\Vert f\Vert_{L^4(\mathbb{R}^2)}.$$
Both estimates above, one for the Cordoba square function operator and for the Nikodim maximal function implies the $L^4$-estimate: 

\begin{equation}
    \Vert F^\lambda f \Vert_{L^4(\mathbb{R}^2_x\times \mathbb{R}_t)}\leq C_\varepsilon\lambda^{\frac{1}{4}+\varepsilon} \Vert f\Vert_{{L^4(\mathbb{R}^2_x)}}.
\end{equation} The case $d=2D+1$ odd considered in Corollary \ref{Th:complex:phases:cccc}  is reduced to the analysis in \cite{BeltranHickmanSogge} in Section \ref{Appendix:DE}.
\item Finally, (iii) we have to develop a new {\it local-to-global extension method} (see Subsection \ref{ltg}) on Lebesgue spaces $L^p,$ for all $1<p<\infty,$ in order to remove the assumption of compactness of the symbol in the $x$-variable.
\end{itemize}

\subsection{Organisation of the manuscript}
This work is organised as follows. In Section \ref{preliminaries} we provide the proof of Theorem \ref{Th:complex:phases}. In Section \ref{Poincar:BVP:Section} we provide applications to the interior boundary value problem (Poincar\'e's problem) presenting the proof of Theorem \ref{Th:Poincare}. Section \ref{Complex:Characteristics:Section} is dedicated to the proof of Theorem \ref{PDE:Complex:Char} as an application to hyperbolic PDEs with complex characteristics. Finally, in the appendix of Section \ref{Appendix:DE} we record the results used here about decoupling estimates to prove Corollary \ref{Th:complex:phases:cccc}. In Subsection \ref{Real:Decoupling} we prove Corollary \ref{LSC:real-valued:phases}.  For the terminology use in this manuscript about the theory of Fourier integral operators we refer to Stein \cite{SteinBook1993}, Ruzhansky  \cite{Ruzhansky:CWI-book} and  Tr\`eves \cite{Treves:1980:Vol2}.

\section{Local Smoothing and complex canonical relations: case $d=2$}\label{preliminaries}
The aim of this section is to prove Proof of Theorem \ref{Th:complex:phases} in the case where the symbol $a:=a(x,t,\xi)$ has compact support in $(x,t),$ and what is important, that essentially, the operator norm of $F$ depends on the size of the support of the symbol, plus other controllable quantities, seminorms of the gradient of the phase, etc. 

\subsection{Proof of Theorem \ref{Th:complex:phases} for symbols of compact support}
Observe that without loss of generality we can assume that $m=0.$ So, under the hypothesis of Theorem \ref{Th:complex:phases}, the problem is further reduced to showing that  the operator 
\begin{equation}
    F^\lambda f(x,t)=\smallint_{\mathbb{R}^2}e^{i\phi^\lambda(x,t,\xi)}a^\lambda(x,t,\xi)\widehat{f}(\eta)d\xi,
\end{equation} with phase
\begin{equation}
    \phi^\lambda(x,t,\xi)=\lambda \phi\left(\frac{x}{\lambda},\frac{t}{\lambda},\xi\right),\,  a^\lambda(x,t,\xi)=a\left(\frac{x}{\lambda},\frac{t}{\lambda},\xi\right),
\end{equation} satisfies the $L^4$-estimate, 
\begin{equation}
    \Vert F^\lambda f \Vert_{L^4(\mathbb{R}^2_x\times \mathbb{R}_t)}\leq C_\varepsilon\lambda^{\frac{1}{4}+\varepsilon} \Vert f\Vert_{{L^4(\mathbb{R}^2_x)}}.
\end{equation} For this argument see e.g.  \cite[Page 85]{BHS:2021}. In other words we claim the following lemma holds. The following Lemma \ref{Fundamental:L4:lemma} implies  Theorem \ref{Th:complex:phases}.
\begin{lemma}\label{Fundamental:L4:lemma} Let us assume that $F$  has a symbol of order $m=0$.  For every $\varepsilon>0,$ there exists $C_\varepsilon>0,$ such that 
\begin{equation}
    \Vert F^\lambda f \Vert_{L^4(\mathbb{R}^2_x\times \mathbb{R}_t)}\leq C_\varepsilon\lambda^{\frac{1}{4}+\varepsilon} \Vert f\Vert_{{L^4(\mathbb{R}^2_x)}}.
\end{equation}
\end{lemma}

Next, we consider a decomposition that dates back to the {\it ball multiplier theorem}  due to Fefferman \cite{Fefferman}.
Let $1\leq R\leq \lambda.$ We decompose the $\eta$-support
 of $a^\lambda$ angularly by cutting $\mathbb{S}^1,$ into $\sqrt{R}$-arcs $\theta,$ each $\theta$ spreading an angle proportional to $\sqrt{R}^{-1}.$ Let $\{\chi_\theta\}_\theta,$ be a family of smooth functions in $\mathbb{R}^2\setminus\{0\},$ such that 
 \begin{equation}
     \sum_\theta \chi_\theta(\xi)=0,\, \xi\in \mathbb{R}^2 \setminus\{0\}.
 \end{equation} For the symbol 
 $$a^\lambda_\theta(x,t,\xi):=a^\lambda(x,t,\xi)\chi_\theta(\xi),$$ we consider the Fourier integral operator
 $$F^\lambda_\theta f(x,t)=\smallint_{\mathbb{R}^2}e^{i\phi^\lambda(x,t,\xi)}a^\lambda_\theta(x,t,\xi)\widehat{f}(\eta)d\xi, \,\,f\in C^\infty_0(\mathbb{R}^2).$$ We have the decomposition
 \begin{equation*}
   \forall f\in C^\infty_0(\mathbb{R}^2),\, F^\lambda f =\sum_{\theta} F^\lambda_\theta f.
 \end{equation*}
In order to prove Theorem \ref{Th:complex:phases} when the symbol has compact support in $ (x,t)$ from  Lemma \ref{Fundamental:L4:lemma}, one can prove even a stronger estimate. We will prove in Proposition \ref{Cordoba:type} below, that the following geometric Fourier analysis inequality
\begin{equation}
    \left\|\left(\sum_{\theta}|F^\lambda_{\theta} f|^2\right)^{\frac12}\right\|_{L^4(\mathbb{R}^2)}
\lesssim \lambda^{\frac{1}{4}+\varepsilon}\|f\|_{L^4(\mathbb{R}^2)},
\qquad 2\leq p\leq4,
\end{equation} holds. Indeed, C\'ordoba's type Theorem \ref{Cordoba:Square:Estimate} below allows us to compare
$$   \Vert F^\lambda f \Vert_{L^4(\mathbb{R}^2_x\times \mathbb{R}_t)}\lesssim \left\|\left(\sum_{\theta}|F^\lambda_{\theta} f|^2\right)^{\frac12}\right\|_{L^4(\mathbb{R}^2)} +\lambda^{-N}\Vert f\Vert_{L^4(\mathbb{R}^2)}.$$

So, in order to finish the proof of Proof of Theorem \ref{Th:complex:phases}, two main results are required to be proved:
\begin{itemize}
    \item one, Proposition \ref{Cordoba:type}, which requires the validity of a Nikodim maximal function  estimate for complex-valued phase functions. This estimate is proved in Lemma \ref{Nikodim:estimate:scaled:8kernel} below. We will consider a maximal function
        \begin{equation}        \mathscr{M}g(y):=\sup_{\theta}\smallint_{\mathbb{R}^2}\smallint_{\mathbb{R}}|K^\lambda_\theta (x,t,y)g(x,t)|dxdt,
        \end{equation} for the scaled kernel $K^\lambda_\theta (x,t,y),$ and we will prove  that
        $\mathscr{M}:L^2(\mathbb{R}^2_x\times \mathbb{R}_t)\rightarrow L^2(\mathbb{R}^2_y),$ is bounded and
\begin{equation}
    \Vert \mathscr{M} \Vert_{\mathscr{B}(L^2(\mathbb{R}^2_x\times \mathbb{R}_t),L^2(\mathbb{R}^2_y))}\lesssim_{\varepsilon} \lambda^{\frac{1}{2}+\varepsilon}.
\end{equation} An important tool to prove this fact will be use as in \cite[Page 1957, Theorem A.1]{GaoLiuMiaoXi2023} an estimate due to Mockenhaupt, Seeger, and Sogge \cite{Mockenhaupt:Seeger:Sogge1993}, see Lemma \ref{MSS:Lemma:1993}.
    \item The proof of  Theorem \ref{Cordoba:Square:Estimate}. For this, our analysis reduces the proof to verify that the scaled kernel in \eqref{Kernel:scaled}, after a second partition of unity as in the classical work of Seeger, Sogge and Stein, 
    \begin{equation}
K_\theta^\lambda(x,t,y)=\smallint\limits_{\mathbb{R}^2}e^{ i\phi_\mu^{\lambda}(x,t,\eta)}a^\lambda_\theta(x,t,\eta)e^{-(1+i\mu)\textnormal{Im}(\phi^{\mu}_\lambda(x,t,\eta))}d\eta,   
\end{equation} allows a symbol $a^\lambda_\theta(x,t,\eta)$ satisfying the qualitative conditions in  in Subsection 2.2 of Gao, Liu, Miao, and Xi \cite{GaoLiuMiaoXi2023}.
\end{itemize}
 We present the proof to these results in the next Subsection \ref{Subsection:Nikodym} and Subsection \ref{Cordoba:Square:Section}, respectively.  The following result will be important for our further analysis.
\begin{theorem}[Cordoba square function theorem]\label{Cordoba:Square:Estimate} Let use consider that $F$ has symbol of order $\mu=0.$ Then, 
\begin{equation} 
    \forall \varepsilon>0,\,\forall N=N_\varepsilon,\,\exists C_\varepsilon>0,\,
\end{equation} such that
  \begin{equation}\label{Cordoba:Theorem:General}
      \Vert F^\lambda f\Vert_{L^4(\mathbb{R}^2\times \mathbb{R}_t)}\leq C_\varepsilon \lambda^{\varepsilon}\left\Vert\left(\sum_\theta|F^\lambda_\theta f|^2\right)^{\frac{1}{2}} \right\Vert_{L^4(\mathbb{R}^2_x\times \mathbb{R}_t)}+C_N\lambda^{-N}\Vert f\Vert_{L^4(\mathbb{R}^2_x)}.
  \end{equation}  
\end{theorem}
The proof of Theorem \ref{Cordoba:Square:Estimate}  will be presented in Subsection \ref{Cordoba:Square:Section}. An important notion used in the proof of this theorem is the one of microlocal support presented in the next subsection.

\subsection{Microlocal support vs Fourier support} The following notion will be important for our further analysis. It tries to measure the size of the Fourier support of a function. 
\begin{definition}\label{microlocal:support}
    We say that a smooth function $F:B_\lambda\rightarrow \mathbb{R}$ has \textit{microlocal support} essentially contained in the $\lambda^{-1}$-n.b.h of a set $S\subset B_\lambda\times \mathbb{R}^3,$ if 
    \begin{equation}
        \forall \varepsilon\in (0,1),\forall 1\leq R\leq R\leq \lambda^{1-\varepsilon},\forall \psi^\lambda:=\psi\left(\frac{z}{\lambda},\xi\right),\,
    \end{equation} such that 
    \begin{equation}
        \psi^\lambda\equiv 1,\textnormal{ on a }R^{-1}-\textnormal{n.b.h  of }S,
    \end{equation}one has that
    \begin{equation}
        G(\omega):=\mathscr{F}^{-1}\left[\mathscr{F}((1-\psi^\lambda(\cdot,\xi) )F)(\xi)\right]=\textnormal{RapDec}(R)\Vert F\Vert_{L^1(\mathbb{R}^2_x\times \mathbb{R}_t)}.
    \end{equation} Here we have used $A=\textnormal{RapDec}(\lambda) B,$ if for all $N,$ there exists $C_N>0$ such that $A\leq C_N \lambda^{-N},$ when $\lambda\geq 100.$
\end{definition}
\begin{remark}
    Note that 
    \begin{align*}
      G(\omega) &:=\mathscr{F}^{-1}\left[\mathscr{F}((1-\psi^\lambda(\cdot,\xi) )F)(\xi)\right] =(2\pi)^{-\frac{3}{2}}\smallint_{\mathbb{R}^2_x\times \mathbb{R}_t}e^{i \omega \xi} (\mathscr{F}((1-\psi^\lambda(\cdot,\xi) )F)(\xi)d\xi\\
      &= (2\pi)^{-3} \smallint_{\mathbb{R}^2_x\times \mathbb{R}_t}\smallint_{\mathbb{R}^2_x\times \mathbb{R}_t} e^{i (\omega-z) \xi} (1-\psi^\lambda(z,\xi) )F(z)dz d\xi.
    \end{align*} So, Definition \ref{microlocal:support}, is just a reformulation of the one  given in Definition 2.1 in \cite{GaoLiuMiaoXi2023}. 
\end{remark}
\begin{remark}
The function $F=F^\lambda f,$ has microlocal support essentially contained in a $\lambda^{-1}$-n.b.h of the set
    $$\tilde{\mathscr{C}}=\{(z,\xi): |\xi-\nabla_z\phi^\lambda(z,\eta)|=0,\, (z,\eta)\in \textnormal{supp}(a^\lambda) \},$$

    and the microlocal support of   $F=F^\lambda f,$ at $z$ is essentially contained in a $\lambda^{-1}$-n.b.h of the set
    $$\tilde{\mathscr{C}_z}=\{\xi: |\xi-\nabla_z\phi^\lambda(z,\eta)|=0,\, \eta\in \textnormal{supp}(a^\lambda(z,\cdot)) \}.$$ Similarly, the microlocal support of   $F_\theta=F^\lambda_\theta f,$ at $z$ is essentially contained in a $\lambda^{-1}$-n.b.h of the set
    $$\tilde{\mathscr{C}_z^{\theta}}=\{\xi: |\xi-\nabla_z\phi^\lambda(z,\eta)|=0,\, \eta\in \textnormal{supp}(a^\lambda_\theta(z,\cdot)) \}.$$
However, compared with the case of    real-valued phases, we have an additional difficulty in dealing with the sets  $\tilde{ \mathscr{C}_z^{\theta}},$ $\tilde{\mathscr{C}_z}$ and $\tilde{\mathscr{C}},$ since the function 

$$\Phi(z,\xi,\eta):=\xi-\nabla_z\phi^\lambda(z,\eta)$$ is complex-valued, and we want to avoid an analysis of complex canonical relations. Indeed, to do so, we write
\begin{equation}\label{Kernel:scaled:2}
K_\theta^\lambda(x,t,y)=\smallint\limits_{\mathbb{R}^2}e^{ i\phi_\mu^{\lambda}(x,t,\eta)}a^\lambda_\theta(x,t,\eta)e^{-(1+i\mu)\textnormal{Im}(\phi^{\mu}_\lambda(x,t,\eta))}d\eta,   
\end{equation}
where 
$$\phi^{\lambda}_\mu(x,t,\eta):=\textnormal{Re}(\phi^\lambda(x,t,\eta))+\mu(\textnormal{Im}(\phi^\lambda(x,t,\eta)),\, $$ The choice of the parameter $\mu$ will be clarified later but until now we consider $\phi^{\mu}_\lambda(x,t,\eta)$ to be a  non-degenerate phase. This holds for almost all $\mu$ since $\phi_{i}^\lambda=\phi^\lambda$ is non-degenerate, then the determinant of second derivatives in function of $\mu$ is polynomial, and it should have only a discrete number of zeroes. As a consequence, the microlocal support of   $F=F^\lambda f,$ at $z$ is essentially contained in a $\lambda^{-1}$-n.b.h of the set
    $$\mathscr{C}_z=\{\xi: \xi-\nabla_z\phi^\lambda_\mu(z,\eta)=0,\, \eta\in \textnormal{supp}(a^\lambda(z,\cdot)) \}.$$ Similarly, the microlocal support of   $F_\theta=F^\lambda_\theta f,$ at $z$ is essentially contained in a $\lambda^{-1}$-n.b.h of the set
    $$\mathscr{C}_z^{\theta}=\{\xi: \xi-\nabla_z\phi^\lambda_\mu(z,\eta)=0,\, \eta\in \textnormal{supp}(a^\lambda_\theta(z,\cdot)) \}.$$
\end{remark} To understand better these sets let us make a change of local coordinate systems. We explain it as follows.

\subsubsection{A suitable change of variables} Let us follow  Gao, Liu, Miao, and Xi \cite{GaoLiuMiaoXi2023}.
The change of variables:
\begin{align*}
    (x,t)\mapsto (u,t)\textnormal{ such that, } u=   \nabla_\eta[\phi_\mu(x,t,\eta)],
\end{align*} is analysed before in the n.b.h. of a point $(x_0,t_0),$ arbitrary but fixed in the spatial support of the symbol.

Let $(x_0,t_0,\eta_0)$ be an element in the support of the symbol. 
Define $u_0= \nabla_\eta\phi_\mu(x_0,t_0,\eta_0),$ 
and let

$$G(x,t,u,\eta):=\nabla_\eta[\phi_\mu(x,t,\eta)]-u.$$ Note that 
$$G(x_0,t_0,u_0,\eta_0)=0.$$
Since, we can assume $\mu$ such that
$$D_x G(x,t,u,\eta)=D_x \nabla_\eta[\phi_\mu(x,t,\eta)]=\partial_{x,\eta}^2 \phi_\mu(x,t,\eta),\, \textnormal{det}(\partial_{x,\eta}^2 \phi_\mu)\neq 0,$$
then, there exists a diffeomorphism $\varkappa$ in a n.b.h $U_{0}$ of $x_0,$ and a n.b.h $W=W_{(t_0,u_0,\eta_0)}$ of $(t_0,u_0,\eta_0),$  such that 
$$x=\varkappa(t,u,\eta):=x_\eta(u,t),$$ and where 
$$ \forall (t,u,\eta)\in W,\,  G(\varkappa(t,u,\eta),t,u,\eta)=0.$$ On $W,$ one has that $G\equiv 0,$ or equivalently, that
$$u= \nabla_\eta[\phi_\mu(x,t,\eta)]= \nabla_\eta\phi_\mu(\varkappa_\eta(u,t),t,\eta).$$
In our further analysis, we consider the mapping 
\begin{align*}
    (x,t)\mapsto (u,t)\textnormal{ such that, } u= \nabla_\eta\phi_\mu(\varkappa_\eta(u,t),t,\eta)\equiv  \nabla_\eta[\phi_\mu(x,t,\eta)],
\end{align*} in a small n.b.h of $(x_0,t_0)$ containing $U_0\times \{t_0\}.$

One can assume that $(x_0,t_0)=(0,0)$ as in \cite[Page 1932]{GaoLiuMiaoXi2023}.  Also, since $u=   \nabla_\eta[\phi_\mu](x,t,\eta,)$ and $\lambda\gg1,$ for a fixed n.b.h. $W$ of $(x_0,t_0)=(0,0),$ and for $$\eta=\eta_\theta,\textnormal{   and   }x_{\eta_\theta}=:x_\theta,$$
one has that $x_\theta^\lambda:B_\lambda \rightarrow B_\lambda,$ and 
$$\frac{u}{\lambda}=\nabla_\eta \phi_\mu\left(\frac{1}{\lambda}x_\theta(\frac{u}{\lambda},\frac{t}{\lambda})\lambda,\frac{t}{\lambda},\eta_\theta\right),$$ from which we have that
$$u=\nabla_\eta[\lambda\phi_\mu]\left(\frac{x_\theta^\lambda(u,t)}{\lambda},\frac{t}{\lambda},\eta_\theta\right)=\nabla_\eta\phi^\lambda_\mu(x_\theta^\lambda(u,t),t,\eta_\theta). $$
By Euler's identity, as $\phi_\mu$ is homogeneous of order $1$ at $\eta\neq 0,$ one has that 
$\phi^\lambda_\mu=(\nabla_\eta\phi^\lambda_\mu,\eta),$ and then
$$ \phi^\lambda_\mu(z,\eta_\theta)= (\nabla_\eta\phi^\lambda_\mu(z,\eta_\theta),\eta_\theta)=(u,\eta_\theta).$$
Consider the phase 
$$\widetilde{\phi_\theta^\lambda}:=\phi^\lambda_\mu(x_\theta^\lambda(u,t),t,\eta),$$ then
$$\nabla_u \widetilde{\phi_\theta^\lambda}=\nabla_u  \phi^\lambda_\mu(x_\theta^\lambda(u,t),t,\eta) = \nabla_u(u,\eta)=\eta, $$ and then
\begin{equation}
    \nabla_{u,t} \widetilde{\phi_\theta^\lambda}=(\eta,0).
\end{equation}
Based on this change of variables analysis, an useful fact is the following:

    {\it $\bullet$ If $0<\varepsilon\ll 1,$ and $1\leq R\leq \lambda^{1-\varepsilon},$ then, the {\it Fourier support} of     $$\widetilde{F}_\theta:=F_\theta(x_\theta^\lambda(u,t),t)$$ 
    is essentially contained in a $\lambda^{-1}$-n.b.h of
    \begin{equation}
        N_\theta=\left\{(\xi',\xi_3):|\xi_3|\sim 1,\, \left|\frac{\xi'}{|\xi'|}-\eta_\theta\right|\lesssim R^{-\frac{1}{2}}|\right\}.
    \end{equation}}

\subsection{Nikodim maximal function  and complex-valued phase functions}\label{Subsection:Nikodym}
The aim of this subsection is to prove in Proposition \ref{Cordoba:type} the following geometric Fourier analysis inequality
\begin{equation}
    \left\|\left(\sum_{\theta}|F^\lambda_{\theta} f|^2\right)^{\frac12}\right\|_{L^4(\mathbb{R}^2)}
\lesssim \lambda^{\frac{1}{4}+\varepsilon}\|f\|_{L^4(\mathbb{R}^2)},
\qquad 2\leq p\leq4,
\end{equation} under the assumption that the FIO $F$ has a complex-valued function with an associated Melin-Sj\"ostrand type phase satisfying the cinematic curvature condition. 

All the analysis will be constructed in order to allow that for the family of tubes,
\begin{equation}
T_{\theta,y}:=\{|t|\leq \lambda: |\Pi_{\eta_\theta} (\nabla_\eta\phi^\lambda_\mu(x,t,\eta_\theta)-y)|\lesssim 1, |\Pi_{\eta_\theta}^{\perp} (\nabla_\eta\phi^\lambda_\mu(x,t,\eta_\theta)-y)| \},    
\end{equation} the corresponding {\it Nikodim maximal function}
\begin{equation}        \mathscr{N}'g(y):=\frac{1}{|{T}_{\theta,y}| }\smallint_{{T}_{\theta,y}}|g(x,t)|dx dt\,y\in \mathbb{R}^2
    \end{equation}
has a suitable $L^2$-dependent operator norm in $\lambda.$ Let us start, by considering the kernel
\begin{equation}
    K^\lambda_\theta(x,t, y)=\smallint_{\mathbb{R}^2}e^{i\phi^\lambda(x,t,\eta)-y\cdot \eta }a(x,t,\eta)d\eta,
\end{equation} of $F^{\lambda}_\theta.$ In general, one has the estimate
$$\smallint_{\mathbb{R}^n}|K_{\theta}^\lambda(x,t,y)|dy\lesssim \lambda^{m},$$ for FIOs with real-valued phases, see Seeger, Sogge and Stein \cite{SSS}.  One can also establish an analogue of this estimate in the setting of FIOs with complex-phases as we show in the following lemma. 
\begin{lemma}
    Let us assume that the phase $\phi$ satiesfies the Melin-Sj\"ostrand condition, i.e., that there exists $\mu\in \mathbb{R},$ such that
    $$(x,t,\eta)\mapsto \textnormal{Re}[\nabla_\eta\phi(x,t,\eta)]+\mu\textnormal{Im}[\nabla_\eta\phi(x,t,\eta)],$$ is non-degenerate, that is,
    $$\det[\partial_{z\eta}[\textnormal{Re}[\phi(x,t,\eta)]+\mu\textnormal{Im}[\phi(x,t,\eta)]]]\neq 0,\, z=x,y,$$ over the support $\textnormal{supp}(a(\cdot,\cdot,\cdot))$ of the symbol.  
    Then one has the decay
    $$\smallint_{\mathbb{R}^n}|K_{\theta}^\lambda(x,t,y)|dx\lesssim \lambda^{m},\,\smallint_{\mathbb{R}^n}|K_{\theta}^\lambda(x,t,y)|dy\lesssim \lambda^{m}.$$ 
 Consequently, for all $m\leq 0,$
 \begin{equation}
     \sup_{\theta,(x,y)\in \mathbb{R}^2} \smallint_{\mathbb{R}^n}|K_{\theta}^\lambda(x,t,y)|dx+ \sup_{\theta,(x,y)\in \mathbb{R}^2} \smallint_{\mathbb{R}^n}|K_{\theta}^\lambda(x,t,y)|dy\lesssim 1.
 \end{equation}
\end{lemma}
\begin{proof} The challenging part of the proof is to consider the phase $\phi$ complex-valued as  for FIOs with real-valued phases, the estimate was firstly proved by Seeger, Sogge and Stein \cite{SSS}. We can assume that $\mu=0$. Let us consider then that $\textnormal{Im}\phi\neq 0.$ 
As
$$ \phi^\lambda(x,t,\eta)-y\eta=(\phi^\lambda(x,t,\eta_\theta)-y\eta)+(\phi^\lambda(x,t,\eta)-\phi^\lambda(x,t,\eta_\theta),$$ we define
$$b_\theta^\lambda(x,t,y)=e^{i(\phi^\lambda(x,t,\eta)-\phi^\lambda(x,t,\eta_\theta))}a_\theta^\lambda(x,t,\eta),$$ to rewrite the kernel of $F^\lambda_\theta$ as
\begin{equation}
    K^\lambda_\theta(x,t, y)=\smallint_{\mathbb{R}^2}
    e^{i (\phi^\lambda(x,t,\eta_\theta)-y \eta) }b_\theta^\lambda(x,t,\eta)d\eta.
\end{equation} We split the vector $\eta \in \Gamma_\theta,$  as $\eta= \eta_\parallel+\eta_\perp,$ with 
$\eta_\parallel:=(\eta,\eta_\theta)\eta_\theta$ and $\eta_\perp:=\eta- \eta_\parallel.$ We consider the differential operator $\mathcal{L}_\eta$ with $\nabla_{Z}=(\partial_{Z_j})_{j}$ being the corresponding gradient in the coordinates of $Z:$
\begin{equation}
    \mathcal{L}_\eta:= \left(I-(\lambda^{-\frac{1}{2}}\nabla_{\eta_\perp},\lambda^{-\frac{1}{2}}\nabla_{\eta_\perp})\right)\left(I-(\nabla_{\eta_\parallel},\nabla_{\eta_\parallel})\right).
\end{equation}Integration by parts with $ \mathcal{L}_\eta$ allows us to estimate
\begin{align*}
     & K_{\theta}^\lambda(x,t,y)\\
    &= (1+|\Pi_{\eta_\theta} (\nabla_\eta\phi^\lambda(x,t,\eta_\theta)-y)|)^{-N} (1+\lambda^{-\frac{1}{2}}|\Pi_{\eta_\theta}^{\perp} (\nabla_\eta\phi^\lambda(x,t,\eta_\theta)-y)|)^{-N}\\
    &\vspace{2cm}\times K_{\theta,N}^\lambda(x,t,y),
\end{align*} where
$$K_{\theta,N}^\lambda(x,t,y)= \smallint_{\mathbb{R}^2}
    e^{i (\phi^\lambda(x,t,\eta_\theta)-y \eta) } \mathcal{L}_\eta^N(b_\theta^\lambda)(x,t,\eta)d\eta.$$
Since $a\in S^{m}_{1,0}(\mathbb{R}^n),$ we have that 
$$|\mathcal{L}_\eta^N(a_\theta^\lambda)(x,t,\eta)|\lesssim \lambda^{m}, \, |\mathcal{L}_\eta^N(b_\theta^\lambda)(x,t,\eta)|\lesssim \lambda^{m},$$  
and the same estimate holds for $b_\theta^\lambda,$ as stated above. In consequence
\begin{align*}
    &|K_{\theta,N}^\lambda(x,t,y)|\\
    &\lesssim (1+|\Pi_{\eta_\theta} (\nabla_\eta\phi^\lambda(x,t,\eta_\theta)-y)|)^{-N}(1+\lambda^{-\frac{1}{2}}|\Pi_{\eta_\theta}^{\perp} (\nabla_\eta\phi^\lambda(x,t,\eta_\theta)-y)|)^{-N}\\
    &\hspace{2cm}\times \lambda^m \smallint_{\eta-\textnormal{supp}(b_\theta^\lambda)}d\eta\\
    &\lesssim \lambda^{m-\frac{1}{2}}(1+|\Pi_{\eta_\theta} (\nabla_\eta\phi^\lambda(x,t,\eta_\theta)-y)|)^{-N} (1+\lambda^{-\frac{1}{2}}|\Pi_{\eta_\theta}^{\perp} (\nabla_\eta\phi^\lambda(x,t,\eta_\theta)-y)|)^{-N}.
\end{align*} Note that we have used that the support of $b_\theta^\lambda,$ namely, the set $\eta-\textnormal{supp}(b_\theta^\lambda),$ has area at most $\lambda^{-1}\times \lambda^{\frac{1}{2}}=\lambda^{-\frac{1}{2}},$ see \cite[Page 35]{Ruzhansky:CWI-book}.  

Now, using that \cite[Page 45, Lemma 1.9.2]{Ruzhansky:CWI-book}
\begin{equation}
    \forall z,\alpha,\beta\in \mathbb{R},\forall \mu\in \mathbb{R}, |\mu|\leq \frac{1}{4},\,1+\lambda|z-\alpha-i\beta|^2\geq \frac{1}{2}(1+\lambda(z-\alpha-\mu\beta)^2),
\end{equation} for almost every $\mu$ with $0<\mu< \frac{1}{4},$ we have that
\begin{align*}
&|K_{\theta,N}^\lambda(x,t,y)|
\lesssim 
\lambda^{m-\frac{1}{2}}(1+|\Pi_{\eta_\theta} (\textnormal{Re}[\nabla_\eta\phi^\lambda(x,t,\eta_\theta)]+\mu\textnormal{Im}[\nabla_\eta\phi^\lambda(x,t,\eta_\theta)] -y)|)^{-N} \\
&\hspace{2cm}\times(1+\lambda^{-\frac{1}{2}}|\Pi_{\eta_\theta}^{\perp} (\textnormal{Re}[\nabla_\eta\phi^\lambda(x,t,\eta_\theta)]+\mu\textnormal{Im}[\nabla_\eta\phi^\lambda(x,t,\eta_\theta)]-y)|)^{-N}.
\end{align*}
As the mapping
$$x\mapsto \textnormal{Re}[\nabla_\eta\phi^\lambda(x,t,\eta_\theta)]+\mu\textnormal{Im}[\nabla_\eta\phi^\lambda(x,t,\eta_\theta)],$$ is non-degenerate, we have that 
the change of variables
$$z:= \textnormal{Re}[\nabla_\eta\phi^\lambda(x,t,\eta_\theta)]+\mu\textnormal{Im}[\nabla_\eta\phi^\lambda(x,t,\eta_\theta)]-y)=:(z_{\eta_{\parallel}},z_{\eta_{\perp}}),$$
allows us to estimate
\begin{align*}
&\smallint_{\mathbb{R}^2}|K_{\theta,N}^\lambda(x,t,y)|dx\lesssim \lambda^{m-\frac{1}{2}}\smallint\smallint (1+|z_{\eta_{\parallel}}|)^{-N} \times(1+\lambda^{-\frac{1}{2}}|z_{\eta_\perp}|)^{-N}dz_{\eta_{\parallel}}dz_{\eta_{\perp}}\lesssim\lambda^{m}.
\end{align*}
for $N>1.$ The same argument implies that $\smallint_{\mathbb{R}^2}|K_{\theta,N}^\lambda(x,t,y)|dy\lesssim \lambda^{m}.$  The proof is complete.    
\end{proof}
Let us denote as before:
$$ \phi_\mu^\lambda(x,t,\eta):= \textnormal{Re}[\phi^\lambda(x,t,\eta)]+\mu\textnormal{Im}[\phi^\lambda(x,t,\eta)].$$

Note that the essential support of the kernel $K_\theta^\lambda,$ is contained for almost every $\mu\in \mathbb{R},$ with $0<\mu<\frac{1}{4},$ in a curved tube $T_{\theta,y},$ defined by
\begin{equation}
T_{\theta,y}:=\{|t|\leq \lambda: |\Pi_{\eta_\theta} (\nabla_\eta\phi^\lambda_\mu(x,t,\eta_\theta)-y)|\lesssim 1, |\Pi_{\eta_\theta}^{\perp} (\nabla_\eta\phi^\lambda_\mu(x,t,\eta_\theta)-y)| \},    
\end{equation} since
$$K_\theta^\lambda(x,t,y)=\smallint\limits_{\mathbb{R}^2}e^{ i\phi_\mu(x,t,\eta)}a^\lambda(x,t,\eta)e^{-(1+i\mu)\textnormal{Im}(\phi(x,t,\eta))}d\eta.$$
Since the phase function $\Phi:=\phi_\mu$ satisfies for almost every $\mu$ the cinematic curvature condition, we have that the following Nikodym-type maximal function estimate holds, indeed, see in \cite[Page 1957, Theorem A.1]{GaoLiuMiaoXi2023} the following result due to Mockenhaupt, Seeger, and Sogge \cite{Mockenhaupt:Seeger:Sogge1993}. 
\begin{lemma}\label{MSS:Lemma:1993}
    Let  $g\in L^{2}(\mathbb{R}^2_x\times \mathbb{R}_t),$ let us consider a phase function $\Phi:=\Phi(x,t,y)$ that satisfies the cinematic curvature condition, and let us consider
   the family of sets
   $$\mathbb{T}_{\theta,y}:=\{|t|\leq \lambda: |\nabla_\eta\Phi^\lambda(x,t,\eta_\theta)-y|\lesssim 1 \}.$$
    Consider the Nikodym maximal function
    \begin{equation}        \mathscr{N}g(y):=\frac{1}{|\mathbb{T}_{\theta,y}| }\smallint_{\mathbb{T}_{\theta,y}}|g(x,t)|dx dt,\,y\in \mathbb{R}^2,
    \end{equation} Then $\mathscr{N}:L^2(\mathbb{R}^2_x\times \mathbb{R}_t)\rightarrow L^2(\mathbb{R}^2_y),$ and 
    \begin{equation}
        \Vert \mathscr{N} \Vert_{\mathscr{B}(L^2(\mathbb{R}^2_x\times \mathbb{R}_t),L^2(\mathbb{R}^2_y))}\lesssim_{\varepsilon} \lambda^{-\frac{1}{2}+\varepsilon}. 
    \end{equation}
\end{lemma} As we have 
\begin{equation}
    T_{\theta,y}\subset \bigcup_{y'} \mathbb{T}_{\theta,y},
\end{equation} then
\begin{equation}        \mathscr{N}'g(y):=\frac{1}{|{T}_{\theta,y}| }\smallint_{{T}_{\theta,y}}|g(x,t)|dx dt\leq \textnormal{Avg}_{y'}\frac{1}{|\mathbb{T}_{\theta,y'}| }\smallint_{\mathbb{T}_{\theta,y}}|g(x,t)|dx dt,\,y\in \mathbb{R}^2
    \end{equation}
and as a consequence of the argument in  \cite[Page 1957, Theorem A.1]{GaoLiuMiaoXi2023},  \begin{equation}
        \Vert \mathscr{N}' \Vert_{\mathscr{B}(L^2(\mathbb{R}^2_x\times \mathbb{R}_t),L^2(\mathbb{R}^2_y))}\lesssim_{\varepsilon} \lambda^{-\frac{1}{2}+\varepsilon}. 
    \end{equation} The $L^2$-boundedness property of $\mathscr{N}'$ implies the following property.
    \begin{lemma}\label{Nikodim:estimate:scaled:8kernel}
        Let us consider the maximal function
        \begin{equation}        \mathscr{M}g(y):=\sup_{\theta}\smallint_{\mathbb{R}^2}\smallint_{\mathbb{R}}|K^\lambda_\theta (x,t,y)g(x,t)|dxdt.
        \end{equation}
        Then $\mathscr{M}:L^2(\mathbb{R}^2_x\times \mathbb{R}_t)\rightarrow L^2(\mathbb{R}^2_y),$ is bounded and
\begin{equation}
    \Vert \mathscr{M} \Vert_{\mathscr{B}(L^2(\mathbb{R}^2_x\times \mathbb{R}_t),L^2(\mathbb{R}^2_y))}\lesssim_{\varepsilon} \lambda^{\frac{1}{2}+\varepsilon}.
\end{equation}
    \end{lemma} 
Let us recall the following result due to Antonio C\'ordoba \cite{Cordoba1982}:
\begin{theorem} For all $\varepsilon>0,$ one has
   \begin{equation}
    \left\|\left(\sum_{\theta}|f_{\theta}|^2\right)^{\frac12}\right\|_{L^p(\mathbb{R}^2)}
\lesssim \lambda^{\varepsilon}\|f\|_{L^p(\mathbb{R}^2)},
\end{equation} in the range  $2\leq p\leq 4.$ 
\end{theorem}
Putting all the results of this section together give us the following boundedness property.
\begin{proposition}\label{Cordoba:type} We have that:
    \begin{equation}\label{Square:inequality}
    \left\|\left(\sum_{\theta}|F^\lambda_{\theta} f|^2\right)^{\frac12}\right\|_{L^4(\mathbb{R}^2)}
\lesssim \lambda^{\frac{1}{4}+\varepsilon}\|f\|_{L^4(\mathbb{R}^2)},
\qquad 2\leq p\leq4.
\end{equation}
\end{proposition}
\begin{proof}
    Observe that 
    \begin{align*}
        \left\|\left(\sum_{\theta}|F^\lambda_{\theta} f|^2\right)^{\frac12}\right\|_{L^4(\mathbb{R}^2)}^2=\sup_{\Vert g\Vert_{L^2}=1}\smallint_{\mathbb{R}^3}\sum_{\theta} |F^\lambda_{\theta} f(x,t)|^2 |g(x,t)|dxdt,
    \end{align*} and following the H\"older's inequality argument in  \cite[Page 1956]{GaoLiuMiaoXi2023}, one has that 
    \begin{align*}      &\smallint_{\mathbb{R}^3}\sum_{\theta} |F^\lambda_{\theta} f(x,t)|^2 |g(x,t)|dxdt\\
    &\lesssim  \left\|\sum_{\theta}|f_{\theta}|^2\right\|_{L^2(\mathbb{R}^2)} \Vert \sup_{\theta}\smallint_{\mathbb{R}^2}\smallint_{\mathbb{R}}|K^\lambda_\theta (x,t,y)g(x,t)|dxdt\Vert_{L^2(\mathbb{R}^2)}\\
    &= \left\|\left(\sum_{\theta}|f_{\theta}|^2\right)^{\frac{1}{2}}\right\|_{L^4(\mathbb{R}^2)}^{2}  \Vert \mathscr{M} \Vert_{\mathscr{B}(L^2(\mathbb{R}^2_x\times \mathbb{R}_t),L^2(\mathbb{R}^2_y))}\\
    &\lesssim_{\varepsilon}  \lambda^{2\varepsilon}\times \lambda^{\frac{1}{2}+2\varepsilon}\|f\|^{2}_{L^4(\mathbb{R}^2)}.
    \end{align*} Consequently,
    $$\left\|\left(\sum_{\theta}|F^\lambda_{\theta} f|^2\right)^{\frac12}\right\|_{L^4(\mathbb{R}^2)}^2\lesssim_{\varepsilon'}  \lambda^{\frac{1}{2}+2\varepsilon'}\|f\|^{2}_{L^4(\mathbb{R}^2)},$$ from which we get \eqref{Square:inequality}. The proof is complete.
\end{proof}

\subsection{Cordoba's square inequality for FIOs with complex phases}\label{Cordoba:Square:Section}

The aim of this subsection is to prove Theorem \ref{Cordoba:Square:Estimate}. In consequence, we are going to prove the following inequality
\begin{equation}
    \left\|\sum_{\theta}F^\lambda_{\theta} f\right\|_{L^4(\mathbb{R}^2)}\lesssim_{\varepsilon,N} \lambda^{\varepsilon}\left\|\left(\sum_{\theta}|F^\lambda_{\theta} f|^2\right)^{\frac12}\right\|_{L^4(\mathbb{R}^2)}+\lambda^{-N}\|f\|_{L^4(\mathbb{R}^2)}.
\end{equation}

\subsubsection{Quantitative conditions}

Let us consider the kernel
\begin{equation}\label{Kernel:scaled}
K_\theta^\lambda(x,t,y)=\smallint\limits_{\mathbb{R}^2}e^{ i\phi_\mu^{\lambda}(x,t,\eta)}a^\lambda_\theta(x,t,\eta)e^{-(1+i\mu)\textnormal{Im}(\phi^{\mu}_\lambda(x,t,\eta))}d\eta,   
\end{equation}
of $F^\lambda_\theta.$ In this way, it is realised as a Fourier integral operator of real-valued phase function $\phi_\mu,$ although, it is associated to a complex canonical relation.

\begin{lemma}\label{lemma:phase}
Let $\phi^\mu$ be a smooth complex-valued phase function and let
$a_\theta\in S^0_{1,0}$ be supported in a fixed compact subset of the
$(x,t)$-variables and in $\eta$ being supported in a closed ball of small radius. For $\lambda\geq 1$, define
$$
\phi_\lambda^\mu(x,t,\eta)
=
\lambda\phi^\mu
\left(\frac{x}{\lambda},\frac{t}{\lambda},\eta\right),
\qquad
a_\theta^\lambda(x,t,\eta)
=
a_\theta
\left(\frac{x}{\lambda},\frac{t}{\lambda},\eta\right).
$$
Assume that
$$
\operatorname{Im}\phi^\mu(x,t,\eta)\geq 0
$$
on the support of $a_\theta$. Then, for every multi-index
$\alpha,\beta$ and every $s\in\mathbb{N}_0$, there exists a constant
$C_{\alpha,\beta,s}>0$, independent of $\lambda$, such that
$$
\begin{aligned}
&\left|
\partial_\eta^\alpha
\partial_x^\beta
\partial_t^s
\left[
a_\theta^\lambda(x,t,\eta)
e^{-(1+i\mu)
\operatorname{Im}\phi_\lambda^\mu(x,t,\eta)}
\right]
\right|
\\
&\qquad\leq
C_{\alpha,\beta,s}\,
\lambda^{|\alpha|}
e^{-\operatorname{Im}\phi_\lambda^\mu(x,t,\eta)}.
\end{aligned}
$$
In particular, the dependence on $\lambda$ arising from differentiation in
the frequency variable $\eta$ is bounded by the factor
$\lambda^{|\alpha|}$.
\end{lemma}

\begin{proof}
Set
$$
q_\lambda(x,t,\eta)
=
\operatorname{Im}\phi_\lambda^\mu(x,t,\eta).
$$
Since
$$
\phi_\lambda^\mu(x,t,\eta)
=
\lambda\phi^\mu
\left(\frac{x}{\lambda},\frac{t}{\lambda},\eta\right),
$$
we have, for every multi-index $\gamma\neq 0$,
$$
\partial_\eta^\gamma q_\lambda(x,t,\eta)
=
\lambda
\left(\partial_\eta^\gamma
\operatorname{Im}\phi^\mu\right)
\left(\frac{x}{\lambda},\frac{t}{\lambda},\eta\right).
$$ Since the phase function $\phi^\mu$ is homogeneous of order 1 at $\eta\neq 0,$  and compactly supported in a ball of small radius, we have that 
$$
\left|\partial_\eta^\gamma\phi_\lambda^\mu\right|
\lesssim
\lambda\langle\eta\rangle^{1-|\gamma|}\lesssim \lambda.
$$
By repeated application of the chain rule and the Fa\`a di Bruno formula,
for every multi-index $\alpha$,
$$
\partial_\eta^\alpha
e^{-(1+i\mu)q_\lambda}
=
e^{-(1+i\mu)q_\lambda}
\sum_{\substack{1\leq k\leq |\alpha|\\
\gamma_1+\cdots+\gamma_k=\alpha}}
C_{\alpha,\gamma_1,\ldots,\gamma_k}
\prod_{j=1}^{k}
\partial_\eta^{\gamma_j}q_\lambda.
$$
Since
$$
\left|
e^{-(1+i\mu)q_\lambda}
\right|
=
e^{-q_\lambda},
$$
and each factor
$\partial_\eta^{\gamma_j}q_\lambda$ is bounded by $C\lambda$, we obtain
$$
\left|
\partial_\eta^\alpha
e^{-(1+i\mu)q_\lambda}
\right|
\leq
C_\alpha
\lambda^{|\alpha|}
e^{-q_\lambda}.
\label{1}
$$
On the other hand, differentiation of the rescaled amplitude gives
$$
\partial_x^{\beta_1}\partial_t^{s_1}
a_\theta^\lambda(x,t,\eta)
=
\lambda^{-|\beta_1|-s_1}
\left(
\partial_x^{\beta_1}\partial_t^{s_1}a_\theta
\right)
\left(\frac{x}{\lambda},\frac{t}{\lambda},\eta\right).
$$
Therefore, all derivatives of $a_\theta^\lambda$ are uniformly bounded
for $\lambda\geq 1$. By applying the Leibniz rule to
$ 
a_\theta^\lambda
e^{-(1+i\mu)q_\lambda},
$
and using \eqref{1}, we conclude that
$$
\begin{aligned}
&\left|
\partial_\eta^\alpha
\partial_x^\beta
\partial_t^s
\left[
a_\theta^\lambda
e^{-(1+i\mu)q_\lambda}
\right]
\right|
\\
&\qquad\leq
C_{\alpha,\beta,s}
\lambda^{|\alpha|}
e^{-q_\lambda}.
\end{aligned}
$$
Since $q_\lambda=\operatorname{Im}\phi_\lambda^\mu$, the desired estimate
follows.
\end{proof}
We can consider the following reductions via Littlewood-Paley decomposition, where below the number of derivatives are taken with $L$ large enough.
\begin{itemize}
    \item (i). The support of the symbol $(x,t,\eta)-\textnormal{supp}(a),$ is contained in the open set
    $$B_{\varepsilon_0}(0,0)\times B_{\varepsilon_0}(e_{2}),\,(x,t)\in B_{\varepsilon_0}(0,0),\,\eta\in B_{\varepsilon_0}(e_{2});\,e_2:=(1,0). $$
    \item The associated Melin-Sj\"ostrand phase satisfies the uniform type estimates
    $$|\partial^{\alpha}_\eta\partial_{x,t}^{\beta}\phi_\mu(x,t,\eta)|\lesssim 1,\, (x,t,\eta)\in B_{\varepsilon_0}(0,0)\times B_{\varepsilon_0}(e_{2}),$$
    for all $|\alpha|,|\beta|\leq L.$

    The non-vanishing eigenvalues of 
    $$\partial_{\eta\eta}^2\langle \partial_z\phi_\mu(z,t),G(z,\eta_0)\rangle|_{\eta=\eta_0},$$
    fall into $[1/2,2],$ for all $(z,\eta_0)\in (x,t,\eta)-\textnormal{supp}(a).$
    \item For the amplitude we assume that 
    $$|\partial^{\alpha}_\eta\partial_{x}^{\beta}\partial_t^s (a^\lambda_\theta(x,t,\eta)e^{-(1+i\mu)\textnormal{Im}(\phi^{\mu}_\lambda(x,t,\eta))}))|\lesssim 1,\, (x,t,\eta)\in B_{\varepsilon_0}(0,0)\times B_{\varepsilon_0}(e_{2}),$$
    for all $|\alpha|,|\beta|\leq L.$
\end{itemize}
Indeed, note that the assumption of the estimate follows from Lemma \ref{lemma:phase}. Indeed, we have that 
\begin{align*}
&\left|
\partial_\eta^\alpha
\partial_x^\beta
\partial_t^s
\left[
a_\theta^\lambda(x,t,\eta)
e^{-(1+i\mu)
\operatorname{Im}\phi_\lambda^\mu(x,t,\eta)}
\right]
\right|
\\
&\qquad\leq
C_{\alpha,\beta,s}\,
\lambda^{|\alpha|}
e^{-\operatorname{Im}\phi_\lambda^\mu(x,t,\eta)},
\end{align*} and, considering that, $1-\varepsilon_0<|\eta|,$
\begin{align*}
   \lambda^{|\alpha|}
e^{-\operatorname{Im}\phi_\lambda^\mu(x,t,\eta)} &\leq \sup_{\eta\in \overline{B_{\varepsilon_0}(e_2)};\,(u,s)\in \textnormal{supp}(a)} \lambda^{|\alpha|}
e^{-\operatorname{Im}\lambda\phi^\mu(u,s,\eta)}\\
&=\sup_{\eta\in \overline{B_{\varepsilon_0}(e_2)};\omega\in \mathbb{S}^{1},\,\,(u,s)\in \textnormal{supp}(a)} \lambda^{|\alpha|}
e^{- \lambda|\eta|\operatorname{Im}(\phi^\mu(u,s,\omega))}\\
&\leq \sup_{\eta\in \overline{B_{\varepsilon_0}(e_2)};\omega\in \mathbb{S}^{1},\,\,(u,s)\in \textnormal{supp}(a)} \lambda^{|\alpha|}
e^{- \lambda(1-\varepsilon_0)\operatorname{Im}(\phi^\mu(u,s,\omega))}\lesssim 1,
\end{align*} one gets the desired result.

Since, we have deduced that the {scaled} symbol and the {\it scaled} phase of the Lagrangian distribution \eqref{Kernel:scaled} satisfy the qualitative conditions in Subsection 2.2 of Gao, Liu, Miao, and Xi \cite{GaoLiuMiaoXi2023},    we haven been able to reduce the proof of Theorem \ref{Cordoba:Square:Estimate} to the analysis of Gao, Liu, Miao, and Xi \cite{GaoLiuMiaoXi2023}, which implies that Proposition \ref{Proposition:Kakeya:type} below is valid.  

Then, a chain of consequences follow:  Theorem \ref{Th:estimate:S:1} below implies Theorem \ref{First:Reduction}, and finally,  Theorem \ref{First:Reduction}   implies Theorem \ref{Cordoba:Square:Estimate}. As,  Theorem \ref{First:Reduction} and  Theorem \ref{Th:estimate:S:1} have been already proved in Gao, Liu, Miao, and Xi \cite{GaoLiuMiaoXi2023} the proof of Theorem \ref{Cordoba:Square:Estimate} is complete. 

In the next subsection, we explain for the benefit of the reader, the notation used to state the mapping properties in Theorem \ref{First:Reduction} and in  Theorem \ref{Th:estimate:S:1}. In consequence:
\begin{itemize}
    \item we have proved  Theorem \ref{Th:complex:phases} for symbols of compact support. The extension to general symbols will continue in Subsection \ref{Subsection:Local:global:proof}.
\end{itemize}

\subsection{Local-to-global Extension Method}\label{ltg}

We discuss when the local boundedness of an integral operator
induces the global one. The idea dates back to the work of Ruzhansky and Sugimoto \cite{Ruz2019} who have developed a method to extend the local boundedness of FIOs to a global boundedness property under certain hypotheses, namely, without assumptions of compactness of the support of the symbol and of the phase. The main challenge in making the extension of this method, is that the reference \cite{Ruz2019} has considered the extension method for $H^1$-$L^1$-boundedness, with $H^1$-being the Hardy space. However, we need to make the extension of this approach for the general $L^p$-$L^p$-boundedness of integral operators with kernel, and all $1<p<\infty.$ Another thing that we do not have available is the atomic decomposition of $H^1.$ Usually, Lebesgue spaces have atomic decompositions but the coefficients are $\ell^p$-summable, instead of $\ell^1$-summable, and some properties of $H^1$-atoms are missed. These facts make the extension of the method  in \cite{Ruz2019} not straightforward. We dedicate the next subsection to it.  
\subsubsection{The Ruzhansky-Sugimoto extension method for $L^p$-spaces}
Let $\mathcal K$ be an integral operator of the form
\begin{equation}\label{kernelrep}
\mathcal{K} u(x)=
\smallint_{\R^n}  K(x,y,x-y)u(y)
\, dy\quad (x\in\R^n)
\end{equation}
with a measurable function $K(x,y,z)$ on $\R^n_x\times\R^n_y\times\R^n_z$.
The formal adjoint $\mathcal K^*$ of $\mathcal K$ is given by
\begin{equation}\label{kernelrep_*}
\mathcal{K}^* u(x)=
\smallint_{\R^n}  K^*(x,y,x-y)u(y)\, dy,\quad  K^*(x,y,z)=\overline{K(y,x,-z)}.
\end{equation}
Let $Q_j=j+[0,1)^n, j\in\mathbb Z^n.$ 
Every $f\in L^p(\mathbb R^n)$ has the exact decomposition
\[
 f=\sum_{j\in\mathbb Z^n}\lambda_j a_j,\qquad
 \lambda_j=\|f\|_{L^p(Q_j)},\qquad
 a_j=\lambda_j^{-1}f\,\mathbf 1_{Q_j}\quad(\lambda_j\ne0),
\]
where $\supp a_j\subset Q_j$, $\|a_j\|_{L^p}=1$, and
\[
 \sum_j|\lambda_j|^p=\|f\|_{L^p}^p.
\]
The series converges in $L^p$ because its terms have disjoint supports.
\begin{thm}[$L^p$-local-to-global criterion]\label{Th:Lp-block}
Fix $1<p<\infty$, and let $\mathcal K$ be an integral operator with kernel
as in \eqref{kernelrep}, initially defined on $C^\infty_0(\mathbb R^n)$.
Suppose:
\begin{itemize}
\item[(i)] for every compact ball $B\subset\mathbb R^n$,
$\mathcal K$ is uniformly locally $L^p$ bounded, in the sense that
\[
 \sup_{h\in\mathbb R^n}
 \|\chi_{B+h}\mathcal K\chi_{B+h}\|_{L^p\to L^p}<\infty;
\]
here $\chi_{B+h}$ is a fixed smooth cutoff equal to $1$ on $B+h$;
\item[(ii)] there are $s>n$, $R>0$, and $C_s>0$ such that
\[
 |K(x,y,x-y)|\le C_s(1+|x-y|)^{-s}
 \quad\text{if }|x-y|\ge R.
\]
\end{itemize}
Then $\mathcal K$ extends to a bounded operator on $L^p(\mathbb R^n)$.
\end{thm}

\begin{proof}
Write $k(x,y)=K(x,y,x-y)$.  The local operators in (i) have unique
bounded extensions to $L^p$.  Their restrictions to an input cube $Q_j$
and an output cube $Q_i$ are compatible: if two cutoffs equal $1$ on both
cubes, the corresponding restricted maps agree on
$C^\infty_0(Q_j)$, hence on $L^p(Q_j)$ by density.  If $i,j$ are far
enough apart, the block is instead given by the absolutely convergent
off-diagonal kernel integral.

Choose $M>R+2\sqrt n$, and let
\[
 c_i=i+(1/2,\ldots,1/2),\qquad B_0=B(0,M+\sqrt n).
\]
For $|i-j|\le M$, every point of $Q_i\cup Q_j$ lies in $B_0+c_i$.
Define the near block using the $L^p$ extension of the localized operator:
\[
\mathcal K_{ij}
=\mathbf 1_{Q_i}\big(\chi_{B_0+c_i}\mathcal K\chi_{B_0+c_i}\big)
 \mathbf 1_{Q_j},\qquad |i-j|\le M.
\]
Since $\chi_{B_0+c_i}=1$ on both cubes, this is the restriction of the
original operator to the pair $(Q_i,Q_j)$.  Multiplication by an indicator
has $L^p$ operator norm at most $1$, so (i) gives
\[
 \|\mathcal K_{ij}\|_{L^p(Q_j)\to L^p(Q_i)}\le C_{\rm loc},
 \qquad |i-j|\le M,
\]
where
$C_{\rm loc}=\sup_h\|\chi_{B_0+h}\mathcal K\chi_{B_0+h}\|_{L^p\to L^p}$
is finite and independent of $i,j$.

Now suppose $|i-j|>M$.  Write $x=i+u$, $y=j+v$ with
$u,v\in[0,1)^n$, and put $d=|i-j|$.  Then
\[
 |x-y|\ge d-|u-v|\ge d-\sqrt n
 >R+\sqrt n\ge R.
\]
Also $d>2\sqrt n\ge2$, so
$|x-y|\ge d-\sqrt n>d/2\ge(1+d)/3$.  Thus (ii) implies
\[
 |k(x,y)|\le C_s\,3^s(1+d)^{-s},\qquad x\in Q_i,\ y\in Q_j.
\]
For $g\in L^p(Q_j)$, 
H\"older's inequality, with $p'=p/(p-1)$, yields
\[
\begin{aligned}
 \|\mathcal K_{ij}g\|_{L^p(Q_i)}
 &\le C_s3^s(1+d)^{-s}|Q_i|^{1/p}|Q_j|^{1/p'}
       \|g\|_{L^p(Q_j)}\\
 &= C_s3^s(1+d)^{-s}\|g\|_{L^p(Q_j)},
\end{aligned}
\]
because both cubes have measure $1$. Define a nonnegative sequence on $\mathbb Z^n$ by
\[
A(m)=
\begin{cases}
C_{\rm loc},&|m|\le M,\\
C_s3^s(1+|m|)^{-s},&|m|>M.
\end{cases}
\]
There are finitely many lattice points with $|m|\le M$, and
$\sum_{m\in\mathbb Z^n}(1+|m|)^{-s}<\infty$ because $s>n$
(for instance, summing over shells of radius $r$ gives a series bounded
by a constant times $\sum_{r\ge1}r^{n-1-s}$).  Hence
$A\in\ell^1(\mathbb Z^n)$, and both block estimates give
\[
\|\mathcal K_{ij}g\|_{L^p(Q_i)}
\le A(i-j)\|g\|_{L^p(Q_j)}
\quad\text{for every }i,j\in\mathbb Z^n.
\]
It remains to sum the blocks.  First take $f\in C^\infty_0(\mathbb R^n)$
and set $f_j=\mathbf 1_{Q_j}f$.  Only finitely many $f_j$ are nonzero.
For each fixed $i$, choose a compact ball containing $Q_i$ and
$\supp f$, and a cutoff equal to $1$ on that ball.  The corresponding
localized extension is linear and agrees with $\mathcal K$ on the test
function $f$.  Decomposing $f=\sum_j f_j$ in $L^p$ and using the block
compatibility above (and the off-diagonal kernel formula for separated
cubes) gives, on each output cube,
\[
 \mathbf 1_{Q_i}\mathcal K f
 =\sum_{j\in\mathbb Z^n}\mathcal K_{ij}f_j.
\]
Set
\[
 F_j=\|f_j\|_{L^p(Q_j)},\qquad
 G_i=\|\mathbf 1_{Q_i}\mathcal Kf\|_{L^p(Q_i)}.
\]
The triangle inequality and the block estimate imply
\[
\begin{aligned}
 G_i
 &\le \sum_j\|\mathcal K_{ij}f_j\|_{L^p(Q_i)}\\
 &\le \sum_j A(i-j)F_j
 =(A*F)_i.
\end{aligned}
\]
Each $G_i$ is finite by the local bound applied to a ball containing
$Q_i$ and $\supp f$.
The cubes partition $\mathbb R^n$ up to null boundaries, so
$\|F\|_{\ell^p}=\|f\|_{L^p}$.  Since $A\in\ell^1$, discrete Young's
inequality gives
\[
\begin{aligned}
 \|\mathcal Kf\|_{L^p}
 &=\|G\|_{\ell^p}
 \le\|A*F\|_{\ell^p}\\
 &\le\|A\|_{\ell^1}\|F\|_{\ell^p}
 =\|A\|_{\ell^1}\|f\|_{L^p}.
\end{aligned}
\]
In particular, the block norms show that $\mathcal Kf\in L^p$; the norm
identity above follows from the same cube partition.  Finally,
$C^\infty_0(\mathbb R^n)$ is dense in $L^p(\mathbb R^n)$, so the estimate
extends $\mathcal K$ uniquely to a bounded operator on $L^p$.
\end{proof}
We require the following definition:
\begin{definition}\label{RS} The operator $\mathcal{K}$ in \eqref{kernelrep} satisfies the Ruzhansky-Sugimoto type conditions conditions $(A1),$  $(A2)$ or $(A3),$ respectively, if there exits a measurable function $H(x,y,z)$ which satisfies the
following conditions  $(A1),$  $(A2)$ or $(A3),$ below:
\begin{itemize}
\item[(A1)]
There exist constants $d>0$ and $k>n$ such that
\[
\sup_{H(x,y,z)\geq d}
|{H(x,y,z)^kK(x,y,z)}|<\infty.
\]
\end{itemize}
Furthermore, we set
\[
\widetilde{H}(z):=\inf_{x,y\in\R^n}H(x,y,z).
\]
and assume also the following two conditions:
\begin{itemize}
\item[(A2)]
There exist constants $A>0$ and $A_0>0$ such that
$$\text{$\widetilde H (z)\geq A_0 |z|$ whenever $|z|\geq A$.}$$
\item[(A3)]
There exist constants $b>0$ and $b_0>0$ such that
$$\text{$\widetilde H (z)\leq b_0\widetilde H(z-z')$
whenever $\widetilde H(z)\geq b|z'|$.}$$
\end{itemize}
\end{definition}
\begin{lem}\label{Lem:outside}
Let $r\geq1$.
Then there exists a constant $c>0$ independent of $r$ such that
$\R^n\setminus\widetilde\Delta_{br}\subset\{z:|z|< c\,r\}$.
\end{lem}
\begin{proof}
Let $z\in\R^n\setminus\widetilde\Delta_{br}$, that is, $\widetilde H(z)<br$.
By the definition of $\widetilde H(z)$,
there exist $x_0,y_0,\xi_0\in\R^n$ such that
$H(x_0,y_0,z)\leq 2\widetilde H(z)$, and by (A2) we have
$A_0|z|\leq H(x_0,y_0,z)$ for $|z|\geq A$.
Hence we have $|z|\leq (2b/A_0)\,r$ for $|z|\geq A$.
On the other hand, we always have $|z|\leq Ar$ for $|z|\leq A$
since $r\geq1$,
and we have the conclusion.
\end{proof}

\begin{cor} Let us assume that the integral operator $\mathcal{K}$ in \eqref{kernelrep} satisfies the Ruzhansky-Sugimoto type conditions conditions $(A1),$ and $(A2)$
in Definition \ref{RS} with exponent $s>n$ in
(A1), and assume the uniform local $L^p$ boundedness of $\mathscr{K}$ in Theorem \ref{Th:Lp-block}.
Then $\mathcal K$ is bounded on $L^p(\mathbb R^n)$. 
\end{cor}
\begin{proof}
For $|z|$ sufficiently large, (A2) gives
$H(x,y,z)\ge\widetilde H(z)\ge A_0|z|\ge d$.  Condition (A1) then implies
$|K(x,y,z)|\le C|z|^{-s}$.  Thus hypothesis (ii) of Theorem
\ref{Th:Lp-block} holds, and the conclusion follows.
\end{proof}
Now, we extend the previous analysis, from time-dependent $L^p$-boundedness theorems to global smoothing estimates.

\subsubsection{A local-to-global principle for local smoothing}\label{S4}

Let $\mathcal I\subset\mathbb R$ be a bounded interval and fix a finite
exponent $1<p<\infty$.  The estimate
\[
 \|T_a^\phi f\|_{L^p(\mathbb R^d\times\mathcal I)}
 \lesssim \|f\|_{L_s^p(\mathbb R^d)}
\]
is already global in the spatial variable.  A local-to-global question
instead starts from estimates whose output is restricted to translated
spatial balls.

Let us record the notation for Sobolev spaces $X=L_s^p(\mathbb R^d)=H^{s,p}(\mathbb R^d)$, with
\[
 \|f\|_X:=\|J^sf\|_{L^p},\qquad J=(1-\Delta)^{1/2},\qquad s\geq0,
\] defined in terms of the Bessel potentials. 
Fix a smooth partition of unity
$(\psi_j)_{j\in\mathbb Z^d}$ satisfying
\[
 \sum_j\psi_j=1,\qquad \supp\psi_j\subset B(j,r_0),
\]
where $r_0$ and all derivative bounds are uniform in $j$, and the supports
have finite overlapping.  Then the localization properties needed below hold:
\begin{lem}[Sobolev localization]\label{Lem:LS-localization}
\begin{equation}\label{EQ:LS-localization}
 \left(\sum_j\|\psi_j f\|_X^p\right)^{1/p}
 \leq C_X\|f\|_X,\qquad \|g\|_{L^p}\leq C_X\|g\|_X.
\end{equation}
\begin{proof}
We first prove the first inequality for nonnegative integer orders $k$.
For $1<p<\infty$, the Bessel-potential norm $H^{k,p}$ is equivalent to
the Sobolev norm
\[
 \|u\|_{W^{k,p}}
 :=\left(\sum_{|\alpha|\leq k}\|\partial^\alpha u\|_{L^p}^p\right)^{1/p}.
\]
By Leibniz's rule,
\[
 \partial^\alpha(\psi_j f)
 =\sum_{\beta\leq\alpha}{\alpha\choose\beta}
   (\partial^\beta\psi_j)(\partial^{\alpha-\beta}f).
\]
For every multi-index $\beta$ and every $v\in L^p$, finite overlap and
the uniform derivative bounds imply
\[
\begin{aligned}
 \sum_j\|(\partial^\beta\psi_j)v\|_{L^p}^p
 &=\smallint_{\mathbb R^d}\sum_j|\partial^\beta\psi_j(x)|^p|v(x)|^p\,dx\\
 &\leq C_\beta\|v\|_{L^p}^p.
\end{aligned}
\]
Applying this estimate to each term in the Leibniz expansion, and using
the triangle inequality in $\ell^p(L^p)$, gives
\[
 \left(\sum_j\|\psi_j f\|_{W^{k,p}}^p\right)^{1/p}
 \leq C_k\|f\|_{W^{k,p}}.
\]
Norm equivalence proves the claimed localization estimate at each
integer order. Now let $s\geq0$ be arbitrary, write $s=k+\theta$ with
$k\in\mathbb Z_{\geq0}$ and $0\leq\theta<1$.  The Bessel-potential scale
is an exact complex interpolation scale:
\[
 [H^{k,p},H^{k+1,p}]_\theta=H^{s,p}.
\]
The same interpolation identity holds for the $\ell^p$-valued spaces in the sense of Bochner:
\[
 [\ell^p(H^{k,p}),\ell^p(H^{k+1,p})]_\theta
 =\ell^p(H^{s,p}).
\]
The linear map $f\mapsto(\psi_j f)_j$ is bounded at both integer
endpoints by the estimate just proved.  Interpolation therefore gives
\[
 \left(\sum_j\|\psi_j f\|_{H^{s,p}}^p\right)^{1/p}
 \leq C_{s,p}\|f\|_{H^{s,p}}.
\]
The result extends from smooth functions by density. For the second inequality, the case $s=0$ is immediate.  If $s>0$,
write $f=J^{-s}(J^sf)$.  The multiplier $J^{-s}$ is convolution with
the Bessel kernel
\[
 G_s=\frac{1}{\Gamma(s/2)}
 \smallint_0^\infty e^{-t}t^{s/2-1}h_t\,dt,
\]
where $h_t$ is the heat kernel for $e^{t\Delta}$ and
$\|h_t\|_{L^1}=1$.  Thus $\|G_s\|_{L^1}=1$, and Young's inequality yields
\[
 \|f\|_{L^p}
 =\|G_s*J^sf\|_{L^p}
 \leq\|J^sf\|_{L^p}
 =\|f\|_{H^{s,p}}.
\]
This proves both inequalities in \eqref{EQ:LS-localization}.
\end{proof}
\end{lem}

\begin{thm}[Local-to-global local smoothing]\label{Th:LS-local-global}
Fix finite $p\geq p^\star>1.$ and $s\geq0$.  Let
$T:C^\infty_0(\mathbb R^d)\to\mathcal D'(\mathbb R^d\times\mathcal I)$
have an ordinary kernel $K_T(x,t,y)$ whenever $|x-y|\geq R$.
Suppose:
\begin{itemize}
\item[(LS1)] For every compact ball $B\subset\mathbb R^d$, there exists
$C_B$ such that, uniformly for $h\in\mathbb R^d$,
\[
 \|Tg\|_{L^p((B+h)\times\mathcal I)}
 \leq C_B\|g\|_X
 \quad\text{for all }g\in C^\infty_0(\mathbb R^d)
 \text{ with }\supp g\subset B+h.
\]
\item[(LS2)] For some $N>d$, $R>0$, and $C_N>0$,
\[
 |K_T(x,t,y)|\leq C_N(1+|x-y|)^{-N},
 \qquad t\in\mathcal I,\quad |x-y|\geq R.
\]
\item[(LS3)] The localization inequalities \eqref{EQ:LS-localization}
hold.
\end{itemize}
Then $T$ extends uniquely to a bounded operator
$X\to L^p(\mathbb R^d\times\mathcal I)$, and
\[
 \|Tf\|_{L^p(\mathbb R^d\times\mathcal I)}
 \leq C\|f\|_X.
\]
\end{thm}

\begin{proof}
Take first $f\in C^\infty_0(\mathbb R^d)$ and decompose
\[
 f=\sum_j f_j,\qquad f_j:=\psi_j f,\qquad F_j:=\|f_j\|_X.
\]
Only finitely many $f_j$ are nonzero, and (LS3) gives
\begin{equation}\label{EQ:LS-F}
 \|F\|_{\ell^p(\mathbb Z^d)}\leq C_X\|f\|_X.
\end{equation}
Let $Q_i=i+[0,1)^d$ and
$G_i:=\|\mathbf1_{Q_i\times\mathcal I}Tf\|_{L^p}$.

Choose $M$ sufficiently large, to be fixed also for the far-field
estimate below.  If $|i-j|\leq M$, then $\supp f_j\subset B(j,r_0)$ and
$Q_i$ are both contained in a translate $B_0+j$ of one fixed ball
$B_0$.  Applying (LS1) with $B=B_0$ and $h=j$ yields
\[
 \|\mathbf1_{Q_i\times\mathcal I}Tf_j\|_{L^p}
 \leq C_{\rm loc}F_j,\qquad |i-j|\leq M,
\]
where $C_{\rm loc}=C_{B_0}$ is independent of $i,j$.

For the far-field estimate, write $x=i+u$ with $u\in[0,1)^d$ and
$y\in\operatorname{supp}f_j\subset B(j,r_0)$.  With
$d_{ij}=|i-j|$ and $C_0=r_0+\sqrt d$, we have
\[
 |x-y|\geq d_{ij}-C_0.
\]
Choose $M>\max\{R+2C_0,2C_0,2\}$.  If $d_{ij}>M$, then
$|x-y|>R$ and
\[
 |x-y|>d_{ij}/2\geq(1+d_{ij})/3.
\]
It follows from (LS2) that
\[
 |K_T(x,t,y)|\leq C_N3^N(1+d_{ij})^{-N},
 \qquad x\in Q_i,\quad t\in\mathcal I,\quad y\in\supp f_j.
\]
The measures of the supports of the $f_j$ are uniformly bounded.  Thus,
by Hölder's inequality and \eqref{EQ:LS-localization},
\[
 \|f_j\|_{L^1}
 \leq |\supp f_j|^{1/p'}\|f_j\|_{L^p}
 \leq C F_j,\qquad p'=\frac{p}{p-1}.
\]
The kernel formula on these separated supports consequently gives
\[
 |Tf_j(x,t)|\leq C(1+d_{ij})^{-N}F_j.
\]
Integrating over $Q_i\times\mathcal I$ gives
\[
 \|\mathbf1_{Q_i\times\mathcal I}Tf_j\|_{L^p}
 \leq C_{\rm off}(1+d_{ij})^{-N}F_j,\qquad d_{ij}>M,
\]
where the finite length of $\mathcal I$ is absorbed in $C_{\rm off}$.

Define
\[
 A(k)=
 \begin{cases}
 C_{\rm loc},&|k|\leq M,\\
 C_{\rm off}(1+|k|)^{-N},&|k|>M.
 \end{cases}
\]
The near part has finitely many lattice points, and the far part is
summable because $N>d$.  Hence $A\in\ell^1(\mathbb Z^d)$ and
\[
 \|\mathbf1_{Q_i\times\mathcal I}Tf_j\|_{L^p}
 \leq A(i-j)F_j.
\]
Since $f=\sum_j f_j$ is a finite sum,
\[
 G_i
 \leq \sum_j\|\mathbf1_{Q_i\times\mathcal I}Tf_j\|_{L^p}
 \leq (A*F)_i.
\]
The sets $Q_i\times\mathcal I$ partition
$\mathbb R^d\times\mathcal I$ up to null boundaries.  Discrete Young's
inequality and \eqref{EQ:LS-F} therefore imply
\[
\begin{aligned}
 \|Tf\|_{L^p(\mathbb R^d\times\mathcal I)}
 &=\|G\|_{\ell^p}
 \leq\|A*F\|_{\ell^p}\\
 &\leq\|A\|_{\ell^1}\|F\|_{\ell^p}
 \leq C\|f\|_X.
\end{aligned}
\]
Since $C^\infty_0(\mathbb R^d)$ is dense in $L_s^p(\mathbb R^d)$ for
finite $p$, this estimate gives the unique bounded extension.
\end{proof}

\begin{rem}\label{Rem:LS-global-vs-local}
The cinematic curvature condition is relevant to proving the local
estimate (LS1); it does not by itself imply translation-uniform constants
or the kernel decay (LS2). Consider the kernel
\[
K_T(x,t,y)
 =\!\smallint_{\mathbb R^d}
 e^{i(\phi(x,t,\xi)-y\cdot\xi)}a(x,t,\xi)\,d\xi.
\]
A sufficient condition for (LS2) is uniform
nonstationarity of
\[
 \Psi(x,t,y,\xi)=\phi(x,t,\xi)-y\cdot\xi,\qquad
 |\nabla_\xi\Psi(x,t,y,\xi)|\geq c|x-y|
\]
for $|x-y|\geq R$, together with the usual uniform symbol bounds on the
phase and amplitude.  Indeed, the operator
\[
 L=\frac{\nabla_\xi\Psi\cdot\nabla_\xi}
 {i|\nabla_\xi\Psi|^2}
\]
satisfies $Le^{i\Psi}=e^{i\Psi}$.  More precisely, suppose
$\phi(x,t,\xi)=x\cdot\xi+\Phi(x,t,\xi)$, $\nabla_\xi\Phi$ is uniformly
bounded, and its $\xi$-derivatives satisfy uniform symbol estimates of
orders $-|\alpha|$.  Suppose also that $a$ is a symbol of order $m$ with
uniform seminorms.  On $|x-y|\geq R$ for sufficiently large $R$,
$|\nabla_\xi\Psi|\geq |x-y|/2$.  After $q$ integrations by parts, the
symbol estimates give
\[
 |(L^*)^q a(x,t,\xi)|
 \leq C_q |x-y|^{-q}\langle\xi\rangle^{m-q}.
\]
Choose an integer $q>\max\{d,d+m\}$.  The right side is integrable in
$\xi$, and hence
\[
 |K_T(x,t,y)|\leq C_q|x-y|^{-q},\,\,|x-y|\geq R,
\]
which implies (LS2) with $N=q$.  This argument applies to the
high-frequency oscillatory part; any low-frequency or smoothing remainder
must satisfy the required uniform tail bound as well.  If the estimate in
the definition is intended over the full output
$\mathbb R^d\times\mathcal I$, it is already a global estimate; (LS1) is
the localized version used here.

We summarise this discussion in the following lemma.
\end{rem}

\begin{lem}[Off-diagonal kernel decay]
\label{Lem:LS-kernel-decay}
Let $\mathcal I\subset\mathbb R$ be bounded, and consider
\[
T_a^\phi f(x,t)
 =\smallint_{\mathbb R^d}e^{i\phi(x,t,\xi)}
       a(x,t,\xi)\widehat f(\xi)\,d\xi,
\qquad
\phi(x,t,\xi)=x\cdot\xi+\Phi(x,t,\xi).
\]
Assume that $\Phi$ is real-valued (or complex-valued of positive type) and, for every multi-index $\alpha$,
\[
|\partial_\xi^\alpha\nabla_\xi\Phi(x,t,\xi)|
 \leq C_\alpha\langle\xi\rangle^{-|\alpha|},\,|\xi|\neq 0.
\]
uniformly in $(x,t,\xi)\in\mathbb R^d\times\mathcal I\times(\mathbb R^d\setminus \{0\})$.
Assume also that $a$ is a symbol of order $m$, uniformly in $(x,t)$:
\[
|\partial_\xi^\gamma a(x,t,\xi)|
 \leq A_\gamma\langle\xi\rangle^{m-|\gamma|}
\]
for every multi-index $\gamma$.

Define the distribution kernel by the oscillatory integral
\[
K_T(x,t,y)
 =\smallint_{\mathbb R^d}
 e^{i(\phi(x,t,\xi)-y\cdot\xi)}a(x,t,\xi)\,d\xi.
\]
For any integer $q>\max\{d,d+m\}$, there are constants $R_0,C_q>0$
such that $K_T$ is represented by an ordinary function when
$|x-y|\geq R_0$, and
\[
|K_T(x,t,y)|
 \leq C_q(1+|x-y|)^{-q},
\qquad t\in\mathcal I,\quad |x-y|\geq R_0.
\]
In particular, the kernel satisfies (LS2) with $N=q>d$.
\end{lem}

\begin{proof}
Put
\[
z=x-y,\qquad
\Psi(x,t,y,\xi)=z\cdot\xi+\Phi(x,t,\xi),\qquad
w(x,t,y,\xi)=\nabla_\xi\Psi=z+\nabla_\xi\Phi.
\]
The assumption with $\alpha=0$ gives a uniform constant
\[
C_0:=\sup_{x,t,\xi}|\nabla_\xi\Phi(x,t,\xi)|<\infty.
\]
Set $R_0=2C_0+1$. If $|z|\geq R_0$, then
\[
\frac12|z|\leq |w(x,t,y,\xi)|\leq\frac32|z|.
\]
In particular, $\Psi$ has no stationary point in $\xi$ on this region.

Define the differential operator
\[
L=\frac{w\cdot\nabla_\xi}{i|w|^2}
  =\sum_{\ell=1}^d b_\ell\partial_{\xi_\ell},
\qquad
b_\ell=\frac{w_\ell}{i|w|^2}.
\]
Since $Le^{i\Psi}=e^{i\Psi}$, integration by parts with $L$ is
available. The symbol bounds on $\nabla_\xi\Phi$, the comparison
$|w|\asymp |z|$, and the quotient rule give
\[
|\partial_\xi^\alpha b_\ell|
 \leq C_\alpha |z|^{-1}\langle\xi\rangle^{-|\alpha|}
\]
for every multi-index $\alpha$. Indeed, each $\xi$ derivative of $w$
has the corresponding symbol decay, while every denominator is bounded
below using $|w|\geq |z|/2$.

The transpose used for integration by parts is
\[
L^{\mathrm t}v
 =-\sum_{\ell=1}^d\partial_{\xi_\ell}(b_\ell v).
\]
We claim, by induction on the integer $r\geq0$, that
\[
|\partial_\xi^\alpha (L^{\mathrm t})^r a(x,t,\xi)|
 \leq C_{\alpha,r}|z|^{-r}
       \langle\xi\rangle^{m-r-|\alpha|}.
\]
For $r=0$ this is the symbol estimate for $a$. For the induction step,
each term in $L^{\mathrm t}v$ is either $b_\ell\partial_{\xi_\ell}v$
or $(\partial_{\xi_\ell}b_\ell)v$. In both cases the coefficient
contributes a factor $|z|^{-1}$ and the $\xi$ derivative lowers the
symbol order by one. The same reasoning after applying
$\partial_\xi^\alpha$ proves the estimate for every $\alpha$.

Apply this estimate with $r=q$. To justify integration by parts in the
oscillatory integral, first insert a smooth cutoff
$\rho(\varepsilon\xi)$, where $\rho$ is compactly supported and equals
$1$ near the origin. After $q$ integrations by parts, the term in which
no derivative falls on the cutoff converges, as $\varepsilon\to0$, to
\[
\smallint_{\mathbb R^d}e^{i\Psi(x,t,y,\xi)}
          (L^{\mathrm t})^q a(x,t,\xi)\,d\xi.
\]
This integral is absolutely convergent because $q>d+m$. The remaining
terms contain derivatives of $\rho(\varepsilon\xi)$ and are supported
where $|\xi|\asymp\varepsilon^{-1}$. The symbol estimates bound their
integrals by
\[
C|z|^{-q}\varepsilon^{q-d-m},
\]
which tends to zero since $q>d+m$. Thus the regularized oscillatory
integral equals the absolutely convergent integral above.

It follows that, uniformly in $t$,
\[
\begin{aligned}
|K_T(x,t,y)|
&\leq C_q|z|^{-q}
       \smallint_{\mathbb R^d}\langle\xi\rangle^{m-q}\,d\xi\\
&\leq C'_q|z|^{-q}.
\end{aligned}
\]
The integral is finite because $q>d+m$. Since $|z|\geq R_0\geq1$,
this implies
\[
|K_T(x,t,y)|\leq C''_q(1+|x-y|)^{-q}.
\]
All constants are uniform in $t\in\mathcal I$, which proves the lemma.
\end{proof}

\begin{cor}[Global local smoothing]
\label{Cor:LS-global} 
Let $\mathcal I\subset\mathbb R$ be bounded, $1< p<\infty$, and let $s\geq0$.
Let $T_a^\phi$ satisfy the hypotheses of Lemma
\ref{Lem:LS-kernel-decay}, and suppose the translated local estimate
\[
\|T_a^\phi g\|_{L^p((B+h)\times\mathcal I)}
 \leq C_B\|g\|_{H^{s,p}(\mathbb R^d)}
\]
holds for every compact ball $B$, uniformly in $h\in\mathbb R^d$,
whenever $g\in C^\infty_0(\mathbb R^d)$ and
$\operatorname{supp}g\subset B+h$.

Then
\[
\|T_a^\phi f\|_{L^p(\mathbb R^d\times\mathcal I)}
 \leq C\|f\|_{H^{s,p}(\mathbb R^d)},
\qquad f\in C^\infty_0(\mathbb R^d),
\]
and $T_a^\phi$ extends boundedly from $H^{s,p}(\mathbb R^d)$ to
$L^p(\mathbb R^d\times\mathcal I)$.
\end{cor}

\begin{proof}
Lemma \ref{Lem:LS-kernel-decay} gives the off-diagonal estimate (LS2)
with $N=q>d$. The assumed local estimate is (LS1), and the Sobolev
localization inequalities give (LS3). The local-to-global theorem
\ref{Th:LS-local-global} therefore applies and gives the conclusion.
\end{proof}

\begin{remark}\label{Rem:Invariant}
  Let $\mathcal{K}:=T_a^\phi.$  If we introduce the translation operator $\tau_h:f(x)\mapsto f(x-h)$ and
its inverse (formal adjoint) $\tau_h^*=\tau_{-h}$,
we have the equality $\chi_{B_h}=\tau_h\chi_{B}\tau_h^*,$ where $$B_h=\{x+h:x\in B\}=h+B.$$
Then, the translated local estimate
\[
\|T_a^\phi g\|_{L^p((B+h)\times\mathcal I)}
 \leq C_B\|g\|_{H^{s,p}(\mathbb R^d)}
\]
holds for every compact ball $B$, uniformly in $h\in\mathbb R^d$,
whenever $g\in C^\infty_0(\mathbb R^d)$ and
$\operatorname{supp}g\subset B+h,$
if and only if 
$$ \chi_{B}(\tau_h^* \mathcal K \tau_h)\chi_{B}: H^{s,p}\rightarrow L^p(\mathbb{R}^d\times \mathcal{I})$$ is bounded and 
$$\widetilde{C_{B}}=\sup_{h}\Vert  \chi_{B}(\tau_h^* \mathcal K \tau_h)\chi_{B}\Vert_{\mathscr{B}(H^{s,p}, L^p(\mathbb{R}^d\times \mathcal{I}))}<\infty$$
if $\mathcal{K},$ has the form
\[
\mathcal{K}f(x,t)\equiv T_a^\phi f(x,t)
 =\smallint_{\mathbb R^d}e^{i\phi(x,t,\xi)}
       a(t,\xi)\widehat f(\xi)\,d\xi,
\qquad
\phi(x,t,\xi)=x\cdot\xi+\Phi(t,\xi),
\] since in that case $\tau_h^* \mathcal K \tau_h= \mathcal K.$ So, under the hypothesis of Corollary \ref{Cor:LS-global}, $T_a^\phi$ extends boundedly from $H^{s,p}(\mathbb R^d)$ to
$L^p(\mathbb R^d\times\mathcal I)$.
\end{remark}
\begin{remark}

Let us consider a FIO of ordere zero of the form
\begin{equation}
A f(x)\equiv T_a^\phi f(x,t)
 =\smallint_{\mathbb R^d}e^{i(x\cdot\xi+\Phi(t,\xi)}
       a(t,x,\xi)\widehat f(\xi)\,d\xi,
\,\,
\phi(x,t,\xi)=x\cdot\xi+\Phi(t,\xi),
\end{equation} with a real-valued phase satisfying the cinematic curvature condition. Let $p\geq \overline{p}_d,$ and let $s=s_p-\sigma.$
    Now, for every $z\in \overline{B},$ let us define the family of invariant FIOs $\{A_z\}_{z\in \overline{B}},$ by

$$
    A_zf(x)=\smallint_{\mathbb R^d}e^{i(x\cdot\xi+\Phi(t,\xi))}
       a(t,z,\xi)\widehat f(\xi)\,d\xi,\,\,f\in C^\infty_0(B).
$$ By the identity $A_xf(x)=Af(x),$ $x\in B.$ Let $\chi_{B}^\infty$ be a compactly supported non-negative function such that $\chi_{B}^\infty=1$ on $B,$ and  $\chi_{B}^\infty=0,$ if $z\notin 2B.$ Then, using the Sobolev embedding theorem
$$W^{k,p}(B)\hookrightarrow L^{\infty}(B),\, k>\frac{d}{p},$$
one has the estimates
\begin{align*}
    &\Vert Af(x,t)\Vert_{L^p(B\times \mathcal{I})}^p
    =\smallint_{\mathcal{I}}\Vert \chi_{B}(x)  Af(x,t) \Vert_{L^p(\mathbb{R}^d_x)}^pdt\\
    & =\smallint_{\mathcal{I}}\Vert \chi_{B}(x)\chi_B^\infty(x)  Af(x,t) \Vert_{L^p(\mathbb{R}^d_x)}^pdt\\
    &\leq\smallint_{\mathcal{I}}\Vert \chi_{B}^\infty(x)  Af(x,t) \Vert_{L^p(\mathbb{R}^d_x)}^pdt=\smallint_{\mathcal{I}}\smallint_{\mathbb{R}^d_x} |\chi_{B}^\infty(x)  A_xf(x,t)|^p dx dt=\smallint_{\mathcal{I}}\smallint_{\mathbb{R}^d_x} |\chi_{B}^\infty(x)  Af(x,t)|^p dx dt\\
    &\leq \smallint_{\mathcal{I}}\smallint_{\overline{2B}} \sup_{z\in \overline{2B}}|\chi_{B}^\infty(z)  A_zf(x,t)|^p dx dt\\
    &\lesssim \sum_{|\beta|\leq [\frac{n}{p}]+1}\smallint_{\mathcal{I}}\smallint_{\overline{2B}} \Vert \partial_z^\beta (\chi_{B}^\infty(z)  A_z)f(x,t)\Vert^p_{L^p(\overline{2B}_z)} dx dt\\
    &= \sum_{|\beta|\leq [\frac{n}{p}]+1}\smallint_{\mathcal{I}}\smallint_{\overline{2B}} \smallint_{2\overline{2B}}| \partial_z^\beta (\chi_{B}^\infty(z)  A_z)f(x,t)|^p dz dx dt\\
     &= \sum_{|\beta|\leq [\frac{n}{p}]+1}\smallint_{\mathcal{I}}\smallint_{\overline{2B}} \smallint_{\overline{2B}}| \partial_z^\beta (\chi_{B}^\infty(z)  A_z)f(x,t)|^p dx dz dt\\
     &= \sum_{|\beta|\leq [\frac{n}{p}]+1}\smallint_{\overline{2B}} \smallint_{\mathcal{I}}\smallint_{\overline{2B}}| \partial_z^\beta (\chi_{B}^\infty(z)  A_z)f(x,t)|^p dx  dt dz\\
     &= \sum_{|\beta|\leq [\frac{n}{p}]+1}\smallint_{\overline{2B}}  \Vert\partial_z^\beta (\chi_{B}^\infty(z)  A_z)f(x,t)\|^p_{L^p(\overline{2B}_x\times \mathcal{I})} dz.
\end{align*} As the family of operators $\partial_z^\beta (\chi_{B}^\infty(z)  A_z)$ is given by

$$
    \partial_z^\beta (\chi_{B}^\infty(z)  A_z)f(x)=\smallint_{\mathbb R^d}e^{i(x\cdot\xi+\Phi(t,\xi))}
     \partial_z^\beta (\chi_{B}^\infty(z)a(t,z,\xi))\widehat f(\xi)\,d\xi,\,\,f\in C^\infty_0(B),
$$ have symbols of order zero, one has that 
\begin{align*}
    \smallint_{\overline{2B}}  \Vert\partial_z^\beta (\chi_{B}^\infty(z)  A_z)f(x,t)\|^p_{L^p(\overline{2B}_x\times \mathcal{I})} dz\lesssim 2|B|\sup_{z\in \overline{2B}}\Vert \partial_z^\beta (\chi_{B}^\infty(z)  A_z) \Vert^p_{\mathscr{B}(H^{s,p}, L^p(\mathbb{R}^d\times \mathcal{I}))} \Vert f\Vert_{H^{s,p}}^p.
\end{align*} We have proved that
\begin{align*}
    \Vert Af(x,t)\Vert_{L^p(B\times \mathcal{I})}^p\lesssim_{B}\sup_{z\in \overline{2B}}\Vert \partial_z^\beta (\chi_{B}^\infty(z)  A_z) \Vert^p_{\mathscr{B}(H^{s,p}, L^p(\mathbb{R}^d\times \mathcal{I}))} \Vert f\Vert_{H^{s,p}}^p.
\end{align*} Similarly, one can prove that 
\begin{align*}
     &\Vert \tau_h^*A\tau_h f(x,t)\Vert_{L^p(B\times \mathcal{I})}\lesssim_{B}\sup_{z\in \overline{2B}}\Vert \partial_z^\beta (\chi_{B}^\infty(z)  \tau_h^* A_z\tau_h) \Vert^p_{\mathscr{B}(H^{s,p}, L^p(\mathbb{R}^d\times \mathcal{I}))} \Vert f\Vert_{H^{s,p}}^p\\
     &=\sup_{z\in \overline{2B}}\Vert \partial_z^\beta (\chi_{B}^\infty(z)   A_z) \Vert^p_{\mathscr{B}(H^{s,p}, L^p(\mathbb{R}^d\times \mathcal{I}))} \Vert f\Vert_{H^{s,p}}^p,
\end{align*} since each $A_z$ commutes with the group of translations. Note that 
$$\sup_{z\in \overline{2B}}\Vert \partial_z^\beta (\chi_{B}^\infty(z)   A_z) \Vert^p_{\mathscr{B}(H^{s,p}, L^p(\mathbb{R}^d\times \mathcal{I}))},$$ is bounded as the supremum in $z$ is taken over a compact set $2\overline{B}$ and the operator norm $\Vert \partial_z^\beta (\chi_{B}^\infty(z)   A_z) \Vert^s_{\mathscr{B}(H^{s,p}, L^p(\mathbb{R}^d\times \mathcal{I}))}$ is bounded by a finite family of seminorms associated to the symbol of the operator $\partial_z^\beta (\chi_{B}^\infty(z)   A_z).$
\end{remark} We have proved an invariant version of Theorem \ref{Th:complex:phases}, namely, when the phase only depends on $(t,\xi)$ estimating the required number of spatial derivatives for the symbol. We record it in the following theorem.
\begin{theorem}\label{Finite:regularity} Let us consider the Fourier integral operator
    \begin{equation}
A f(x)\equiv T_a^\phi f(x,t)
 =\smallint_{\mathbb R^d}e^{i(x\cdot\xi+\Phi(t,\xi)}
       a(t,x,\xi)\widehat f(\xi)\,d\xi,
\,\,
\phi(x,t,\xi)=x\cdot\xi+\Phi(t,\xi),
\end{equation} with a real-valued phase $\phi$ satisfying the cinematic curvature condition. Let $p\geq \overline{p}_d,$ and let $s=s_p-\sigma.$ 

Assume that $\Phi$ is real-valued and, for every multi-index $\alpha$,
\[
|\partial_\xi^\alpha\nabla_\xi\Phi(t,\xi)|
 \leq C_\alpha\langle\xi\rangle^{-|\alpha|}.
\]
uniformly in $(x,t,\xi)\in\mathbb R^d\times\mathcal I\times(\mathbb R^d\setminus \{0\})$.
Assume also that $a$ is a symbol of order $m$, uniformly in $(x,t)$:
\[
|\partial_\xi^\gamma a(x,t,\xi)|
 \leq A_\gamma\langle\xi\rangle^{m-|\gamma|}
\]
for every multi-index $\gamma$ with $|\gamma|\leq [\frac{n}{p}]+1$. 

Then
\[
\|T_a^\phi f\|_{L^p(\mathbb R^d\times\mathcal I)}
 \leq C\|f\|_{H^{s,p}(\mathbb R^d)},
\qquad f\in C^\infty_0(\mathbb R^d),
\]
and $T_a^\phi$ extends boundedly from $H^{s,p}(\mathbb R^d)$ to
$L^p(\mathbb R^d\times\mathcal I)$.
\end{theorem}

\subsection{Proof of Theorem \ref{Th:complex:phases}\label{Subsection:Local:global:proof} for general symbols}
Now we consider the case of general symbols. 
First, we require the following lemma:
\begin{lemma}\label{Freezing:to:global:invariance:translatations}
Let \(I\subset\mathbb{R}\), and let
\[
\phi(t,x,\xi)=x\cdot\xi+\Phi(t,x,\xi),
\qquad
(t,x,\xi)\in I\times\mathbb{R}^{d}\times
(\mathbb{R}^{d}\setminus\{0\}),
\]
be a smooth real phase, positively homogeneous of degree \(1\) in \(\xi\).
For \(h\in\mathbb{R}^{d}\), define
\[
\phi_h(t,x,\xi)
   :=x\cdot\xi+\Phi(t,x-h,\xi).
\]
Suppose that \(\phi\) satisfies the cinematic curvature condition on
\(\Omega\subset I\times\mathbb{R}^{d}\). Then \(\phi_h\) satisfies the
same condition, with the same constants, on
\[
\Omega_h:=\{(t,x+h):(t,x)\in\Omega\}.
\]
In particular, if \(\phi\) satisfies the condition uniformly on
\(I\times\mathbb{R}^{d}\), then so does \(\phi_h\), for every
\(h\in\mathbb{R}^{d}\), with the same constants.
\end{lemma}

\begin{proof}
For \(y=x-h\), we have
\[
\phi_h(t,x,\xi)
 = (x-h)\cdot\xi+\Phi(t,x-h,\xi)+h\cdot\xi
 = \phi(t,x-h,\xi)+h\cdot\xi.
\]
Let \(\alpha\) be any multi-index in \(\xi\), and let \(\beta\) be a
nonzero multi-index in \((t,x)\). Since every \((t,x)\)-derivative
annihilates \(h\cdot\xi\), and translation commutes with
differentiation, it follows that
\[
\partial_{(t,x)}^\beta\partial_\xi^\alpha
       \phi_h(t,x,\xi)
 =
\bigl(\partial_{(t,x)}^\beta\partial_\xi^\alpha
       \phi\bigr)(t,x-h,\xi).
\]
In particular,
\[
\partial^2_{x,\xi}\phi_h(t,x,\xi)
 =
\partial^2_{x,\xi}\phi(t,x-h,\xi),
\]
so the mixed-Hessian rank condition for \(\phi_h\) at \((t,x)\)
is exactly the corresponding rank condition for \(\phi\) at
\((t,x-h)\). Moreover, writing
\[
\Gamma_\phi(t,x,\xi):=\nabla_{(t,x)}\phi(t,x,\xi),
\]
the identity above gives
\[
\Gamma_{\phi_h}(t,x,\xi)
   =\Gamma_\phi(t,x-h,\xi).
\]
Consequently, the hypersurface in \(\mathbb{R}^{d+1}\) parametrized by
\(\Gamma_{\phi_h}(t,x,\cdot)\) is identical to the one parametrized by
\(\Gamma_\phi(t,x-h,\cdot)\). Their Gauss maps, curvature forms, and
the ranks of the derivatives used in the cinematic curvature condition
therefore agree. Thus the condition for \(\phi_h\) at \((t,x)\) holds
whenever the condition for \(\phi\) holds at \((t,x-h)\), with the same
constants. If \((t,x)\in\Omega_h\), then \((t,x-h)\in\Omega\), proving the claim
on \(\Omega_h\). If \(\Omega=I\times\mathbb{R}^{d}\), then
\(\Omega_h=\Omega\) for every \(h\).
\end{proof}

\begin{proof}[Proof of Theorem \ref{Th:complex:phases}]
Let us apply the local-to-global criterion in Theorem \ref{Th:LS-local-global}. Note that since we have proved the theorem for symbols with compact support, we have the following property:
\begin{itemize}
    \item[(LS0)] For every compact ball $B\subset\mathbb R^d$, there exists
$C_B$ such that
\[
 \|Fg\|_{L^p(B\times\mathcal I)}
 \leq C_B\|g\|_X
 \quad\text{for all }g\in C^\infty_0(\mathbb R^d)
 \text{ with }\supp g\subset B,
\] and $X=L^p_{s}=H^{s,p},$ for $s=s_p-\sigma.$
Now, we need to prove that $F$ satisfies the property:
\item[(LS1)] For every compact ball $B\subset\mathbb R^d$, there exists
$C_B$ such that, uniformly for $h\in\mathbb R^d$,
\[
 \|Tg\|_{L^p((B+h)\times\mathcal I)}
 \leq C_B\|g\|_X
 \quad\text{for all }g\in C^\infty_0(\mathbb R^d)
 \text{ with }\supp g\subset B+h.
\]
\end{itemize}
Note that 
$$\tau_h^* F \tau_h=\smallint_{\mathbb{R}^2}e^{i(x\cdot \xi+\Phi(t, x-h,\xi))}a(t,x-h,\xi)\widehat{f}(\xi)=F_{b_h}^{\phi_h},$$ where 
$$b_h(t,x,\xi)=a(t,x-h,\xi),\quad \phi_{h}(t,x,\xi)=x\cdot \xi+\Phi(t, x-h,\xi).$$ Since the Kohn-Nirenberg seminorms for $a_h$ and  $\phi_{h}$ agrees, with the ones for $a$ and  $\phi.$ Indeed,
choose an integer $M$ and define
\[
\mathfrak p_M(b)
=
\max_{|\alpha|+j+|\gamma|\leq M}
\sup_{x,t,\xi}
\langle\xi\rangle^{-m+|\gamma|}
\left|
\partial_x^\alpha\partial_t^j\partial_\xi^\gamma
b(x,t,\xi)
\right|.
\]
The derivatives of $a$ have size independently of $h$.
The assumed uniform symbol bounds for $a$ therefore imply
\[
\mathfrak p_M(b_h)
= \mathfrak p_M(a),\,\text{ for every }h\in\mathbb R^d.
\]
Similarly, for the phase, let us define
the seminorms
\[
\mathfrak q_M(\Phi)
=
\max_{|\alpha|+j+|\gamma|\leq M}
\sup_{x,t,\xi}
\langle\xi\rangle^{|\gamma|}
\left|
\partial_x^\alpha\partial_t^j\partial_\xi^\gamma
\nabla \Phi_\xi(x,t,\xi)
\right|,\,\,|\xi|\geq 0.
\] Then, we have that
\[
\mathfrak q_M(\phi_h)
= \mathfrak q_M(\phi),
\, \text{for every }h\in\mathbb R^d.
\] 
In consequence the operator norm of $\chi_B T^\phi_{b_h} \chi_B$ from $H^{s,p}(\mathbb R^d)$ to
$L^p(\mathbb R^d\times\mathcal I)$ is bounded by a quantity depending only on a finite number of seminorms of $p_M(a)$ and of $q_M(\phi)$ independent of $h,$ and depending on $B.$
That is
\[
\|\chi_B T^\phi_{b_h}\chi_B f\|_{L^p(\mathbb R^d\times\mathcal I)}
\leq C_B\|f\|_{H^{s,p}(\mathbb R^d)}
\]
with $C_B$ independent of $h$. Indeed, we have used that, for some $\tau,$ since $\phi_\tau$ satisfies the {\it CCC Property globally}, any 
$$(\phi_\tau)_h:= (\phi_\tau)_{h}(t,x,\xi)=x\cdot \xi+\Re(\Phi(t, x-h,\xi))+\tau \Im(\Phi(t, x-h,\xi)),$$ 
also satisfies the same property globally for all $h\in \mathbb{R}^d,$ see Lemma \ref{Freezing:to:global:invariance:translatations}. Note, the argument in Remark \ref{Rem:Invariant} proves that the property (LS1) holds if and only if 
$$ \chi_{B}(\tau_h^* \mathcal K \tau_h)\chi_{B}: H^{s,p}\rightarrow L^p(\mathbb{R}^d\times \mathcal{I})$$ is bounded and 
$$\widetilde{C_{B}}=\sup_{h}\Vert  \chi_{B}(\tau_h^* \mathcal K \tau_h)\chi_{B}\Vert_{\mathscr{B}(H^{s,p}, L^p(\mathbb{R}^d\times \mathcal{I}))}<\infty,$$ which is exactly what we have proved. Let us observe that we have the property (LS2) in Theorem \ref{Th:LS-local-global} verified in view of Lemma \ref{Lem:LS-kernel-decay}. In view of both, Corollary \ref{Cor:LS-global} and of Theorem  \ref{Th:LS-local-global} we have that  $T_a^\phi$ extends boundedly from $H^{s,p}(\mathbb R^d)$ to
$L^p(\mathbb R^d\times\mathcal I)$. The proof is complete.
\end{proof}

\section{Application to an Interior Boundary Value Problem (Poincar\'e's problem)}\label{Poincar:BVP:Section}

In what follows we consider an application to the {\it interior boundary value problem}, for this we follow the notation and terminology of Melin and Sj\"ostrand \cite{Melin:Sjostrand1976} of  Poincar\'e's problem, see ``{\it Leçons de mécanique céleste,}  Tome III \cite{Poincare10}. 
\subsubsection{ The parametrix of Poincar\'e's problem}
Let $X$ be a compact smooth manifold of dimension $d$, and let
$\Gamma\subset X$ be a smooth closed hypersurface. We assume that
$$
X\setminus\Gamma=X_{+}\cup X_{-},
$$
where $X_{+}$ and $X_{-}$ are disjoint open sets having $\Gamma$ as their
common boundary. Consider the first-order pseudodifferential operator
$$
P=m(x,D_x)+iQ(x,D_x),
$$
where $m(x,D_x)$ is a real vector field and $Q\in\Psi^1(M)$ has real
principal symbol $q_1(x,\xi)$. We assume that
$$
q_1(x,\xi)\leq 0, \qquad x\in X_{+},
$$
and
$$
q_1(x,\xi)\geq 0, \qquad x\in X_{-}.
$$
Let us write
$$
m(x,D_x)=\sum_{j=1}^{n}m_j(x)D_{x_j},
\qquad D_{x_j}=-i\partial_{x_j},
$$
and denote the principal symbol of the vector field by
$$
m_1(x,\xi)=\sum_{j=1}^{n}m_j(x)\xi_j.
$$
The principal symbol of $P$ is therefore
\begin{equation}
p_1(x,\xi)=m_1(x,\xi)+iq_1(x,\xi).
\label{eq:principal-symbol}
\end{equation}
Let
$$
K=\left\{x\in X:q_1(x,\xi)=0\text{ for some }\xi\neq0\right\}.
$$
We impose the following hypotheses:
\begin{enumerate}
\item $m$ does not vanish on $K$;
\item no maximal integral curve of $m$ is entirely contained in $K$;
\item $m$ is transversal to $\Gamma$ and directed into $X_{+}$.
\end{enumerate}
Let
$$
\gamma:C^\infty(X)\longrightarrow C^\infty(\Gamma)
$$
be the restriction operator. We first consider the homogeneous interior
boundary value problem
\begin{equation}
\begin{cases}
Pu=0, & \text{in }X,\\
\gamma u=g, & \text{on }\Gamma,
\end{cases}
\label{eq:homogeneous-boundary-problem}
\end{equation}
and later we will construct a parametrix for the inhomogeneous PDE model
\begin{equation}
\begin{cases}
Pu=f & \text{in }X,\\
\gamma u=g & \text{on }\Gamma.
\end{cases}
\label{eq:inhomogeneous-boundary-problem}
\end{equation}
Write
$$
T^*X|_{\Gamma}
  =\{(y,\xi):y\in\Gamma,\ \xi\in T_y^*X\}.
$$

As for us the construction of the phase functions for the family of Fourier integral operators  that appear in the integral expression of the parametrix of $E$ is important, we record the following properties from Melin--Sj\"ostrand \cite{Melin:Sjostrand1976} (with emphasis in their proof about their computation of the phases functions). 
\begin{lemma}\label{Parametrix:E} For smooth data $(f,g)$, the boundary-value parametrix is given by
\begin{equation}
\mathcal E(f,g)
 =\bigl(E-E_+\gamma E\bigr)f+E_+g.
\label{eq:correct-full-parametrix}
\end{equation} where $E$ is a right parametrix for $P,$ and $E_+,$ a Poisson type operator for $P$ in the sense that these operators satisfy the identities $PE\equiv I,$ and  $EP\equiv I-F_+$. Moreover
    $$
PE_+\equiv0,
\qquad
\gamma E_+\equiv I.
$$ Above $E$ and $F_+$ are Fourier integral operators with complex phases of positive type and of order zero. 
\end{lemma}
\begin{proof} The proof is due to Melin and Sj\"ostrand \cite{Melin:Sjostrand1976}, let us make a sketch of it here. Indeed,
let us consider
\begin{equation}
\Sigma
 =\{(y,\xi)\in T^*X|_{\Gamma}\setminus 0:
                  m_1(y,\xi)=0\}.
\label{eq:correct-Sigma}
\end{equation}
The transversality of $m$ to $\Gamma$ implies that restriction of covectors
to $T_y\Gamma$ defines a conic diffeomorphism
\begin{equation}
\nu:\Sigma\longrightarrow T^*\Gamma\setminus0,
\qquad
\nu(y,\xi)=(y,\xi|_{T_y\Gamma}).
\label{eq:nu-restriction}
\end{equation}
Indeed, $m_1(y,\xi)=\xi(m(y))=0$ determines the normal component of
$\xi$ uniquely from its tangential restriction because $m(y)$ is not tangent
to $\Gamma$. The real conic manifold used for the boundary kernel is
\begin{equation}
N'
 =\{(\rho,-\nu(\rho)):\rho\in\Sigma\}
 \subset T^*X\times T^*\Gamma,
\label{eq:correct-Nprime}
\end{equation}
where the base points in the two factors are identified along the diagonal
$\Gamma\hookrightarrow X\times\Gamma$.  The minus sign is the usual kernel
convention.  The manifold $N'$ is real, conic, and null-symplectic.  

Let $\widetilde{T^*(X\times\Gamma)}$ denote a local almost-analytic
complexification of the cotangent bundle ${T^*(X\times\Gamma)}$ over ${X\times\Gamma}$.  In local coordinate systems we write its canonical
points as
$$
(z,\zeta;w,\eta),
\qquad z=x+iu,\quad \zeta=\xi+i\upsilon,
$$
with analogous notation $(w,\eta)$ on the $\Gamma$ factor.  The real
cotangent bundle is the real locus $u=\upsilon=0$ and the corresponding
conditions in the second factor.

For $\alpha\in S^*X|_{\Gamma}\cap\Sigma$, Proposition 3.4 of
Melin--Sj\"ostrand \cite{Melin:Sjostrand1976}  gives a strictly positive complex Lagrangian manifold
$$
\Lambda'_{\alpha,0}
 \subset\widetilde{T^*(X\times\Gamma)}\setminus0,
$$
whose real trace contains the half-ray
$$
\{r(\alpha,-\nu(\alpha)):r>0\}.
$$
 In local
coordinates, if $\varrho=(z,\zeta;w,\eta)$, put
$$
S(\varrho)
 =-\langle\operatorname{Im}z,\operatorname{Re}\zeta\rangle
  -\langle\operatorname{Im}w,\operatorname{Re}\eta\rangle.
$$
Then, see \cite[Theorem 1.5]{Melin:Sjostrand1976} 
\begin{equation}
S(\varrho)\geq-C|\operatorname{Im}\varrho|^3
\quad\text{on }\Lambda'_{\alpha,0},
\label{eq:correct-positivity}
\end{equation}
near the real locus. Locally, $\Lambda'_{\alpha,0}$ can be represented by a positive complex
phase $\psi_\alpha(x,y,\theta)$:
\begin{equation}
\Lambda'_{\alpha,0}
 =\left\{
 \left(x,\partial_x\psi_\alpha;
       y,-\partial_y\psi_\alpha\right):
       \partial_\theta\psi_\alpha=0
 \right\}.
\label{eq:initial-phase-lagrangian}
\end{equation}
Let us define
$$
p_{X\times\Gamma}(x,\xi;y,\eta):=p(x,\xi).
$$
Choose an almost-analytic extension $\widetilde p(z,\zeta)$ satisfying
$$
\widetilde p|_{T^*X}=p,
\qquad
\bar\partial\widetilde p=O(|\operatorname{Im}(z,\zeta)|^N)
\quad\text{for every fixed }N,
$$
and choose it homogeneous of degree one in the conic variables.  The
Hamilton vector field on the complexified product is
\begin{equation}
W_{\widetilde p}
 =\sum_{j=1}^{n}
 \left(
 \frac{\partial\widetilde p}{\partial\zeta_j}
                  \frac{\partial}{\partial z_j}
 -\frac{\partial\widetilde p}{\partial z_j}
                  \frac{\partial}{\partial\zeta_j}
 \right),
\label{eq:correct-complex-Hamilton-field}
\end{equation}
with zero components in the $(w,\eta)$ variables.  Thus
\begin{equation}
\begin{aligned}
\dot z_j(t)
 &=\frac{\partial\widetilde p}{\partial\zeta_j}(z(t),\zeta(t)),\\
\dot\zeta_j(t)
 &=-\frac{\partial\widetilde p}{\partial z_j}(z(t),\zeta(t)),\\
\dot w(t)&=0,
\qquad
\dot\eta(t)=0.
\end{aligned}
\label{eq:complex-bicharacteristics}
\end{equation}
Because $p=m_1+iq$, equations \eqref{eq:complex-bicharacteristics} become
\begin{equation}
\begin{aligned}
\dot z_j(t)
 &=\widetilde m_j(z(t))
   +i\,\partial_{\zeta_j}\widetilde q(z(t),\zeta(t)),\\
\dot\zeta_j(t)
 &=-\sum_{k=1}^{n}
      \partial_{z_j}\widetilde m_k(z(t))\,\zeta_k(t)
   -i\,\partial_{z_j}\widetilde q(z(t),\zeta(t)).
\end{aligned}
\label{eq:complex-flow-m-q}
\end{equation}
On the real locus these equations have the formal initial velocities
\begin{equation}
\dot x_j=m_j(x)+i\partial_{\xi_j}q(x,\xi),
\qquad
\dot\xi_j=-\sum_{k=1}^{n}
  \partial_{x_j}m_k(x)\xi_k-i\partial_{x_j}q(x,\xi).
\label{eq:real-initial-velocity}
\end{equation}
For sufficiently small times $|t|$, Proposition 3.3 in Melin and Sj\"ostrand \cite{Melin:Sjostrand1976} gives
\begin{equation}
\Lambda'_{\alpha,t}
 =\exp(tW_{\widetilde p})(\Lambda'_{\alpha,0}),
\qquad -T_-(\alpha)<t<T_+(\alpha),
\label{eq:propagated-Lagrangian}
\end{equation}
as a smooth family of positive Lagrangians.  The numbers $T_\pm(\alpha)$
are local maximal times. The common associated Lagrangian $\Lambda_{E_+}$ is characterized by
\begin{equation}
\widetilde p|_{\Lambda_{E_+}}=0,
\label{eq:p-zero-correct}
\end{equation}
and by the real-trace condition, see \cite[Proposition 4.1]{Melin:Sjostrand1976}
\begin{equation}
(\Lambda_{E_+})_{\mathbb R}
\end{equation}
$$=\left\{(\rho,-\nu(u)):
 u\in\Sigma,\ \rho\text{ and }u\text{ belong to the same real}
 \text{ bicharacteristic strip of }p\right\}.
$$

By  \cite[Proposition 3.6]{Melin:Sjostrand1976}, the  family $\Lambda'_{\alpha,t}$ has locally, a parametrization by a complex phase.
For every phase chart there are $\Phi_{\alpha,t}(x,y,\theta)$ and amplitudes
$a_{\alpha,t}$ such that
\begin{equation}
A_{\alpha,t}(x,y)
 =(2\pi)^{-N}\smallint
 e^{i\Phi_{\alpha,t}(x,y,\theta)}
 a_{\alpha,t}(x,y,\theta)\,d\theta,
\label{eq:propagated-oscillatory-integral}
\end{equation}
and
\begin{equation}
\Lambda'_{\alpha,t}
 =\left\{
 \left(x,\partial_x\Phi_{\alpha,t};
       y,-\partial_y\Phi_{\alpha,t}\right):
       \partial_\theta\Phi_{\alpha,t}=0
 \right\}.
\label{eq:propagated-phase-lagrangian}
\end{equation}
The phase satisfies
\begin{equation}
\Phi_{\alpha,0}=\psi_\alpha,
\label{eq:phase-initial-condition}
\end{equation}
and the Eikonal equation on the critical set:
\begin{equation}
\partial_t\Phi_{\alpha,t}(x,y,\theta)
 +\widetilde p\left(
 z,\partial_x\Phi_{\alpha,t}(x,y,\theta)
 \right)=0,
\qquad
\partial_\theta\Phi_{\alpha,t}=0.
\label{eq:correct-eikonal}
\end{equation}
Here $z:=\widetilde{x}$ denotes the complexification of $x$.  Equivalently, after changing the phase by
terms vanishing on the critical set, one may write
\begin{equation}
\partial_t\Phi_{\alpha,t}
 +\widetilde p\left(z,\partial_x\Phi_{\alpha,t}\right)
 =\sum_{j=1}^{N}b_j(x,y,\theta,t)
       \partial_{\theta_j}\Phi_{\alpha,t}.
\label{eq:eikonal-mod-critical-ideal}
\end{equation}
Using $p=m_1+iq$, the principal equation reads
\begin{equation}
\partial_t\Phi_{\alpha,t}
 +\sum_{j=1}^{n}m_j(z)\partial_{x_j}\Phi_{\alpha,t}
 +i\,\widetilde q\left(z,\partial_x\Phi_{\alpha,t}\right)=0
\quad\text{on }\{\partial_\theta\Phi_{\alpha,t}=0\}.
\label{eq:eikonal-m-q}
\end{equation}
The phase is explicit in the following local construction.  Let
$(x_0,\xi_0)$ be a point on the initial Lagrangian generated by
$\psi_\alpha$, and let
$$
(x(t),\xi(t))
 =\exp(tW_{\widetilde p})(x_0,\xi_0)
$$
solve \eqref{eq:complex-bicharacteristics}.  In a chart where the endpoint
map can be solved for $x_0$ in terms of $(x,y,\theta)$, one may take
\begin{equation}
\Phi_{\alpha,t}(x,y,\theta)
 =\psi_\alpha(x_0,y,\theta)
 +\smallint_{0}^{t}
 \left[
 \langle\xi(s),\dot x(s)\rangle
 -\widetilde p(x(s),\xi(s))
 \right]ds,
\qquad x(t)=x.
\label{eq:local-action-phase}
\end{equation}
The amplitudes are obtained after the Eikonal equation.  They solve the
transport equations obtained from
\begin{equation}
(D_t+P_x)\left(e^{i\Phi_{\alpha,t}}a_{\alpha,t}\right)
 \in C^\infty,
\qquad D_t=-i\partial_t,
\label{eq:transport-equation}
\end{equation}
recursively. Let $A_\alpha=A_{\alpha,0}$ be the initial family and put
$$
U(t)=e^{-itP}.
$$
Since $U(t)A_\alpha$ vanishes for large $|t|$, define 
\begin{equation}
H
 =\smallint_{S^*X|_{\Gamma}\cap\Sigma}
   \smallint_{-\infty}^{\infty}U(t)A_\alpha\,dt\,d\alpha.
\label{eq:correct-H}
\end{equation}
Its kernel is represented locally by
\begin{equation}
K_H(x,y)
 =\smallint\!\smallint\!\smallint
 e^{i\Phi_{\alpha,t}(x,y,\theta)}
 a_{\alpha,t}(x,y,\theta)\,d\theta\,dt\,d\alpha.
\label{eq:correct-H-kernel}
\end{equation}
Since $(D_t+P_x)U(t)A_\alpha=0$ and the endpoint terms vanish under the
above convention,
\begin{equation}
PH
 =-\smallint_{S^*X|_{\Gamma}\cap\Sigma}
   \smallint_{-\infty}^{\infty}D_t(U(t)A_\alpha)\,dt\,d\alpha
 \equiv0.
\label{eq:PH-zero}
\end{equation}
The restriction operator $\gamma$ is transversal to the canonical relation
of $H$.  Consequently $\gamma H$ is an elliptic pseudodifferential operator
of order zero.  If $B$ is a
parametrix satisfying
$$
B(\gamma H)=I+R,\qquad R\in\Psi^{-\infty}(\Gamma),
$$
then
\begin{equation}
E_+=HB
\label{eq:correct-Poisson}
\end{equation}
is the Poisson operator and
$$
PE_+\equiv0,
\qquad
\gamma E_+\equiv I.
$$
For the interior parametrix, we work instead on the product space $X\times X$.  The initial real
canonical relation is the diagonal, represented by the half-rays through
$(\alpha,-\alpha)$, $\alpha\in S^*X$.  Proposition 3.4 of \cite{Melin:Sjostrand1976} gives positive
initial Lagrangians $\Lambda_{\alpha,0}$, with local phases
\(\Psi_\alpha(x,y,\theta)\).  Propagate them by the same Hamilton field in
the first factor and let $\Phi^\pm_{\alpha,t}$ denote the corresponding
local phases for $t>0$ and $t<0$.

Choose a smooth family $\pi_\alpha$ with
$$
\smallint_{S^*X}\pi_\alpha\,d\alpha\equiv I,
\qquad
\pi_+=\smallint_{S^*X_+}\pi_\alpha\,d\alpha,
\qquad
\pi_- =\smallint_{S^*X_-}\pi_\alpha\,d\alpha.
$$
Then, a right parametrix of $P$ is given
\begin{equation}
E
 =i\smallint_{0}^{\infty}U(t)\pi_+\,dt
  -i\smallint_{-\infty}^{0}U(t)\pi_-\,dt.
\label{eq:correct-E}
\end{equation}
It has locally a  kernel of the form
\begin{equation}
\begin{aligned}
K_E(x,y)
 &=i\smallint_{0}^{\infty}\!\smallint\!\smallint
 e^{i\Phi^+_{\alpha,t}(x,y,\theta)}
 a^+_{\alpha,t}(x,y,\theta)\,d\theta\,dt\,d\alpha\\
 &\quad-i\smallint_{-\infty}^{0}\!\smallint\!\smallint
 e^{i\Phi^-_{\alpha,t}(x,y,\theta)}
 a^-_{\alpha,t}(x,y,\theta)\,d\theta\,dt\,d\alpha.
\end{aligned}
\label{eq:correct-E-kernel}
\end{equation}
It satisfies the identities $PE\equiv I$ and  $EP\equiv I-F_+$ with $F_+$ being a Fourier integral operator of order zero and with a complex phase of positive type.
 Finally, for data $(f,g)\in \mathscr{E}'(X)$, the boundary-value parametrix is
\begin{equation}
\mathcal E(f,g)
 =\bigl(E-E_+\gamma E\bigr)f+E_+g.
\label{eq:correct-full-parametrix}
\end{equation}
The proof of the lemma is complete.
\end{proof}

\begin{remark}[Explicit computation of the phase \cite{Melin:Sjostrand1976}]
\label{subsec:closed-phase-expression}

Let
$$
p_1(x,\xi)=m_1(x,\xi)+i q_1(x,\xi),
\qquad
m_1(x,\xi)=\sum_{j=1}^{n}m_j(x)\xi_j,
$$
where $q_1=\sigma_1(Q)$ is the principal symbol of $Q$.  Let
$\widetilde m_1$ and $\widetilde q_1$ be almost-analytic extensions of
$m_1$ and $q_1$, respectively, and put
$$
\widetilde p_1=\widetilde m_1+i\widetilde q_1.
$$
For a local initial positive phase $\psi_\alpha$, the phase of the
propagated Fourier integral distribution is given by the following local
generating-function formula:
\begin{equation}
\Phi_{\alpha,t}(x,y,\theta)
=
\psi_\alpha(x_0,y,\theta)
+\smallint_0^t
\left[
\left\langle\zeta(s),\dot z(s)\right\rangle
-\widetilde m_1(z(s),\zeta(s))
-i\widetilde q_1(z(s),\zeta(s))
\right]\,ds
\label{eq:closed-local-phase}
\end{equation}
where $(z(s),\zeta(s))$ is the complex bicharacteristic determined by
\begin{equation}
\dot z_j(s)
=\frac{\partial\widetilde p_1}{\partial\zeta_j}
\bigl(z(s),\zeta(s)\bigr),
\qquad
\dot\zeta_j(s)
=-\frac{\partial\widetilde p_1}{\partial z_j}
\bigl(z(s),\zeta(s)\bigr),
\label{eq:closed-phase-flow}
\end{equation}
with initial and endpoint conditions
\begin{equation}
z(0)=x_0,
\qquad
\zeta(0)=\partial_{x_0}\psi_\alpha(x_0,y,\theta),
\qquad
z(t)=x.
\label{eq:closed-phase-endpoint}
\end{equation}
The auxiliary variables satisfy
$$
\partial_\theta\Phi_{\alpha,t}=0.
$$
Equivalently, $\Phi_{\alpha,t}$ is characterized by the Hamilton--Jacobi
equation
\begin{equation}
\partial_t\Phi_{\alpha,t}
+\widetilde m_1
\left(x,\partial_x\Phi_{\alpha,t}\right)
+i\widetilde q_1
\left(x,\partial_x\Phi_{\alpha,t}\right)
=0
\quad\text{on }\{\partial_\theta\Phi_{\alpha,t}=0\},
\label{eq:closed-phase-HJ}
\end{equation}
with
$
\Phi_{\alpha,0}=\psi_\alpha.
$
\end{remark}
\begin{remark}
    Formula \eqref{eq:closed-local-phase} is a closed expression in
terms of $m$ and $Q$.  Observe that, in the special case where $\widetilde p_1$ is chosen homogeneous of degree one in $\zeta$, then
Euler's identity gives
$$
\left\langle\zeta(s),\dot z(s)\right\rangle
=\left\langle\zeta(s),
\partial_\zeta\widetilde p_1(z(s),\zeta(s))\right\rangle
=\widetilde p_1(z(s),\zeta(s)),
$$
so the integral in \eqref{eq:closed-local-phase} vanishes along an exact
homogeneous Hamilton trajectory. 
\end{remark}
\begin{remark}
    Note that, in the constant-coefficient case, with $m_j$ and $q_1$ independent of $x$
and with the initial phase
$$
\psi(x,y,\xi)=\langle x-y,\xi\rangle,
$$
the formula becomes the exact expression
\begin{equation}
\Phi_t(x,y,\xi)
=\langle x-y,\xi\rangle
-t\bigl(m_1(\xi)+i q_1(\xi)\bigr).
\label{eq:constant-coefficient-phase} 
\end{equation} However, since $q_1\leq 0$ on $X_+$ and $q_2\geq 0$ on $X_+$ one has that $q_1\equiv 0.$ Since this case is not interesting, one can also make another analysis that is non-trivial. One could fix a point $x_0\in X_+$ (or $x_0\in X_-,$) and for $\varepsilon>0,$ one could try to approximate the parametrix $E$ of $P$ around $x_0.$ This since one could consider $\varepsilon>0,$ small enough and try to approximate the operator
$$f\mapsto \chi_\varepsilon(x)E f,$$ where $\chi_\varepsilon\in C^{\infty}_0(B(x_0,\varepsilon)).$ The one could try, modulo lower order terms, to approximate
$$\chi_\varepsilon(x)E\sim E_\varepsilon,$$
where $E_\varepsilon$ is associated to the freezing complex phase 
\begin{equation}
\Phi_t(x,y,\xi)
=\langle x-y,\xi\rangle
-t\bigl(m_1(x_0,\xi)+i q_1(x_0,\xi)\bigr).
\label{eq:constant-coefficient-phase} 
\end{equation} 
\end{remark}

\begin{definition}\label{Defi:PBVP}
    We say that $E$ is admissible for the cinematic curvature condition if, simultaneously, the family of canonical relations
    $C_{t}=\textnormal{WF}(U(t)\pi_\pm),$ admits a family of smooth Melin-Sj\"ostrand type functions
    $$\phi_\tau(t):=\phi_\tau(x,t,\eta),$$ of $C^\infty$-type in $t\in \mathbb{R},$ with $\tau\in \mathbb{R}$ fixed, satisfying the cinematic curvature condition.
\end{definition}
\begin{definition}\label{admissible}
    A test function $\chi\in C^{\infty}(X_\pm)$ with $\chi\equiv 0$ in $\Gamma$ is admissible, if the phase of the operator $\chi(x) E,$ satisfies the property that, for $\eta\neq 0,$  $\textnormal{Im}(\phi_{i}(x,t,\eta))>0$ in the support of $\chi.$
\end{definition}
\begin{remark}\label{admissible:chi}
    Note that a sufficient condition for the admissibility condition in Definition \ref{admissible} is that the strict  sign conditions
\[
q_1(x,\xi)<0 \quad (x\in X_+,\ \xi\neq0),
\qquad
q_1(x,\xi)>0 \quad (x\in X_-,\ \xi\neq0),
\]
together with the hypothesis that the real bicharacteristics
lie in \(X_+\) or in \(X_-\) occur in the support of $\chi$.  In particular,
for initial points on \(\Gamma\), this property follows locally
from the assumption that \(m\) is transverse to \(\Gamma\) and points
into \(X_+\).
\end{remark}
\begin{remark}
    An example of phases where the canonical relation $C_t$ admits a family of Sj\"ostrand type phase-functions $\phi_\tau$  with $\tau\in \mathbb{R}$ fixed, satisfying the cinematic curvature condition, is constructed in   Example  \ref{modelase} for the model case  $\Gamma=\{x_d=0\},$ $ X_+=\{x_d>0\},$ and $ X_-=\{x_d<0\}.$
\end{remark}
\begin{example}\label{example} After certain reductions, modulo, lower order terms,  in the case of the analysis around a point $x_0\in X_+,$ the parametrix $\chi_\varepsilon(x)E\sim E_\varepsilon,$ with $\chi_\varepsilon\in C^{\infty}_0(B(x_0,\varepsilon)),$ can be approximated by an operator $E_\varepsilon$ with the phase 
\begin{equation}
\Phi_t(x,y,\xi)
=\langle x-y,\xi\rangle
-t\bigl(m_1(x_0,\xi)+i q_1(x_0,\xi)\bigr),
\label{eq:constant-coefficient-phase} 
\end{equation} note that the parametrix $E_\varepsilon$ is admissible for the cinematic curvature condition
if for instance the phase
\begin{equation}
\Phi_\tau(x,t,\xi)
=\langle x,\xi\rangle
-t\bigl(m_1(x_0,\xi)+\tau q_1(x_0,\xi)\bigr),
\label{eq:constant-coefficient-phase}
\end{equation} satisfies the cinematic curvature condition.
\end{example}

\begin{proof}[Proof of Theorem \ref{Th:Poincare}] The right parametrix of $P$ as constructed by Melin and Sj\"ostrand \cite{Melin:Sjostrand1976} is given via
\begin{equation}
E
 =i\smallint_{0}^{\infty}U(t)\pi_+\,dt
  -i\smallint_{-\infty}^{0}U(t)\pi_-\,dt.
\label{eq:correct-E}
\end{equation} 
Let us assume that  $E$ is admissible for the cinematic curvature condition, in the sense that the family of canonical relations
    $C_{t}=\textnormal{WF}(U(t)\pi_\pm),$ admits a family of smooth Melin-Sj\"ostrand type functions
    $$\phi_\tau(t):=\phi_\tau(x,t,\eta),$$ of $C^\infty$-type in $t\in \mathbb{R},$ with $\tau\in \mathbb{R}$ fixed, satisfying the cinematic curvature condition. So, we have that 
\[
e^{-itP}\pi_+
=\widetilde U_+(t),\,\,
e^{-itP}\pi_-
= \widetilde U_-(t)
\]
where
\[
\widetilde U_+(t)=0\quad(t\geq T_+),
\qquad
\widetilde U_-(t)=0\quad(t\leq -T_-).
\]
The existence of $T_+,T_{-} $ is proved in \cite[Page 372]{Melin:Sjostrand1976}. Let us consider $\chi\in C^{\infty}(X_+)$ being an admissible test function in the sense of Definition \ref{admissible}. In consequence, we have that 
\begin{align*}
   & \Vert Ef\Vert_{L^p(X_+,\chi dx)} \leq \smallint_0^\infty\Vert U(t)\pi_+f\Vert_{L^p(X_+,\chi dx)}\\
   & \leq \smallint_0^T\Vert U(t)\pi_+f\Vert_{L^p(X_+,\chi dx)}+ \smallint_T^\infty\Vert U(t)\pi_+f\Vert_{L^p(X_+,\chi dx)}\lesssim_T \left(\smallint_0^T\Vert U(t)\pi_+ f\Vert^p_{L^p(X_+,\chi dx)}dt\right)^{\frac{1}{p}}\\
     &=\left(\smallint_0^T\Vert \chi(x)U(t)\pi_+ f\Vert^p_{L^p(X_+)}dt\right)^{\frac{1}{p}}\lesssim_\chi \Vert f\Vert_{L^p_{s_p-\sigma}(X)}.
\end{align*} The proof is complete.
\end{proof}

Next we discuss our methods with several examples in what follows. 

\begin{example}\label{modelase}
    Let us consider coordinates $ x=(x',x_d)\in\mathbb{R}^{d-1}\times\mathbb{R}$ for $d\geq 2,$ and consider $\Gamma=\{x_d=0\},$ $ X_+=\{x_d>0\},$ and $ X_-=\{x_d<0\}.$ Let us consider the operator
$$
P=D_{x_d}-i x_d\rho(D_x).
$$
with principal symbol $ p_1(x,\xi)=\xi_d-i x_d\rho(\xi).
$ Assume for simplicity that \(\rho(\xi)=|\xi|>0\) for \(\xi\neq0\),  and define
$ 
q_1(x,\xi)=-x_d\rho(\xi).
$ Then $ 
q_1(x,\xi)\leq0\text{ on }X_+,$ and
$ q_1(x,\xi)\geq0\text{ on }X_-.
$ Moreover, $ 
q_1(x,\xi)=0 \Longleftrightarrow
x_d=0, $  so that $  K=\Gamma. $ 

By fixing \(x_d=x_d^0>0\), freezing the coefficient \(x_d\) gives
\[
p_{x_d^0}(\xi)=\xi_d-i x_d^0|\xi|.
\] The parametrix $E$ around a n.b.h. $V_{x_0}$ of the point $x_0=(x_0',x_d^0),$ can be approximated by the Fourier integral operator with phase
$$
\Phi_{x_d^0}(x,t,y,\eta)
=
\langle x-y-t e_d,\eta\rangle
+i t x_d^0|\eta|,
\, t>0.
$$ Therefore, $ 
\operatorname{Im}\Phi_{x_d^0}
=
t x_d^0|\eta|\geq0.
$  Moreover, for $\eta\neq 0,$ and all $t>0,$ one has that $\operatorname{Im}\Phi_{x_d^0}>0.$ For any $\tau>0,$ one can define the family of Melin-Sjostrand phases
$$
\phi_{\tau,x_d^0}(x,t,y,\eta)
=
\langle x-y-t e_d,\eta\rangle
+\tau t x_d^0|\eta|.
$$ Note that these phases satisfy the cinematic curvature condition simultaneously when $\tau> 0.$ Indeed, writing \(z=(x,t)\), one has
\[
\partial_z\phi_{\tau,x_d^0}
=
\left(
\eta,
-\eta_d+\tau x_d^0|\eta|
\right),
\] and $ 
\partial_{x,\eta}^2\phi_{\tau,x_d^0}=I_d.
$  So, $\phi_{\tau,x_d^0}$ holds the non-degeneracy condition. On the other hand,
\[
G_{\tau,x_d^0}(\eta)
=
\frac{
\left(
e_d-\tau x_d^0\frac{\eta}{|\eta|},\,1
\right)
}{
\left|
\left(
e_d-\tau x_d^0\frac{\eta}{|\eta|},\,1
\right)
\right|
}.
\] Consequently,
\[
\left.
\partial_{\eta\eta}^{2}
\left\langle
\partial_z\phi_{\tau,x_d^0}(z,\eta),
G_{\tau,x_d^0}(\eta_0)
\right\rangle
\right|_{\eta=\eta_0}
\]
is a nonzero scalar multiple of
\[
\tau x_d^0
\frac{1}{|\eta_0|}
\left(
I_d-\widehat{\eta}_0\otimes\widehat{\eta}_0
\right),
\qquad
\widehat{\eta}_0=\frac{\eta_0}{|\eta_0|}.
\]
Hence
\[
\operatorname{rank}
\left[
\left.
\partial_{\eta\eta}^{2}
\left\langle
\partial_z\phi_{\tau,x_d^0}(z,\eta),
G_{\tau,x_d^0}(\eta_0)
\right\rangle
\right|_{\eta=\eta_0}
\right]
=d-1
\]
\end{example}
In view of the analysis of the previous Example \ref{modelase} we have the following result.
\begin{corollary}\label{Reg:pro:phase:t}
    Let us consider the Fourier integral operator 
    \begin{equation}
        Ff(x)=\smallint_{\mathbb{R}^d}\smallint_{\mathbb{R}^d}e^{ i\pi (\langle x-y-t e_d,\eta\rangle
+i t x_d^0|\eta|) } a(x,t,\eta)f(y)dy\,d\eta,
    \end{equation}where $x_d^0>0,$ $t\in\mathbb{R}^+$ and $a\in S^m$ of compact support in $t.$  Then,
    \begin{itemize}
        \item[1.] Let $d=2$ or $d$ odd (and for $d$ odd assume  $ 
a=a_1(x,t)\otimes a_2(\xi)\in S^m(\R^{d+1}\times\R^d)\cap C^\infty(\R^{d}_{x}\times \R_t^+,C^\infty(\R^d_\xi))$).

For all $p\geq \overline{p}_d,$ and all $\sigma<\frac{1}{p},$ we have that 
\begin{equation}
    \Vert F f\Vert_{L^p(\mathbb{R}^d_x\times \mathbb{R}_t)}\leq C_\sigma \Vert  f\Vert_{L^p_{m+s_p-\sigma}(\mathbb{R}^d_x)}.
\end{equation} 
\item[2.]  If $m\leq -(d-1)|\frac{1}{p}-\frac{1}{2}|,$ then $F:L^p(\mathbb{R}^d)\rightarrow L^p(\mathbb{R}^d)$ is bounded for all $1<p<\infty,$ if $a$ has compact support in $x$.
\item[3.]   If $m\leq -\frac{d-1}{2},$ then $F$ is bounded from $L^\infty(\mathbb{R}^d)$ to $BMO(\mathbb{R}^d)$ and from the Hardy space $H^1(\mathbb{R}^d)$ to $L^1(\mathbb{R}^d)$ if $a$ has compact support in $x$.
\item[4.]  If $m\leq -\frac{d-1}{2},$ then $F$ is of weak type (1,1) if $a$ has compact support in $x$.
    \end{itemize}
\end{corollary}
\begin{proof}
    For the proof observe that (1), follows from Theorem \ref{Th:complex:phases}, Corollary \ref{Th:complex:phases:cccc} and the fact that for $\tau>0,$ the phase $\phi_{\tau,x_d^0}(x,t,y,\eta)
=
\langle x-y-t e_d,\eta\rangle
+\tau t x_d^0|\eta|,$ satisfies the cinematic curvature condition, as well as, the fact that for $\eta\neq 0,$ $\textnormal{Im}(\phi_{i,x_d^0}(x,t,y,\eta))>0.$ On the other hand (4) follows from the weak (1,1) estimate proved in \cite{CR:JLMS:2026} for complex-valued functions. Finally (2) and (3) follows from the Seeger-Sogge-Stein theorem proved by Ruzhansky \cite{Ruzhansky:CWI-book}.
\end{proof}
We finalise this section with the following example, where we discuss the cinematic curvature condition for several phases.
\begin{example}\label{ex:cinematic-curvature-model:2}
Let $x=(x^1,x^2)\in\mathbb{R}^2$ and
$\theta=(\theta_1,\theta_2)\in\mathbb{R}^2\setminus\{0\}$. Define
\[
A(x,\theta):=x^1\theta_1,\qquad
B(x,\theta):=|x|^2\theta_2,\qquad
H(\theta):=\frac{\theta_2^2}{2|\theta|}.
\]
For $\varepsilon=(\varepsilon_1,\varepsilon_2,\varepsilon_3)
\in\{0,1\}^3$, let
$ 
\alpha_{\varepsilon_j}(t):=
\begin{cases}
1,&\varepsilon_j=0,\\
t,&\varepsilon_j=1,
\end{cases}
$ 
and consider the family of real phases
\[
\phi_{\varepsilon,\tau}(x,t,\theta)
=
\alpha_{\varepsilon_1}(t)A(x,\theta)
+
\alpha_{\varepsilon_2}(t)B(x,\theta)
+
\tau\alpha_{\varepsilon_3}(t)H(\theta),
\]
where $\tau\in\mathbb{R}$ is fixed. These are Melin-Sj\"ostrand phases associated to the complex-valued phase function
\[
\phi_{\varepsilon,i}(x,t,\theta)
=
\alpha_{\varepsilon_1}(t)=x^1\theta_1
+
\alpha_{\varepsilon_2}(t)|x|^2\theta_2
+
i\alpha_{\varepsilon_3}(t)\frac{\theta_2^2}{2|\theta|}.
\]
Let us consider the eight possible phases, if one wants to have $t$ as a coefficient of the terms $A,B$ and $H.$ Our motivation is to constrcut examples of Melin-Sj\"ostrand phases satisfying the cinematic curvature condition and examples where also this condition fails.
\[
\begin{array}{c|l}
\varepsilon & \phi_{\varepsilon,\tau}\\
\hline
(0,0,0) & A+B+\tau H\\
(1,0,0) & tA+B+\tau H\\
(0,1,0) & A+tB+\tau H\\
(0,0,1) & A+B+t\tau H\\
(1,1,0) & tA+tB+\tau H\\
(1,0,1) & tA+B+t\tau H\\
(0,1,1) & A+tB+t\tau H\\
(1,1,1) & tA+tB+t\tau H.
\end{array}
\]
Put, as before $z=(x,t)$. Since
$ 
\partial_x\phi_{\varepsilon,\tau}
=
\left(
\alpha_{\varepsilon_1}(t)\theta_1
+
2\alpha_{\varepsilon_2}(t)x^1\theta_2,\,
2\alpha_{\varepsilon_2}(t)x^2\theta_2
\right),
$ 
we obtain
\[
\partial^2_{x,\theta}\phi_{\varepsilon,\tau}
=
M_{\varepsilon}(x,t)
=
\begin{pmatrix}
\alpha_{\varepsilon_1}(t)
&
2\alpha_{\varepsilon_2}(t)x^1
\\[2mm]
0
&
2\alpha_{\varepsilon_2}(t)x^2
\end{pmatrix}.
\]
Consequently,
\[
\det M_{\varepsilon}(x,t)
=
2\alpha_{\varepsilon_1}(t)
\alpha_{\varepsilon_2}(t)x^2.
\]
Therefore, the non-degeneracy condition holds on
\[
\Omega_{\varepsilon}
=
\left\{
(x,t,\theta):
x\neq0,\quad
\alpha_{\varepsilon_1}(t)
\alpha_{\varepsilon_2}(t)\neq0,\quad
\theta\neq0
\right\}.
\]
In particular, if $\varepsilon_1+\varepsilon_2>0$ and $t\geq0$, then
one must restrict to $t>0$. Moreover,
\[
\partial_t\phi_{\varepsilon,\tau}
=
q_{\varepsilon,\tau}(x,\theta)
=
\varepsilon_1A(x,\theta)
+
\varepsilon_2B(x,\theta)
+
\varepsilon_3\tau H(\theta).
\]
Hence the associated cone at fixed $(x,t)$ is
\[
\Gamma_{\varepsilon,\tau}(x,t)
=
\left\{
\left(
M_{\varepsilon}(x,t)\theta,
q_{\varepsilon,\tau}(x,\theta)
\right):
\theta\neq0
\right\}.
\]
On the region $\Omega_{\varepsilon}$, the matrix $M_{\varepsilon}$ is invertible.
A normal vector to this cone at $\theta_0$ is
\[
N_{\varepsilon,\tau}(x,t,\theta_0)
=
\left(
-
M_{\varepsilon}(x,t)^{-T}
\nabla_\theta q_{\varepsilon,\tau}(x,\theta_0),
\,1
\right),
\]
and the corresponding Gauss mapping is
\[
G_{\varepsilon,\tau}(x,t,\theta_0)
=
\frac{
N_{\varepsilon,\tau}(x,t,\theta_0)
}{
\left|
N_{\varepsilon,\tau}(x,t,\theta_0)
\right|
}.
\]
Therefore,
\[
\left.
\partial^2_{\theta\theta}
\left\langle
\partial_z\phi_{\varepsilon,\tau}(z,\theta),
G_{\varepsilon,\tau}(z,\theta_0)
\right\rangle
\right|_{\theta=\theta_0}
=
\frac{
D^2_\theta q_{\varepsilon,\tau}(x,\theta_0)
}{
\left|
N_{\varepsilon,\tau}(x,t,\theta_0)
\right|
}.
\]
Since $A$ and $B$ are linear in $\theta$, their Hessians vanish.
Thus,
\[
D^2_\theta q_{\varepsilon,\tau}(x,\theta)
=
\varepsilon_3\tau D^2_\theta H(\theta).
\]
A direct computation gives
\[
D^2_\theta H(\theta)
=
\frac{2\theta_1^2-\theta_2^2}{2|\theta|^5}
\begin{pmatrix}
\theta_2^2&-\theta_1\theta_2\\
-\theta_1\theta_2&\theta_1^2
\end{pmatrix}.
\]
Hence
$ 
\operatorname{rank}D^2_\theta H(\theta)=1
$ 
whenever
$ 
2\theta_1^2-\theta_2^2\neq0.
$ 
Therefore,
\[
\operatorname{rank}
\left[
\left.
\partial^2_{\theta\theta}
\left\langle
\partial_z\phi_{\varepsilon,\tau}(z,\theta),
G_{\varepsilon,\tau}(z,\theta_0)
\right\rangle
\right|_{\theta=\theta_0}
\right]
=
1
\]
provided that
\[
\varepsilon_3=1,\qquad
\tau\neq0,\qquad
2\theta_{0,1}^2-\theta_{0,2}^2\neq0.
\]
Since $d=2$, the cinematic curvature condition requires rank $d-1=1$.
Consequently, the phases satisfying the cinematic curvature condition
microlocally are
\[
A+B+t\tau H,\qquad
tA+B+t\tau H,\qquad
A+tB+t\tau H,\qquad
tA+tB+t\tau H.
\]
They satisfy the condition on conic regions where
$ 
x^2\neq0,\qquad
2\theta_1^2\neq\theta_2^2,
$ 
and, whenever $tA$ or $tB$ occurs,
$ 
t>0.
$ The phases
\[
A+B+\tau H,\qquad
tA+B+\tau H,\qquad
A+tB+\tau H,\qquad
tA+tB+\tau H
\]
do not satisfy the cinematic curvature condition, because
$\partial_t\phi_{\varepsilon,\tau}$ is linear in $\theta$ and hence the
associated cone has zero curvature.
\end{example}

\section{Application to  Hyperbolic PDEs with complex characteristics}\label{Complex:Characteristics:Section}

\subsection{Hyperbolic first order PDEs}
Let us consider the Cauchy problem for a first-order classical pseudo-differential operator $A,$
\begin{equation}\label{Cauchy:problem:order:m:II}\begin{cases}D_tv-A v=0 ,& (t,x)\in [0,T]\times X,
\\ v(0,x)=f(x) .&   \end{cases}
\end{equation} We assume that its principal symbol $a(t,x,\xi),\,(t,x,\xi)\in [0,T]\times (T^{*}X\setminus \{0\}),$ has non-negative imaginary part, namely, $a$ satisfies $$\textnormal{Im}[a(t,x,\xi)]> 0, \,|\xi|\neq 0.$$
Although the following fact is classical, we include its proof here since we require the explicit computation of the complex-valued phase function of the solution operator to \ref{Cauchy:problem:order:m:II}, see Tr\`eves \cite[Page 582]{Treves:1980:Vol2}.
\begin{lemma}\label{lemma:solution:CC} The solution operator $U(t):C^\infty(X)\rightarrow\mathscr{D}'(X),$ to
\begin{equation}
    D_tU(t)=A U(t),\,0\leq t\leq \infty, U(0)=I,\, A=(a(x,t,\xi))_{\textnormal{op}},
\end{equation} is a Fourier integral operator of order zero, with complex phase $\phi(t):=\phi(t,x,\xi)$ of positive type, and associated to a positive complex canonical relation $C_{t}.$
    
\end{lemma}
\begin{proof} Let us consider the proof in Tr\`eves \cite{Treves:1980:Vol2} for the construction of the phase function.
In view of the positivity condition $\textnormal{Im}[a(t,x,\xi)]> 0$, that particularly implies that $\textnormal{Im}[a(t,x,\xi)]\geq 0 ,$ Theorem 2.1 of Tr\`eves \cite[Page 582]{Treves:1980:Vol2} implies that, there exists a unique $U(t):C^\infty(X)\rightarrow\mathscr{D}'(X)$ such that, in $t,$ $U(t)$ is $C^\infty,$ such that 
\begin{equation}
    D_tU(t)=A U(t),\,0\leq t\leq \infty, U(0)=I.
\end{equation}
Actually we want to show that \(U(t)\) is a Fourier integral operator
with complex phase, associated with a positive canonical relation (from
\(X\) to \(X\); see Chapter X, Definition 7.1 in \cite{Treves:1980:Vol2}), roughly speaking it is the
graph of the Hamiltonian flow of \(-a(x,\xi)\).

Consider $\Omega^{1/2}(X)$ be the space of half-densities on $X.$ One always has the identification $\Omega^{1/2}(X)\cong C^\infty(X).$
Actually it suffices to show that there exists such an operator,
\(\widetilde{U}(t)\), which solves (2.1) approximately, i.e., such
that \(\widetilde{U}(0)=0\), and
\begin{equation}
D_t\widetilde{U}(t)
= A\widetilde{U}(t)+R(t),
\qquad
R(t)\in C^\infty\bigl([0,\infty)\,;\,
\Psi^{-\infty}(X;\Omega^{1/2})\bigr),
\end{equation}
since then (cf. Chapter VIII, (8.23) \cite{Treves:1980:Vol2})
\begin{equation}
U(t)=\widetilde{U}(t)-\smallint_0^t U(t-s)R(s)\,ds,
\qquad t\geq 0,
\end{equation}
is a Fourier integral operator of the same type. Let us define
\begin{equation}
    A^+:=\frac{A+A^*}{2},\, A^-:=\frac{A-A^*}{2i}.
\end{equation}
We shall make use of the conclusions reached in
Section 8 of Chapter VIII of \cite{Treves:1980:Vol2}. There exists a unitary Fourier integral
operator \(F\) (with real phase), which is an exact solution of
\begin{equation}
D_tF=A^+F \text{ in } X,
\qquad
t\in \mathbb{R},
\qquad
F(0)=I.
\tag{2.7}
\end{equation}
We shall actually write \(F=e^{itA^+}\) for the FIO with a corresponding real-valued phase, and set
\begin{equation}
U=e^{itA^+}V.
\end{equation}
We have \(D_tU=A^+U+e^{itA^+}D_tV\). Therefore, we must have
\[
e^{itA^+}D_tV=iA^-U=iA^-e^{itA^+}V,
\]
which is to say
\begin{equation}
\partial_tV+BV=0
\qquad\text{(and \(V(0)=I\)),}
\end{equation}
where
\begin{equation}
B=e^{-itA^+}A^-e^{itA^+}
  =e^{-it\operatorname{Ad}A^+}A^-.
\end{equation}
We have used the notation
\begin{equation}
\begin{aligned}
\operatorname{Ad}A^+(T)
  &= [A^+,T]=A^+T-TA^+,\\
e^{-it\operatorname{Ad}A^+}
  &=\sum_{j=0}^{\infty}\frac{(-it)^j}{j!}
    (\operatorname{Ad}A^+)^j.
\end{aligned}
\end{equation}
By the abstract functional analysis we know that \(B=F^*A^-F\) can be
regarded as a self-adjoint operator on \(L^2(X;\Omega^{1/2})\). By
Egorov's theorem (Chapter VIII, Theorem 6.2 of \cite{Treves:1980:Vol2}) we know that \(B\) is a
first-order classical pseudodifferential operator, depending smoothly
on \(t\in\mathbb{R}\), of order one, with principal symbol given by
\begin{equation}
b(x,t,\xi)=a^-\bigl(\Phi(t)(x,\xi)\bigr),
\end{equation}
where \(\Phi(t)=\exp(-tH_{a^+})\) is the flow of the Hamiltonian field
of \(-a^+\). Since $\textnormal{Im}(a)\geq 0,$ we have that
\begin{equation}
b(x,t,\xi)\geq 0,
\qquad
\forall (x,\xi)\in T^*X\setminus 0, t\in\mathbb{R}.
\end{equation}
Now, the
operator \(V(t)\) has the kernel
\begin{equation}
V(t,x,y)
=
\smallint e^{i(\Phi(t,x,\xi)-\langle y,\xi\rangle)}
k(t,x,\xi)\,d\xi,
\end{equation}
where the amplitude \(k\) is a classical symbol of order zero, and
the phase function \(\Phi\) is an approximate solution of the
eikonal equation
\begin{equation}
\partial_t\Phi=ib(t,x,\nabla_x\Phi),
\qquad
\Phi(0,x,\xi)=\langle x,\xi\rangle.
\end{equation}

Note, that one of the main difficulties here is that the solution
\(\Phi\) is, in general, complex valued, and it enters the
equation as a variable in \(b\) as well, which is originally defined
for real \(x\) and \(\xi\) only. One overcomes this by considering an
almost analytic extension \(\widetilde{b}\) of \(b\); this is why
\(\Phi\) solves the previous equation only approximately. However, one can control
the error
\[
\partial_t\Phi-i\widetilde{b}(t,x,\nabla_x\Phi)
\]
by arbitrary powers of \(\operatorname{Im}\Phi\). More precisely, let
\(\widetilde{a}^+\) be an almost analytic extension of \(a^+\) and let
\[
\widetilde{b}
=
\widetilde{a}^-\circ e^{-tH_{\widetilde{a}^+}},
\]
where \(e^{-tH_{\widetilde{a}^+}}\) is the Hamiltonian flow of the
extension \(-\widetilde{a}^+\). Then for small \(t\geq 0\),
microlocally, the Hamiltonian flow of \(-i\widetilde{b}\) defines a
positive conic almost Lagrangian manifold. The equivalence class of
these manifolds microlocally yields a positive canonical relation
\[
C_t^+\subset
(T^*\widetilde{X}\setminus 0)\times
(T^*\widetilde{X}\setminus 0).
\]
The operator \(V(t)\) is attached to \(C_t^+\). The operator \(U(t)\)
is then attached to the positive canonical relation
\[
C_t=C_t^+\circ C_t^-,
\]
where \(C_t^-\) is the canonical relation of the Fourier integral
operator (with real phase) \(e^{itA^+}\). One has the usual property
that \(e^{itA}\) propagates singularities only along
bicharacteristics of \(-a\) originating at \(t=0\). For the details of
these constructions we refer to \cite{Treves:1980:Vol2}. 

Note, that (5.4.7) implies that
our assumption (1.7.2) holds with \(\tau=i\) and we can apply
Theorem 1.7.1. It also follows that
\(\operatorname{Im}\Phi\geq 0\) because \(b\geq 0\). Microlocally, $V(t)$ is equivalent to $\widetilde{V(t)},$ the Fourier integral operator with kernel, see Tr\`eves \cite[Page 585]{Treves:1980:Vol2},
\begin{equation}
    V(t,x,y)=\smallint e^{i(\Phi(t,x,y)-(y,\theta)}k(t,x,\theta)d\theta
\end{equation} where $k$ is a symbol of order zero. As $U=e^{itA^+}V,$ we have that $U$ can be regarded as a Fourier integral operator with a complex-valued phase function of order zero. 
\end{proof}

\begin{definition}\label{CCC:Admissible:1}
    Let $U,$ be the solution operator $U(t):C^\infty(X)\rightarrow\mathscr{D}'(X),$ to
\begin{equation}
    DU(t)=A U(t),\,0\leq t\leq \infty, U(0)=I,\, A=(a(x,t,\xi))_{\textnormal{op}},
\end{equation} which can be realised as a Fourier integral operator of order zero, with complex phase $\phi(t):=\phi(t,x,\xi)$, and associated to a positive complex canonical relation $C_{t}.$ If   $C_{t}$  has an associated Melin-Sj\"ostrand phase
$$\phi_{\mu}(x,t,\xi)=\textnormal{Re}(\phi)+\mu\textnormal{Im}(\phi),$$ that satisfies the cinematic curvature condition for some $\mu\in \mathbb{R},$ we say that the system $U$ is admissible for the cinematic curvature condition.
\end{definition}
\begin{definition}\label{admissible:PH:X}
    A smooth function $\chi:=\chi(x,t)\in C^{\infty}(X\times \mathbb{R}_t)$  is admissible, if it is compactly supported in $t, $ and the phase $\phi\equiv \phi_i$ of the operator $\chi(x,t) E,$ satisfies the property that, for $\eta\neq 0,$  $\textnormal{Im}(\phi_{i}(x,t,\eta))>0$ in the support of $\chi.$
\end{definition}

\begin{proof}[Proof of Theorem \ref{PDE:Complex:Char}]
    
In view of Lemma \ref{lemma:solution:CC}, $U$ is a Fourier integral operator with complex phase and of order zero. Its phase function is of positive type. As it is admissible for the cinematic curvature condition, we have that it is associated to a positive complex canonical relation $C_{t}$ parametrised with a phase $\phi(x,t,\xi)$ of positive type, with an associated Melin-Sj\"ostrand phase
$$\phi_{\mu}(x,t,\xi)=\textnormal{Re}(\phi)+\mu\textnormal{Im}(\phi),$$ that satisfies the cinematic curvature condition for some $\mu\in \mathbb{R},$ and with  $\textnormal{Im}(\phi)>0$ for $\xi\neq 0.$ In view of Theorem \ref{Th:complex:phases}, we have the local smoothing estimate
 $$
    \Vert \chi v(x,t)\Vert_{L^p(X\times \mathbb{R}_t)}=\Vert \chi U(t)f\Vert_{L^p(X\times \mathbb{R}_t)}\lesssim_{\chi,\sigma}\Vert f\Vert_{L^p_{m+s_p-\sigma}(X)}.$$ The proof is complete.
\end{proof}

\subsection{Final remarks: Higher Order Hyperbolic PDEs}\label{Final remarks: Higher Order Hyperbolic PDEs}  In the case of higher-order hyperbolic PDE Theorem \ref{PDE:Complex:Char} admits an extension under a suitable geometric condition. Indeed,  consider the following Cauchy problem for $P$:
\begin{equation}\label{eq:5.4.12}
\begin{cases}
Pv = 0, & t\in[0,T], \\
\partial_t^{\,l} v(0,x) = f_l(x), & 0\le l \le m-1 .
\end{cases}
\end{equation}
Here, we consider $P$ to be a differential–pseudo-differential operator on $[0,T]\times X,$ of order
$m,$ and of the form:
\begin{align}\label{eq:5.4.10}
P = D_t^{\,m} + \sum_{j=1}^{m} P_j(t,x,D_x) D_t^{\,m-j},
\end{align}
where $X$ is a smooth manifold of dimension $d$, and for every
$1\le j\le m$, $P_j(t,x,D_x)$ is a classical pseudo-differential operator of order $j$ on
$X$, depending smoothly on $t$. The principal symbol $p_j(t,x,\xi)$ of $P_j(t,x,D_x)$ is a
smooth complex-valued function on $[0,T]\times (T^*X\setminus\{0\})$, positively
homogeneous of degree $j$ in $\xi$.
The principal symbol $p(t,\tau,x,\xi)$ of $P$ is given by
\begin{equation}\label{eq:5.4.11}
p(t,\tau,x,\xi)
= \tau^{m} + \sum_{j=1}^{m} p_j(t,x,\xi)\,\tau^{m-j}.
\end{equation}
We make the following assumptions on $P$. First, we assume that $P$ has simple complex characteristics. This means that for any
$(x_0,\xi^0)\in T^*X\setminus\{0\}$ and any $t_0\in[0,T]$, the roots of the
polynomial $p(t_0,\tau,x_0,\xi^0)$ in $\tau$ are distinct. Let $\tau_j$ denote
these roots. By the implicit function theorem, it follows that the functions $\tau_j$ are complex-valued, smooth on $[0,T]\times (T^*X\setminus\{0\})$, and
positively homogeneous of degree one in $\xi$. The principal symbol $p$ of $P$
can therefore be decomposed as
\[
p(t,\tau,x,\xi) = \prod_{j=1}^{m} \bigl(\tau - \tau_j(t,x,\xi)\bigr).
\]
Our second assumption is that
\[
\operatorname{Im}\tau_j \geq  0,
 \text{ in } [0,T]\times (T^*X\setminus\{0\}).
\]
The assumption that the characteristics of $P$ are simple implies that $P$ can
be factored as:
\begin{align}
P = L_m \cdots L_1 + R,
\end{align}
where $R$ is a regularising operator in $X$, depending smoothly on $t$, and
\[
L_j = D_t - (\tau_j)_{\mathrm{op}}(t),
\]
where each $(\tau_j)_{\mathrm{op}}(t)$ is a classical pseudo-differential operator of order
one with principal symbol $\tau_j$, depending smoothly on $t$. It follows that the Cauchy problem~\eqref{eq:5.4.12} is well posed and that its solution is given by a composition of solution operators for the
problem~\label{eq:5.4.12} with $A = (\tau_j)_{\mathrm{op}}$, which is a Cauchy problem for the operator $L_j$. Let us denote by $U_j,$ the solution operator $U_j(t):C^\infty(X)\rightarrow\mathscr{D}'(X)$ to
\begin{equation}
    D_tU_j(t)=A U_j(t),\,0\leq t\leq \infty, U_j(0)=I,
\end{equation} which can be realised as a Fourier integral operator of order zero, with complex phase $\phi_j(t):=\phi_j(t,x,\xi)$, and associated to a positive complex canonical relation $C_{t,j}.$  The solution operator to $P$ can be regarded modulo lower order terms as a Fourier integral operator obtained by compositions of solution operators of the form $U_j(t),$ by considering
\begin{align}
PU_1(t)\cdots U_m(t)  = L_m \cdots L_1 U_1(t)\cdots U_m(t) +S,\, S=RU_1(t)\cdots U_m(t)\in \Psi^{-\infty},
\end{align} and approximating the solution operator $U(t)$  for $P$ by the composition operator $U_1(t)\cdots U_m(t)\sim U(t).$ The composition formula for Fourier integral operators provides that modulo lower order terms $U(t)$ is a Fourier integral operator attached to the complex canonical relation
$C_t=C_1(t)\circ \cdots C_{m-1}(t)\circ C_m(t),$ and each $C_{j}(t) $ parametrised by the complex-valued phase of positive type of $U_j(t).$ We will require however, that the final phase function $\Phi_t$ parametrising $C_t$ is admissible for the cinematic curvature condition \eqref{DEfi:CCC:C}.  For the construction in this remark we refer the reader to the book of  Trèves  \cite[Page 515]{Treves:1980:Vol2}.

\section{Appendix: Local Smoothing for $d$ odd and complex canonical relations}\label{Appendix:DE}

\subsection{Decoupling for FIOs with real-valued phase functions}\label{Real:Decoupling} In this subsection we follow the presentation and notation in Beltr\'an, Hickman, and Sogge \cite{BeltranHickmanSogge} and we summarise their results about decoupling estimates for Fourier integral operators with complex-valued phases. 

Let \(d\geq2\), \(z=(x,t)\in\R^{d+1}\), and let $ 
a=a_1\otimes a_2\in C_c^\infty(\R^{d+1}\times\R^d)$
where \(a_1\in C_c^\infty(\R^{d+1})\) is supported in \(B(0,1)\) and
\(a_2\in C_c^\infty(\R^d)\) is supported in
\[
\Gamma_1:=\left\{\xi\in\R^d:\frac12\leq\xi_d\leq2,\ 
|\xi_j|\leq|\xi_d|,\ 1\leq j\leq d-1\right\}.
\]
Let us consider the phase function $ 
\phi\in C^\infty\bigl(\R^{d+1}\times(\R^d\setminus\{0\});\R\bigr).
$ Define 
\[
\operatorname{supp}a\setminus0
:=\{(z;\xi)\in\operatorname{supp}a:\xi\neq0\},
\] and 
assume that \(\phi\) satisfies the cinematic curvature condition in Definition \ref{CCC} on $\operatorname{supp}a\setminus0.$
Set, as before
\[
\overline{p}_d:=\frac{2(d+1)}{d-1},
\qquad
s_p:=(d-1)\left(\frac12-\frac1p\right),
\]
and define
\[
\alpha(p):=
\begin{cases}
\dfrac{s_p}{2},&2\leq p\leq\overline{p}_d,\\[6pt]
s_p-\dfrac1p,&\overline{p}_d\leq p\leq\infty.
\end{cases}
\]
Given \(\lambda\geq1\), define
\[
\phi^\lambda(x,t;\xi)
:=\lambda\phi\left(\frac{x}{\lambda},\frac{t}{\lambda};\xi\right),
\qquad
a^\lambda(x,t;\xi)
:=a_1\left(\frac{x}{\lambda},\frac{t}{\lambda}\right)a_2(\xi),
\]
and
\[
T^\lambda f(x,t)
:=\smallint_{\R^d}e^{i\phi^\lambda(x,t;\xi)}
a^\lambda(x,t;\xi)f(\xi)\,\dd\xi.
\]
Fix \(1\leq R\leq\lambda\), and let
\(\Omega_R\subset B^{d-1}(0,1)\) be a maximal
\(R^{-1/2}\)-separated set. For \(\omega\in\Omega_R\), define the
\(R^{-1/2}\)-cap
\[
\theta_\omega
:=
\left\{
(\xi',\xi_d)\in\R^d:
\frac12\leq\xi_d\leq2,\ 
\left|\frac{\xi'}{\xi_d}-\omega\right|
\leq R^{-1/2}
\right\}.
\]
The point \((\omega,1)\) is called the centre of \(\theta_\omega\).
The family \(\{\theta_\omega\}_{\omega\in\Omega_R}\) is a finitely
overlapping cover of \(\operatorname{supp}a_2\). Let
\(\{\widetilde{\theta}_\omega\}_{\omega\in\Omega_R}\) be a measurable
partition of \(\operatorname{supp}a_2\) subordinate to this cover, and set
\[
f_{\theta_\omega}:=\chi_{\widetilde{\theta}_\omega}f.
\]
For \(1\leq p<\infty\) and \(E\subseteq\R^{d+1}\) measurable, define
\[
\|T^\lambda f\|_{L_{\mathrm{dec}}^{p,R}(E)}
:=
\left(
\sum_{\omega\in\Omega_R}
\|T^\lambda f_{\theta_\omega}\|_{L^p(E)}^p
\right)^{1/p}.
\]
For \(p=\infty\), use the usual modification
\[
\|T^\lambda f\|_{L_{\mathrm{dec}}^{\infty,R}(E)}
:=
\sup_{\omega\in\Omega_R}
\|T^\lambda f_{\theta_\omega}\|_{L^\infty(E)}.
\]
When \(R=\lambda\), let us write
\[
L_{\mathrm{dec}}^p(E):=L_{\mathrm{dec}}^{p,\lambda}(E).
\]
The following decoupling type estimate has been established as Theorem 1.4 in Beltr\'an, Hickman, and Sogge \cite{BeltranHickmanSogge}. 
\begin{theorem}\label{th:deco:BHS}
Let \(T^\lambda\) be as above. For every \(\varepsilon>0\) and
\(M\in\N\),
\[
\|T^\lambda f\|_{L^p(\R^{d+1})}
\lesssim_{\varepsilon,M,\phi,a}
\lambda^{\alpha(p)+\varepsilon}
\|T^\lambda f\|_{L_{\mathrm{dec}}^p(\R^{d+1})}
+\lambda^{-M}
\|f\|_{L^2({\R}^d)}
\]
for \(2\leq p\leq\infty\).
\end{theorem}
It was also proved in \cite[Section 3]{BeltranHickmanSogge} that Theorem \ref{th:deco:BHS} implies the following local smoothing estimate. 
\begin{theorem}
Let \(Y\) and \(Z\) be precompact manifolds of dimensions \(d\) and
\(d+1\), respectively. Suppose that $
\mathcal{F}\in I^{m}(Y,Z;\mathscr{C}),$ 
and that its canonical relation \(\mathscr{C}\) satisfies the cinematic
curvature condition. If
$ 
\overline{p}_d\leq p<\infty,
$
then
\[ 
\|\mathcal{F}f\|_{L_{\mathrm{loc}}^p(Z)}
\lesssim
\|f\|_{L_{\mathrm{comp}}^p(Y)}
\]
whenever
$ 
\mu<-s_p+\frac1p.
$ 
\end{theorem}
The previous global version implies the following local version (for this version see  Gao, Liu, Miao, and Xi \cite[Page 1926]{GaoLiuMiaoXi2023}):
\begin{theorem} Let $d\geq 2$ be odd. Let $T_a^\phi $ be a Fourier integral operator with real-valued phase of order $m\in \mathbb{R},$ and with non-degenerate phase function satisfying the {\it cinematic curvature condition}, see Definition \ref{CCC}. For any $p\geq \overline{p}_d,$ and $\sigma<\frac{1}{p},$ we have that 
\begin{equation}
    \Vert T_a^\phi f \Vert_{L^p(\mathbb{R}^d\times \mathcal{I})}\lesssim \Vert f\Vert_{L^p_{s}(\mathbb{R}^d)},\, s=m+(d-1)\left(\frac{1}{2}-\frac{1}{p_i}\right)-\sigma.
\end{equation} 
\end{theorem}

\begin{proof}[Proof of Corollary \ref{LSC:real-valued:phases}] In view of both, the result by  Gao, Liu, Miao, and Xi \cite[Page 1926]{GaoLiuMiaoXi2023}) for $d=2,$ and for $d$ odd, the result proved by  Beltr\'an, Hickman, and Sogge \cite{BeltranHickmanSogge}, one has for every closed ball $B\subset \mathbb{R}^d,$ the estimate 
\begin{equation}
    \Vert \chi_B T_a^\phi\chi_B  f \Vert_{L^p(\mathbb{R}^d\times \mathcal{I})}\lesssim_{B} \Vert f\Vert_{L^p_{s}(\mathbb{R}^d)},\, s=m+(d-1)\left(\frac{1}{2}-\frac{1}{p}\right)-\sigma.
\end{equation} The argument in Subsection \ref{Subsection:Local:global:proof} proves the property:
\begin{itemize}
    \item[(LS1)] For every compact ball $B\subset\mathbb R^d$, there exists
$C_B$ such that, uniformly for $h\in\mathbb R^d$,
\[
 \|T_a^\phi g\|_{L^p((B+h)\times\mathcal I)}
 \leq C_B\|g\|_X
 \quad\text{for all }g\in C^\infty_0(\mathbb R^d)
 \text{ with }\supp g\subset B+h.
\]
\end{itemize} Lemma \ref{Lem:LS-kernel-decay} provides the property (LS2). The conclusion of the theorem follows from Theorem \ref{Th:LS-local-global}.    
\end{proof}

\subsection{Decoupling for FIOs with complex-valued phase functions}
\begin{proof}[Proof of Corollary \ref{Th:complex:phases:cccc}]
\begin{itemize}
    \item First, let us consider the case where  $ 
a=a_1(x,t)\otimes a_2(\xi)\in S^m(\R^{d+1}\times\R^d)\cap C^\infty_0(\R^{d}_{x}\times \R_t^+,C^\infty(\R^d_\xi)).$
\end{itemize}Indeed, let us consider the Fourier integral operator 
\begin{equation}
    F^\lambda f(x,t)=\smallint_{\mathbb{R}^2}e^{i\phi^\lambda(x,t,\xi)}a^\lambda(x,t,\xi)\widehat{f}(\eta)d\xi,
\end{equation} with phase
\begin{equation}
    \phi^\lambda(x,t,\xi)=\lambda \phi\left(\frac{x}{\lambda},\frac{t}{\lambda},\xi\right),\,  a^\lambda(x,t,\xi)=a\left(\frac{x}{\lambda},\frac{t}{\lambda},\xi\right)=a_1\left(\frac{x}{\lambda},\frac{t}{\lambda}\right)a_2(\xi),
\end{equation} associated to a canonical relation of positive type, and as in the case of real-valued phase functions of this sub-section, let us assume that $ 
a=a_1\otimes a_2\in C_c^\infty(\R^{d+1}\times\R^d)$
where \(a_1\in C_c^\infty(\R^{d+1})\) is supported in \(B(0,1)\) and
\(a_2\in C_c^\infty(\R^d)\) is supported in
\[
\Gamma_1:=\left\{\xi\in\R^d:\frac12\leq\xi_d\leq2,\ 
|\xi_j|\leq|\xi_d|,\ 1\leq j\leq d-1\right\},
\] with $a\in S^m_{1,0}$ having Fr\'echet seminorms uniformly bounded on compact subsets. Let us consider the family of caps

\[
\theta\equiv \theta_\omega
:=
\left\{
(\xi',\xi_d)\in\R^d:
\frac12\leq\xi_d\leq2,\ 
\left|\frac{\xi'}{\xi_d}-\omega\right|
\leq R^{-1/2}
\right\}.
\]
The point \((\omega,1)\) is called the centre of \(\theta_\omega\).
The family \(\{\theta_\omega\}_{\omega\in\Omega_R}\) is a finitely
overlapping cover of \(\operatorname{supp}a_2\). Let
\(\{\widetilde{\theta}_\omega\}_{\omega\in\Omega_R}\) be a measurable
partition of \(\operatorname{supp}a_2\) subordinate to this cover, and set
\[
f_{\theta}:=\chi_{\widetilde{\theta}_\omega}f.
\]
Let us consider the kernels
\begin{equation}\label{Kernel:scaled}
K_\theta^\lambda(x,t,y)=\smallint\limits_{\mathbb{R}^d}e^{ i\phi_\mu^{\lambda}(x,t,\eta)}a^\lambda_\theta(x,t,\eta)e^{-(1+i\mu)\textnormal{Im}(\phi^{\mu}_\lambda(x,t,\eta))}d\eta,  
\end{equation} and $K^\lambda(x,t,y)=\smallint\limits_{\mathbb{R}^d}e^{ i\phi_\mu^{\lambda}(x,t,\eta)}a^{\mu}d\eta ,$
of $F^\lambda_\theta$ and $F^\lambda,$  that as chosen before satisfy

$$F^\lambda=\sum_{\theta} F^\lambda_\theta.$$ We have noted $a^{\mu}=a^\lambda_\theta(x,t,\eta)e^{-(1+i\mu)\textnormal{Im}(\phi^{\mu}_\lambda(x,t,\eta))},$
 and the real-valued phase $\phi^\mu(x,t,\eta)$ is given by 
\begin{equation}
    \phi^\mu(x,t,\eta)=\textnormal{Re}(\phi(x,t,\eta))+\mu \textnormal{Im}(\phi(x,t,\eta)).
\end{equation}
As above, in this way, each $F^\lambda_\theta$ is realised as a Fourier integral operator of real-valued phase function $\phi_\mu^\lambda,$ although, it is associated to a complex canonical relation. 
If one define for $\lambda\geq 1$, 
$$
\phi_\lambda^\mu(x,t,\eta)
=
\lambda\phi^\mu
\left(\frac{x}{\lambda},\frac{t}{\lambda},\eta\right),
\qquad
a_{\theta,\mu}^\lambda(x,t,\eta)
=
a_\theta
\left(\frac{x}{\lambda},\frac{t}{\lambda},\eta\right) e^{-(1+i\mu)\textnormal{Im}(\lambda\phi^{\mu}(\frac{x}{\lambda},\frac{t}{\lambda},\eta))}.
$$
since
$$
\operatorname{Im}\phi^\mu(x,t,\eta)\geq 0
$$
on the support of $a_\theta$. In view of Lemma \ref{lemma:phase}, for every multi-index
$\alpha,\beta$ and every $s\in\mathbb{N}_0$, there exists a constant
$C_{\alpha,\beta,s}>0$, independent of $\lambda$, such that
$$
\begin{aligned}
&\left|
\partial_\eta^\alpha
\partial_x^\beta
\partial_t^s
\left[
a_\theta^\lambda(x,t,\eta)
e^{-(1+i\mu)
\operatorname{Im}\phi_\lambda^\mu(x,t,\eta)}
\right]
\right|
\\
&\qquad\leq
C_{\alpha,\beta,s}\,
\lambda^{|\alpha|}
e^{-\operatorname{Im}\phi_\lambda^\mu(x,t,\eta)}.
\end{aligned}
$$
In particular, the dependence on $\lambda$ arising from differentiation in
the frequency variable $\eta$ is bounded by the factor
$\lambda^{|\alpha|}$. So, the pair $(\phi^\mu,a^\mu)$ satisfies the quantitative conditions in Section 2.2 and Section 2.3 of Beltr\'an, Hickman, and Sogge \cite{BeltranHickmanSogge}. However, note that if we want to use Theorem \ref{th:deco:BHS} to $F^\lambda,$ for example, we can consider the imaginary part of the phase only as a function of the frequency variable, namely that 
\begin{equation}
    \textnormal{Im}(\phi^{\mu}_\lambda(x,t,\eta))=\textnormal{Im}(\phi^{\mu}_\lambda(\eta))
\end{equation} This kind of phases arise for instance when freezing coefficients in  Poincar\'e's problem, see Example \ref{example} and also Example \ref{modelase} for the case of the phase $
\Phi_{x_d^0}(x,t,y,\eta)
=
\langle x-y-t e_d,\eta\rangle
+i t x_d^0|\eta|,
$ $ t\geq0.$
\begin{itemize}
    \item Finally, let us consider the case where  $ 
a=a_1(x,t)\otimes a_2(\xi)\in S^m(\R^{d+1}\times\R^d)\cap C^\infty(\R^{d}_{x}\times \R_t^+,C^\infty(\R^d_\xi)).$
\end{itemize}
The proof for these general symbols is verbatim to repeat the local-to-global argument in Subsection \ref{Subsection:Local:global:proof}.
\end{proof}

\section{Appendix: Reduction to the Kakeya-type inequality} In what  follows, we refer the reader to  Gao, Liu, Miao, and Xi \cite{GaoLiuMiaoXi2023} for the proof of the implications presented below as well as for the notation.  In what follows $s=2^j$ will denote a dyadic number. We onsider a cap $\tau\subset \mathbb{S}^1,$ with center $\eta_\tau,$ $d(\tau)=s,$ and $R^{-\frac{1}{2}}\leq s\leq 1.$ Let $V_\tau$ be the $Rs^2\times Rs$-rectangle centered at zero, and with short edge parallel to $\eta_\tau.$  Define $$U_{\tau}=\{z=(x_\tau^{\lambda}(u,t),t),\,u\in V_\tau, \, |t|\leq R\}.$$ We use the notation $x_{\tau}=x_{\theta_\tau},$ where $\theta_\tau$ is the central $R^{-\frac{1}{2}}$-cap of $\tau,$ and of center $\eta_{\tau}=\eta_{\theta_\tau}.$ One can tile $(-R,R)^2,$ by a colleaction of translated copies of $V_\tau,$ and let us called to this collection $\mathcal{V}_\tau.$ We have that 
$$(-R,R)^2\subset \bigcup_{V_\tau\in \mathcal{V}_\tau}V_\tau.$$
Let us define
$$U=\{(x_{\tau}^\lambda(u,t),t),u\in V,|t|\leq R,\,V\in \mathcal{V}_\tau\}.$$ Let below denote $\mathcal{U}_\tau$ the collection of these $U$'s. Below, for every $s>0,$ we denote $\mathbb{S}_s$ a collection of $10-s^{-1}$ arcs forming a covering of $\mathbb{S}^{1}$ with finite overlapping.

\begin{remark} Some remarks are in order, \cite[Section 2.3]{GaoLiuMiaoXi2023}.
    \begin{itemize}
        \item The collection $\mathcal{U}_\tau$ is finitely overlapping. 
        \item For a give $U\in \mathcal{U}_\tau,$ define
        $$S_{U}F(x,t):=\left(\sum_{\theta\in \mathbb{S}_{R^{-\frac{1}{2}} }:\theta\subset \tau }|F_{\theta}(x,t)|^2\times 1_{U}(x,t)\right)^{\frac{1}{2}}.$$
    \end{itemize} 
\end{remark}
The following $L^4$-boundedness property holds, see \cite[Theorem 2.4]{GaoLiuMiaoXi2023}. 
\begin{theorem}\label{First:Reduction}
    \begin{equation}
    \Vert F\Vert_{L^4(B_\lambda)}\lesssim_{\varepsilon}\sum_{\lambda^{-1/2}\leq s\leq 1}\sum_{\tau\in \mathbb{S}_{s}}\sum_{U\in \mathcal{U}_\tau}|U|^{-1}\Vert S_U F\Vert_{L^2(\omega_{B_\lambda})}+\textnormal{RapDec}(\lambda)\Vert f\Vert_{L^2(B_\lambda)}^2,    
    \end{equation} where the sum over $s$ runs over dyadic numbers in the range $[\lambda^{-1/2},1].$ 
    
\end{theorem}
\begin{lemma}[\cite{GaoLiuMiaoXi2023}, Page 1935]
 Theorem \ref{First:Reduction}   implies Theorem \ref{Cordoba:Square:Estimate}.
\end{lemma}

\begin{remark}
    When $U=B_{r},$ define
    $$S_{B_r}F(x,t)= \left(\sum_{\theta\subset\mathbb{S}_{r^{-\frac{1}{2}}} }|F_{\theta}(x,t)|^2\times 1_{B_r}(x,t)\right)^{\frac{1}{2}}.$$
\end{remark}
\begin{definition}
    Let $S(r,R,\lambda)$ be the smallest constant so that for any $N\in \mathbb{N},$ $B_{R}\subset B_\lambda,$ there exists $C_N$ such that 
    \begin{align*}
        &\sum_{B_{r}\subset B_R}|B_r|^{-1}\Vert S_{B_r}F\Vert_{L^2(B_R)}^4\\
       &\leq S(r,R,\lambda)\sum_{R^{-1/2}\leq s\leq 1}\sum_{\tau\in \mathbb{S}_{s}}\sum_{U\in \mathcal{U}_t}|U|^{-1}\Vert S_U F\Vert_{L^2(\omega_{B_\lambda})}^4+C_N\lambda^{-N}, 
    \end{align*}where $\omega_{B_\lambda}\in \mathscr{S}(\mathbb{R}^2),$ holds that $\omega_{B_\lambda}\geq 1$ on $B_\lambda.$
\end{definition}
\begin{theorem}[\cite{GaoLiuMiaoXi2023}, Page 1936]\label{Th:estimate:S:1}
    We have
    \begin{equation}
     \forall \lambda>0,\forall 0<\varepsilon<1,\,   S(1,\lambda^{1-\varepsilon},\lambda)\lesssim_\varepsilon\lambda^\varepsilon.
    \end{equation}
\end{theorem}

\begin{lemma}[\cite{GaoLiuMiaoXi2023}, Page 1936]
    Theorem \ref{Th:estimate:S:1} implies Theorem \ref{First:Reduction}.
\end{lemma}

\subsubsection{Kakeya-type inequality and proof of Theorem \ref{Th:estimate:S:1}}
One has the following properties for $S(r_1,r_2,\lambda).$

\begin{proposition}[\cite{GaoLiuMiaoXi2023}, Page 1937]\label{Proposition:Kakeya:type}
 The following properties are valid.

\noindent$\bullet$   For small scales we have:
        $$ \forall \mu,\delta>0, \forall 1\leq r\leq R\leq \lambda^{\frac{1}{2}-\mu}, S(r,R,\lambda)\lesssim_{\delta,\mu} R^{\delta}\left(\frac{R}{r}\right)^{\delta}.  $$
    $\bullet$ The following Kakeya-type estimate
     $$\forall\nu,\varepsilon>0,\forall r: \lambda^{\frac{1}{100}}\leq r^2\leq \lambda,\,  \forall r_{1}\in [r^{1+\nu},r^2],\,   S(r^1,r^2,\lambda)\lesssim_{\varepsilon,\nu}r^{\varepsilon},   $$
holds true.

 $\bullet$ The following Lorentz rescaling property holds:
        $$\forall 1\leq r_1\leq r_2\leq r_3\leq \lambda^{1-\varepsilon},$$
        $$\, S(r_1,r_3,\lambda)\lesssim \log(r_2) S(r_1,r_2,\lambda)\times \max_{r^{-\frac{1}{2}}\leq s\leq 1  } S(s^2r_2,s^2 r_3,s^2\lambda).  $$
\end{proposition}

\begin{lemma}[\cite{GaoLiuMiaoXi2023}, Page 1938] Proposition \ref{Proposition:Kakeya:type} implies Theorem \ref{Th:estimate:S:1}.    
\end{lemma}

\section{Final remarks}
The $L^p$ theory of Fourier integral operators (FIOs) for real-valued phases has been developed from the study of oscillatory integrals and wave operators, with foundational contributions by H\"ormander, Asada and Fujiwara, Beals, Peral, and Miyachi \cite{Hormander1969,Asada1978,Beals1982,Peral1980,Miyachi1980} and the fundamental work of Seeger-Sogge-Stein \cite{SSS}. Bourgain's estimates for oscillatory integrals further advanced the analysis of their $L^p$ behavior \cite{Bourgain1991,Bourgain1995}. Subsequent work has addressed global $L^2$ and $L^p$ boundedness, weighted Sobolev and Fourier--Lebesgue estimates, wave-front properties, and related pseudodifferential calculi \cite{Ruzhansky2006,Ruzhansky:Sugimoto,Coriasco:Ruzhansky,Dos:Santos2014,Cordero2009,Coriasco:Toft2016,Del2006}. Local smoothing is relevant both to the mapping properties of FIOs and to its connections with broader questions in harmonic analysis: in the Euclidean wave equation, suitable local-smoothing estimates imply Bochner--Riesz estimates in the corresponding range; Tao's result shows that the Bochner--Riesz conjecture, in turn, implies the Fourier restriction conjecture \cite{BHS:2021,Tao:BR:1999}. Related developments also include subelliptic pseudodifferential and Fourier integral operators on compact Lie groups \cite{CardonaRuzhansky:MSJ:Japan}. Contributing to previous fundamental results for the regularity properties for FIOs with complex-valued phases, see Ruzhansky \cite{Ruzhansky:CWI-book}, we have considered the problem of smoothing estimates in this paper. The recent reference \cite{CMO:2026} of the author with M. Mart\'inez-Florez and F. Opoku investigate the Seeger-Sogge-Stein order for FIOs with complex phases.  See also \cite{Cardona:PJM:2026} for smoothing properties for bilinear Fourier integral operators and the work \cite{cardona-delgado-ruzhansky} of the author with J. Delgado and M. Ruzhansky for results about the distribution of eigenvalues of Fourier integral operators with complex phases.

\subsection*{Conflict of interests statement - Data Availability Statements.}  The author states that there is no conflict of interest.  Data sharing does not apply to this article as no datasets were generated or
analysed during the current study.

\noindent {\bf AI Statement:} ChatGPT (OpenAI) was used to double-check the proofs. Mathematical ideas belong to the author, who takes responsibility of the content of the paper. Also, the (unverified by humans yet, to my knowledge) proof of the local smoothing conjecture developed by Open AI \cite{OpenAI26} provides an approach beyond the literature and methods used by the author and were not reviewed here.

\bibliographystyle{amsplain}

\end{document}